\pdfoutput=1
\documentclass[11pt]{article}

\usepackage[margin=1in]{geometry}
\usepackage[T1]{fontenc}
\usepackage{amsmath,amssymb,amsthm}
\usepackage{newtxtext}
\usepackage[subscriptcorrection]{newtxmath}
\usepackage{microtype}
\usepackage{graphicx}
\usepackage{booktabs}
\usepackage{placeins}
\usepackage{xcolor}
\usepackage[labelfont=bf,font=small]{caption}
\usepackage[authoryear,round]{natbib}
\usepackage[colorlinks=true,linkcolor=blue!55!black,citecolor=blue!55!black,urlcolor=blue!55!black]{hyperref}

\graphicspath{{./figures/}}

\newlength{\figwidth}
\def\T{{ \mathrm{\scriptscriptstyle T} }}
\newcommand{\pr}{\mathrm{pr}}
\newcommand{\var}{\mathrm{var}}
\newcommand{\cov}{\mathrm{cov}}
\newcommand{\corr}{\mathrm{corr}}
\newcommand{\dtv}{d_{\mathrm{TV}}}

\theoremstyle{plain}
\newtheorem{theorem}{Theorem}
\newtheorem{proposition}{Proposition}
\newtheorem{corollary}{Corollary}
\newtheorem{lemma}{Lemma}

\theoremstyle{definition}
\newtheorem{definition}{Definition}

\theoremstyle{remark}
\newtheorem{remark}{Remark}

\newenvironment{namedcond}[1]{%
  \par\medskip\noindent\textbf{#1.}\enspace\ignorespaces
}{\par\medskip}

\newcommand{\tbl}[2]{%
  \centering
  \caption{#1}%
  \vspace{4pt}%
  {\small #2}%
}
\newenvironment{tabnote}{%
  \par\vspace{5pt}\begin{minipage}{0.96\linewidth}\footnotesize\noindent\ignorespaces
}{\end{minipage}}

\title{\textbf{Where to check an AI alarm: gold-standard labels inside and outside its footprint}}

\author{%
  Tianming Xu$^{1,2}$,\quad
  Kaiming Cheng$^{1,*}$,\quad
  and\quad
  Keming Yu$^{3,*}$\\[6pt]
  {\small $^{1}$School of Statistics and Data Science, Zhejiang Gongshang University, Hangzhou, China}\\
  {\small $^{2}$National Institute of Education, Nanyang Technological University, Singapore}\\
  {\small $^{3}$Department of Mathematics, Brunel University of London, London, U.K.}\\[3pt]
  {\small $^{*}$Corresponding authors: \href{mailto:chengkaim@mail.zjgsu.edu.cn}{\texttt{chengkaim@mail.zjgsu.edu.cn}},\quad \href{mailto:keming.yu@brunel.ac.uk}{\texttt{keming.yu@brunel.ac.uk}}}
}

\date{}

\begin{document}

\maketitle

\begin{abstract}
An automated detector raises an alarm where a record appears to change, and an expert checks it by labelling nearby observations. When both misread the same noise, labels lean towards the alarm and buying more can make matters worse: in a Gaussian example with correlation 0.8, a 5\% test confirms 24\% of false alarms on a quarter of the window and 85\% on all of it. We ask where to place the labels. For moving-sum alarms, independent Gaussian errors with nonzero contemporaneous correlation, known covariance and arbitrary drift, the place to avoid for any fixed placement testing a common persistent change is the alarm's footprint---the readings behind it: no valid fixed-placement test given the alarm using a label there matches an unadjusted check outside. We give conditions under which the exclusion region extends beyond the footprint. In a benchmark with limited drift and zero alternative lag, outside labels win once allowed lag reaches hundredths of a standard deviation per side. Beyond the buffered footprint, checks keep their unselected level under any error law; stratified randomization balances expected nonlinear drift, and prewhitened variance targets residual autocorrelation on regular grids. The price is room, and a verdict on a stretch rather than the alarm itself. In sleep recordings, expert markings leaned towards alarms inside the window and not beyond the footprint; in air-quality records, in-window checks rejected 101 of 126 alarms, always with the alarm, whereas autocorrelation-robust checks outside rejected both ways and narrowed nominal six-city intervals by nearly 30\%.
\end{abstract}


\medskip
\section{Introduction}\label{sec:intro}

A positive screening test calls for confirmation, and so does an automated alarm. When an algorithm reports from satellite images that the rate of forest harvest has jumped, an analyst can check the report by reading a sample of the images by eye. The readings are new data, made without sight of the algorithm's output, so the check appears to respect the rule that a hypothesis should not be tested on the data that suggested it. Yet both look at the same images. A shadow that resembles a clearing to the algorithm can resemble one to the analyst, and the check then confirms a harvest that never took place.

\begin{figure}[tb]
\centering
\figwidth=0.96\linewidth
\includegraphics[width=\figwidth]{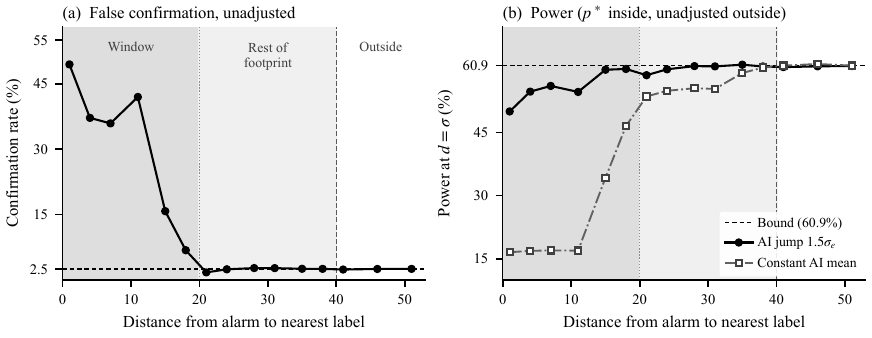}
\caption[Effect of label placement after a local-maximum alarm]{Effect of label placement after a local-maximum alarm (half-window $h=20$, threshold 3, $N=10$ labels per side, Gaussian errors with $\rho=0.8$ and known covariance). Horizontal axis: distance from the alarm to the nearest label of the ten-step block; shaded bands mark the scan window (0--20) and the rest of the footprint (20--40). (a) Directional false-confirmation rate of an unadjusted 5\% test when nothing changes; dashed line: nominal 2.5\%. (b) Power of the exact conditional test $p^\ast$ (\S\,\ref{sec:place}, $M=160$) inside the footprint and of the unadjusted test outside at a change of one standard deviation ($d=\sigma$), conditioned on an alarm at an AI jump of $1.5\sigma_e$ at $s=80$ (solid) or when the AI mean stays constant (dash-dotted); dashed line: the bound 60.9\% attained outside. Local non-monotonicity near distance 11 reflects how local-maximum comparison weights vary across the scan window. Simulated curves average over 66\,000 to 75\,000 alarms per regime, with standard errors at most 0.2 percentage points (Section~\ref{sec:S6.1}).}
\label{fig:placement}
\end{figure}

Reviews of this kind are common in remote sensing \citep{hansen2016humid} and clinical monitoring \citep{drew2014insights}, and an apparent surge can reflect an altered detector rather than a real shift \citep{ceccherini2020abrupt,breidenbach2022harvested}. We model the review as follows: an algorithm supplies a complete record, the AI series; an alarm is raised where its mean shifts; and costly gold-standard labels are bought to check it. Buying more labels near the alarm can make the check worse. With independent bivariate normal errors of correlation 0.8 and a threshold alarm at three standard deviations, a two-sided 5\% test confirms 24\% of false alarms when a quarter of the detector's scan window is labelled and 85\% when all of it is, against the nominal 2.5\%; at correlation 0.4, the value found in \S\,\ref{sec:spindles}, the rates are 9\% and 24\%. The design question is where along the record to take the labels. For moving-sum alarms, Gaussian errors with known covariance and a detector that may drift, the answer for any fixed label placement testing a common persistent change is outside the alarm's \emph{footprint}, the set of detector readings used to raise it, and nowhere else (Fig.~\ref{fig:placement}).

Three lines of work come close. Post-selection methods within one series condition on the detected break \citep{andrews2021inference,hyun2021post,jewell2022testing}, randomize selection \citep{tian2018selective}, calibrate ranks under exchangeability \citep{cui2026art}, split the sequence \citep{cox1975note,zou2020consistent,hore2026conformal} or decompose observations \citep{garciarasines2023splitting,leiner2025data,dharamshi2026decomposing}. Here a second series is tested, and splitting helps only if the labels avoid the times behind the alarm; conditioning on the alarm with known Gaussian covariance \citep{lee2016exact,andrews2024inference}, sequential monitoring \citep{siegmund1985sequential} and secondary-endpoint corrections \citep{hall2003inference} treat the sampling locations as fixed. Studies of diagnostic verification \citep{begg1983assessment,alonzo2005assessing,vacek1985effect}, prediction-powered inference \citep{angelopoulos2023prediction,ji2026predictions,xu2026semiparametrically} and active inference \citep{zrnic2024active} model selection or combine predictions with labels, while adaptive change-point designs \citep{lan2009change} assume independent new errors. Concept-drift procedures that buy labels after an alarm \citep{sethi2017reliable,yu2018request} place them at or after the alarm without analysing how position relative to the footprint governs validity and power.

The paper develops the answer in five steps. First, inside the scan window a label echoes the error that raised the alarm: under positive quadrant dependence, an unadjusted check rejects at least as often as without selection (strictly more often for Gaussian errors with positive correlation) in the direction of a threshold or local-maximum alarm for every label count and every deterministic AI mean, and after a threshold alarm with Gaussian errors the excess grows strictly with each added label (Theorem~\ref{thm:naive}; Section~\ref{sec:S2.6}). Second, we characterize the region to avoid: for moving-sum threshold and local-maximum alarms with Gaussian errors and known covariance, every fixed-placement test valid given the alarm under arbitrary drift has power bounded by that of an unadjusted test with as many labels outside the footprint for a common persistent change; no fixed placement putting even one label inside the footprint attains this bound, whereas placing all labels outside does (Theorem~\ref{thm:place}). Third, outside the footprint and beyond a dependence buffer, isolated labels keep their unconditional law under any error distribution; for whole-record rules such as segmentation, reserving label times before the search achieves the same guarantee (Proposition~\ref{prop:isolation}), and under $m_{\rm dep}$-dependent Gaussian errors with symmetric nonnegative cross-autocovariance ($\gamma(0),\gamma(m_{\rm dep})>0$), the buffered footprint is itself the exact exclusion zone for power among separated fixed placements (Proposition~\ref{prop:buffered}). The price of isolation is room, and a verdict on the stretch between the label blocks rather than on the alarm itself. Fourth, we quantify how much staying in the window can gain when drift is limited and outside baselines are available for regression (Proposition~\ref{prop:levels}, Corollary~\ref{cor:equal}): even without drift, any gain is below 3.4 percentage points in our baseline design (about 5.3 points under a flat half-window null), and at zero alternative lag outside labels are guaranteed to win once allowed lag reaches a sufficient threshold of a few hundredths of a standard deviation per side (Theorem~\ref{thm:drift}); stratified randomization removes expected imbalance under nonlinear outside drift and prewhitened variance estimation targets residual autocorrelation on regular grids (\S\,\ref{sec:levels}--\ref{sec:design}). Fifth, two public datasets illustrate brief events that must be checked in place (sleep spindles) and long records that allow isolation (air-quality monitors).

\section{Model, alarms and checks}\label{sec:model}

\subsection{Two series with shared errors}

At times $t=1,\ldots,n$ the gold standard and the AI reading are
\[
Y_t=\mu_t+\varepsilon_t,\qquad \hat Y_t=m_t+e_t ,
\]
with deterministic means and errors of mean zero. The gold standard is the label that the expert would give, and it has an error of its own. The mean $\mu$ is piecewise constant, and its change points are the true changes. The AI mean $m$ is unrestricted. It may jump or move gradually, at a change point of $\mu$ or elsewhere; movement elsewhere is drift of the algorithm. The AI series is observed at every time, whereas $Y_t$ is observed only where a label is bought. Binary and count labels are included, with $\mu_t=E(Y_t)$. Because the same $m$ can accompany a changing or a constant $\mu$, the AI series alone cannot tell a true change from drift; what a label reveals depends on how its time was chosen.

Write $X_t=(\varepsilon_t,e_t)$ and, for a set of times $B$, $X_B=(X_t)_{t\in B}$ and $\hat Y_B=(\hat Y_t)_{t\in B}$. We use the following conditions.

\begin{namedcond}{Condition (I)}
The pairs $X_1,\ldots,X_n$ are independent with finite variances. The law of $X_t$ may depend on $t$.
\end{namedcond}

\begin{namedcond}{Condition (P)}
The pairs are independent and identically distributed, with $\var(\varepsilon_t)=\sigma^2>0$, $\var(e_t)=\sigma_e^2>0$ and $\rho=\corr(\varepsilon_t,e_t)$, $|\rho|<1$. Write $g=\rho\sigma/\sigma_e$ for the slope of the linear projection of $\varepsilon_t$ on $e_t$, and $\xi_t=\varepsilon_t-ge_t$ for the remainder, which has variance $\sigma_c^2=\sigma^2(1-\rho^2)$.
\end{namedcond}

\begin{namedcond}{Conditions (L) and (G)}
Under (L), Condition (P) holds and $\xi_t$ is independent of $e_t$. Under (G), Condition (P) holds and the pairs are bivariate normal, which implies (L).
\end{namedcond}

\begin{namedcond}{Condition (M)}
For a fixed integer $m_{\rm dep}\geq0$ and every $t$, $(X_u)_{u\leq t}$ and $(X_u)_{u>t+m_{\rm dep}}$ are independent.
\end{namedcond}

Binary labels can satisfy (P) while $\mu$ is constant, but in general not (L).

\subsection{Alarms and footprints}\label{sec:alarms}

For a half-window $h$ and a location $s$ with $h\leq s\leq n-h$ let $H_s^-=\{s-h+1,\ldots,s\}$ and $H_s^+=\{s+1,\ldots,s+h\}$, which together form the scan window. Moving-sum statistics are a standard way to raise alarms for several change points \citep{eichinger2018mosum}. At $s$ the scan statistic is
\[
T_s=\frac{\sum_{t\in H_s^+}\hat Y_t-\sum_{t\in H_s^-}\hat Y_t}{\sigma_e(2h)^{1/2}}=\theta_s+Z_s ,
\]
where the AI signal $\theta_s$ is the same expression in the means $m_t$, $Z_s$ is the same expression in the errors $e_t$, and the scale $\sigma_e$ is known. An upward threshold alarm at a prespecified $s$ is the event $T_s>\lambda$, that is, $Z_s>\omega_s$ with gap $\omega_s=\lambda-\theta_s$. In practice locations are searched, and an upward local-maximum alarm requires $T_s>\lambda$ and $T_s\geq|T_{s'}|$ for every $s'\in[h,n-h]$ with $1\leq|s'-s|\leq h$. Downward alarms are defined by changing the sign of the AI series. Let $A_s$ be the event that a rule raises an alarm at $s$, and let $U$ be any randomization used by the rule, independent of the errors.

\begin{definition}\label{def:footprint}
A rule has footprint $F_s$ at $s$ if $F_s$ is a deterministic set of times and $A_s$ is determined by $\hat Y_{F_s}$ and $U$. The rule is local at $s$ if its footprint there is not the whole record.
\end{definition}

The footprint contains every reading that the rule uses at $s$, including those used to set the scale and the threshold or to merge neighbouring alarms. It is the scan window $(s-h,s+h]$ for the threshold rule and $(s-2h,s+2h]$ for the local maximum (Fig.~\ref{fig:footprint}); discrete tie-breaking rules remain local whenever deciding whether $s$ is reported depends only on a fixed neighbourhood (Section~\ref{sec:S7.2}). Binary segmentation \citep{kovacs2023seeded} compares all times at its first step, so its footprint is the whole record, and the same holds for a scan whose scale is estimated from the whole record, although one scale carries little information about any label (Section~\ref{sec:S6.5}). A scale taken from separate calibration data leaves the rule local. Online stopping rules $\tau_{\rm stop}=\inf\{t:S_t>\lambda\}$ \citep{siegmund1985sequential} carry a one-sided footprint $\{1,\ldots,s\}$ at $\{\tau_{\rm stop}=s\}$, because stopping at $s$ implies no alarm occurred earlier.

\subsection{The check}\label{sec:check}

At an alarm at $s$ the analyst buys labels in two disjoint blocks $\mathcal L_-\subset\{1,\ldots,s\}$ and $\mathcal L_+\subset\{s+1,\ldots,n\}$ of $N$ time points each, before and after $s$. For a sequence $a$ and a set $B$ let $\bar a(B)$ be the average of $a_t$ over $B$, and write $\bar Y_\pm=\bar Y(\mathcal L_\pm)$, $\bar\mu_\pm=\bar\mu(\mathcal L_\pm)$, $D=\bar Y_+-\bar Y_-$, $d=\bar\mu_+-\bar\mu_-$ and $\tau=\sigma(2/N)^{1/2}$. Let $\Phi$ be the standard normal distribution function and $z=\Phi^{-1}(1-\alpha/2)$ for $\alpha\in(0,1)$. With $\sigma$ known, the two-sided check at level $\alpha$ rejects $d=0$ when $|D|>z\tau$, with nominal probability $\alpha/2$ in each direction; it confirms an upward alarm when $D>z\tau$, and we keep the rejections against the alarm apart.

Because labels are bought only after an alarm, we judge a check by its rejection rates given the alarm; what conditioning costs in general is discussed by \citet{goeman2024selection}. For any check of unconditional level $\alpha/2$ in each direction, the probability at a fixed $s$ that an alarm is raised and falsely confirmed never exceeds $\alpha/2$, wherever the labels lie, even when most of the false alarms are confirmed. When a local rule yields a random alarm set $\mathcal A$ and $\mathcal A_0=\{s\in\mathcal A:d_s=0\}$ denotes its false alarms, summing $\pr(\phi_s=1\mid A_s)\leq\alpha/2$ over $s$ shows that fixed-$s$ conditional validity directly controls the marginal false-confirmation ratio $E(\sum_{s\in\mathcal A_0}\phi_s)/E(|\mathcal A_0|)\leq\alpha/2$; by contrast, picking one data-dependent location such as the global maximum or controlling simultaneous error rates across overlapping alarms couples the selection event to the full record and requires pre-search splitting (\S\,\ref{sec:isolate}).

\section{Labels inside the scan window}\label{sec:naive}

\subsection{The echo}\label{sec:bias}

The scan window is the natural place to look. The following theorem describes what the labels report there.

\begin{theorem}\label{thm:naive}
Fix $s$ and label blocks $\mathcal L_-\subset H_s^-$ and $\mathcal L_+\subset H_s^+$ of $N$ time points each, chosen without reference to the data, and let Condition (I) hold.
\begin{enumerate}
\item[(a)] Suppose that $\pr(e_t>a,\varepsilon_t>b)\geq\pr(e_t>a)\,\pr(\varepsilon_t>b)$ for all real $a$ and $b$ at every label time $t$. Let $A$ be the upward threshold alarm or the upward local-maximum alarm at $s$, with $\pr(A)>0$. Then, for every $N$, every deterministic AI mean and every real $c$,
\[
\pr(D-d>c\mid A)\geq\pr(D-d>c) .
\]
\item[(b)] Suppose that the pairs are identically distributed within $H_s^-$ and within $H_s^+$, and let $\pr(T_s>\lambda)>0$. Then $E(D\mid T_s>\lambda)-d$ is the same for every $N$ and every choice of $\mathcal L_\pm$ inside the window. Under Condition (L) it equals $\rho\sigma(2/h)^{1/2}E(Z_s\mid Z_s>\omega_s)$.
\item[(c)] Let Condition (G) hold with $\rho>0$, let $r=\rho(N/h)^{1/2}$, and let $\Phi_2(\cdot,\cdot\,;r)$ be the distribution function of a standard bivariate normal pair with correlation $r$. Then
\begin{align*}
\pr(D-d>z\tau\mid T_s>\lambda)&=\Phi_2(-z,-\omega_s;r)/\Phi(-\omega_s),\\
\pr(D-d<-z\tau\mid T_s>\lambda)&=\Phi_2(-z,-\omega_s;-r)/\Phi(-\omega_s) .
\end{align*}
At every gap $\omega_s$ the first probability exceeds $\alpha/2$ and increases strictly with $N$, and the second is below $\alpha/2$ and decreases strictly. Their sum exceeds $\alpha$ and increases with $N$ if $\omega_s>0$, equals $\alpha$ if $\omega_s=0$, and is below $\alpha$ and decreases with $N$ if $\omega_s<0$.
\end{enumerate}
\end{theorem}

By part (a) the check leans towards its alarm whatever the AI mean does. Inside the window $T_s$, $T_s-T_{s'}$ and $T_s+T_{s'}$ all have nonnegative coefficients on $H_s^+$ and nonpositive coefficients on $H_s^-$ (Appendix), so positive quadrant dependence and Theorem~1 of \citet{lehmann1966some} carry the within-pair association to the events $A$ and $\{D-d>c\}$. Drift shifts only additive constants. For Gaussian errors the condition is $\rho\geq0$; if dependence is negative, the inequality reverses.

Part (b) explains why, after a threshold alarm, buying more labels makes matters worse. Because the scan sum treats all times in a half-window symmetrically, every label there inherits the same conditional mean error; averaging more labels reduces variance without reducing bias, so the ratio of bias to standard error grows as $N^{1/2}$. Incidental truncation \citep{heckman1979sample} and sequential secondary endpoints \citep{whitehead1986supplementary} create a related bias, but here each additional label increases the overlap with the window that raised the alarm. Part (c) follows from the identity of \citet{plackett1954reduction}, and at every $N\geq2$ the comparisons with the nominal rates hold also for the two-sample $t$ statistic (Section~\ref{sec:S2.3}).

\subsection{Two-sided rates, local maxima and serial dependence}\label{sec:scope}

\begin{figure}[tbp]
\centering
\figwidth=0.96\linewidth
\includegraphics[width=\figwidth]{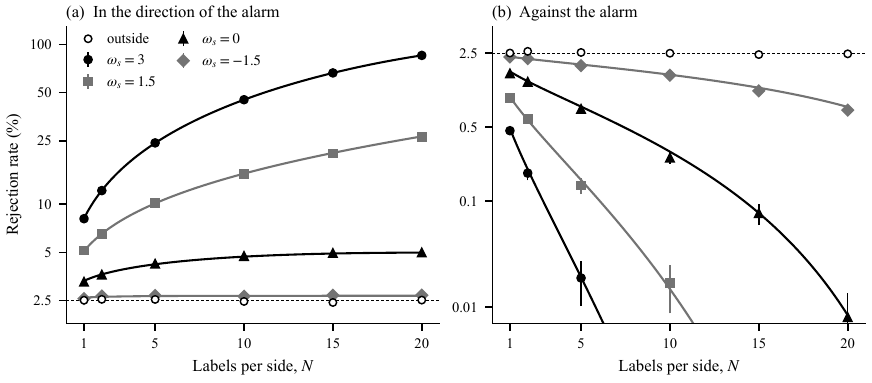}
\caption[Error rates after a threshold alarm against the number of labels]{Error rates of the two-sided 5\% check after the alarm $T_s>3$ when the gold-standard mean is constant, against the number $N$ of labels per side (Gaussian errors, $\rho=0.8$, $h=20$). Vertical scales are logarithmic and differ between panels. (a) Rejections in the direction of the alarm. (b) Rejections against it; rates too small for the scale are omitted. Filled symbols: labels inside the window, at gap $\omega_s$ of 3 (circles), 1.5 (squares), 0 (triangles) or $-1.5$ (diamonds). Open circles: labels outside the footprint at $\omega_s=3$. Each gap has about $10^5$ simulated alarms; bars extend two standard errors. Curves: Theorem~\ref{thm:naive}(c). Dashed line: nominal 2.5\%.}
\label{fig:paradox}
\end{figure}

A two-sided rate sums two tails moving in opposite directions (Fig.~\ref{fig:paradox}). When drift carries the AI signal past the threshold ($\omega_s<0$), the deficit against the alarm dominates: at $\rho=0.8$, $N=h$ and $\omega_s=-1$, the two-sided rate is 3.24\% and looks conservative, yet it divides into 2.97\% confirming the alarm and 0.27\% against it. Because $\omega_s$ involves the unknown AI mean, no change of critical value repairs both tails.

For every alarm $A$, $\pr(D-d>c\mid A)\leq\pr(D-d>c)/\pr(A)$, so the excess is large only when the alarm is unlikely. A few steps from an AI jump, a local maximum is unlikely even where $\theta_s$ exceeds $\lambda$, because it must beat a neighbour with a larger signal. Under Condition (G), constant $m$, any threshold $\lambda\geq0$ and full scan-window blocks ($N=h$), the two-sided rate after a local maximum exceeds that after a threshold alarm whenever $\rho\neq0$ (Proposition~\ref{prop:localmax}). After a local maximum near a jump of the AI mean the rate need not grow with $N$ (Table~\ref{tab:sim_localmax}). Under short-range serial dependence the formulae of Theorem~\ref{thm:naive}(c) hold asymptotically with $\rho$ replaced by the long-run correlation, if the labels on each side are taken at consecutive times and contrast and scan are scaled by their long-run standard deviations (Theorem~\ref{thm:dep}); a zero correlation at equal times is then no protection.
\section{Where to place the labels}\label{sec:isolation}

\subsection{The places to avoid}\label{sec:place}

The first result concerns Gaussian errors and a detector whose mean may drift in any way. Among all places for a given number of labels, those outside the footprint, and only those, let a valid check reach the power of fresh data.

\begin{theorem}\label{thm:place}
Let Condition (G) hold with $\rho\neq0$ and known covariance, let $2h\leq s\leq n-2h$, and let $A$ be the upward threshold alarm (with exact footprint $F_s=(s-h,s+h]$) or the upward local-maximum alarm at $s$ (with exact footprint $F_s=(s-2h,s+2h]$). Let $\mathcal L_-$ and $\mathcal L_+$ be any fixed sets of $N$ label times each, before and after $s$, with $\mu$ constant on each of them and $d>0$. Consider the tests based on the labels and the AI series that, whenever $\mu$ takes a single value at the label times, reject with probability at most $\alpha/2$ given $A$, whatever the AI mean.
\begin{enumerate}
\item[(a)] Each of these tests rejects with probability at most $1-\Phi(z-d/\tau)$ given $A$.
\item[(b)] If no label time lies in $F_s$, the unadjusted test that rejects when $D>z\tau$ attains this bound.
\item[(c)] If a label time lies in $F_s$, none of these tests attains it.
\end{enumerate}
\end{theorem}

Theorem~\ref{thm:place} covers every deterministic placement (validity given $A$ for that fixed placement), including splits that put some labels in the window and the rest outside: no such fixed placement can match an unadjusted check outside the footprint when comparing a common persistent change $d$. Tests that randomize the label placement and require Type~I error control only averaged over the randomized placement under a global null across all candidate times fall outside this fixed-placement class. The loss therefore stems from where the labels are taken, not from how the test corrects for selection. Because any test valid under unknown covariance is also valid at the true covariance, the upper bound in (a) and the strict gap in (c) hold for unknown-covariance tests as well; only exact attainment in (b) uses known $\sigma$. Two-sided moving-sum alarms are convex once conditioned on the alarm's sign, whereas nonconvex whole-record rules such as binary segmentation or deep detectors fall outside Lemma~\ref{lem:convex}, though isolation still protects their level (\S\,\ref{sec:isolate}). In the outer part of a local-maximum footprint the loss can be very small (Fig.~\ref{fig:placement}).

The proof, in the Appendix, rests on a general Gaussian fact (Lemma~\ref{lem:convex}): conditioning on a convex event $A$ cannot raise the power of a test between two normal laws with common covariance above the unconditional bound $1-\Phi(z-\Delta)$, and equality requires $A$ to be independent of the log-likelihood ratio. Without the equality characterization, this inequality is a special case of Theorem~13 of \citet{gopi2022private}. The case of equality and the minimum-Mahalanobis-distance null drift, which the placement rule needs, are treated in the Appendix. For Theorem~\ref{thm:place}, we pair the true law with a constant-$\mu$ null whose AI mean is shifted by $-b_td$, where $b_t=\cov(\hat Y_t,D)/\tau^2$, making the likelihood ratio depend on $D$ alone with $\Delta=d/\tau$. Outside the footprint $D$ is independent of $A$, giving (b); inside the footprint either $T_s$ (for a label in the scan window) or $T_s-T_{s\pm h}$ (for a label in the outer part of a local-maximum footprint) has nonzero covariance with $D$, preventing independence and giving (c).

Tests that stay in the window and allow for arbitrary drift condition on the alarm. Under Condition (G) with $\rho>0$ and known covariance, conditioning on $W_t=\hat Y_t-b_tD$ truncates $D$ to $[\kappa(W),\infty)$ and yields an exact $p$-value $p$ \citep{lee2016exact,andrews2024inference}; averaging over within-block label deviations, as in \citet{carrington2025improving}, gives an exact test $p^\ast$ at least as powerful as $p$ (with equality for threshold alarms; Section~\ref{sec:S2.6}). Selective inference ordinarily prefers conditioning to data splitting because the full dataset is already in hand \citep[\S\,3.2]{fithian2014optimal}, even for a correlated secondary variable \citep[\S\,IV.B]{andrews2024inference}. Here the labels have yet to be bought: with an unrestricted AI mean, footprint readings say nothing about $d$, so labels inside the footprint gain nothing to offset truncation.

\subsection{Isolation under any error law}\label{sec:isolate}

Theorem~\ref{thm:place} treats Gaussian errors with known covariance; the next result shows that isolation outside the footprint holds under any error law. The distance between two time sets is the smallest $|u-v|$ with $u$ in one and $v$ in the other.

\begin{proposition}\label{prop:isolation}
Let Condition (M) hold.
\begin{enumerate}
\item[(a)] Local rules. Let $\mathcal V$ be a fixed set of times at distance greater than $m_{\rm dep}$ from $F_s$. For every event $A$ determined by $\hat Y_{F_s}$ and $U$ with $\pr(A)>0$, the conditional law of $X_{\mathcal V}$ given $A$ is its unconditional law.
\item[(b)] Rules that use the whole record. Let $\mathcal S$ and $\mathcal V$ be sets of times, fixed in advance, at distance greater than $m_{\rm dep}$ from each other. Let the number $J$ of alarms, their locations, and for each alarm a set $\mathcal V_j\subset\mathcal V$ of verification times be functions of $\hat Y_{\mathcal S}$ and $U$. Given $(\hat Y_{\mathcal S},U)$, $X_{\mathcal V}$ has its unconditional law, so $p$-values computed on $\mathcal V_1,\ldots,\mathcal V_J$ by tests valid at fixed times remain valid given $(\hat Y_{\mathcal S},U)$ even when the sets $\mathcal V_j$ overlap (allowing Holm's procedure to control the familywise error rate and the procedure of \citet{benjamini2001control} to control the false discovery rate). If, moreover, $\mathcal V_1,\ldots,\mathcal V_J$ are more than $m_{\rm dep}$ apart, these $p$-values are independent given $(\hat Y_{\mathcal S},U)$, so that the procedure of \citet{benjamini1995controlling} controls the false discovery rate.
\end{enumerate}
\end{proposition}

We call labels and baselines isolated when their times lie in such a set $\mathcal V$. Apart from the dependence range in (M), no distributional assumption enters: labels may be binary or heavy-tailed, the AI mean may drift, and the check may be one-sided in the direction of the alarm. The buffer plays the part of the omitted gap in cross-validation for dependent series \citep{burman1994cross}. The whole footprint must be avoided: for labels in the outer part of a local-maximum footprint, $(s-2h,s-h]\cup(s+h,s+2h]$, and a rule that requires only $T_s\geq T_{s'}$, the inequality of Theorem~\ref{thm:naive}(a) is reversed (Proposition~\ref{prop:direction}). Under decaying dependence without finite range, the total variation distance between the conditional and unconditional laws at separation $k$ is at most $\{\beta(k)+\frac{1}{2}\beta(2k)\}/\pr(A)$, and at most $\beta(k)/\{2\pr(A)\}$ when $\mathcal V$ lies on one side of $F_s$ (Proposition~\ref{prop:beta}); this distortion vanishes whenever $\beta(k_n)/\pr(A_s)\to0$, so under geometric $\beta$-mixing $\beta(k)\leq C\theta^k$ a logarithmic buffer $k_n\asymp\log n$ suffices whenever $\pr(A_s)$ decays at most polynomially in $n$ (whereas arbitrarily adverse drift making $\pr(A_s)$ decay exponentially requires a wider buffer). For an online stopping time $\tau_{\rm stop}=\inf\{t:S_t>\lambda\}$ with one-sided footprint $\{1,\ldots,s\}$, future times beyond $\tau_{\rm stop}+m_{\rm dep}$ are automatically isolated under the sharper one-sided bound, whereas pre-alarm comparisons must rely on pre-monitoring baseline stretches not used to estimate the detector's scale or threshold, a known in-control mean, or pre-reserved checkpoints. Labels outside their own alarm's footprint may fall in a neighbour's footprint, leaving each check valid given its own alarm; simultaneous or cluster-level inference across merged episodes \citep{benjamini2007false} uses pre-search splitting as in (b).

Under short-range Gaussian dependence satisfying the symmetry and sign conditions below, the buffer is not merely a safeguard for validity: among separated label placements, the buffered footprint $F_s^{(m_{\rm dep})}=\{t:\mathrm{dist}(t,F_s)\leq m_{\rm dep}\}$ is itself the exact region where valid checks lose power.

\begin{proposition}\label{prop:buffered}
Let $(X_t)$ be a stationary Gaussian sequence satisfying Condition~(M) with $0\leq m_{\rm dep}\leq h/2$, known nonsingular joint covariance of $(X_1,\ldots,X_n)$ and symmetric nonnegative cross-autocovariance $\gamma(j)=\cov(\varepsilon_t,e_{t+j})=\gamma(-j)\geq0$ with $\gamma(0)>0$ and $\gamma(m_{\rm dep})>0$. Let $2h\leq s\leq n-2h$, let $A$ and its exact footprint $F_s$ be as in Theorem~\ref{thm:place}, and let $\mathcal L_-$ and $\mathcal L_+$ be fixed sets of $N$ label times each, before and after $s$, such that all $2N$ label times are more than $m_{\rm dep}$ apart, with $\mu$ constant on each block and $d>0$. Among tests based on $(Y_{\mathcal L},\hat Y)$ that reject with probability at most $\alpha/2$ given $A$ whenever $\mu$ takes a single value at the label times, whatever the AI mean, every test has power at most $1-\Phi(z-d/\tau)$ given $A$; the unadjusted test $\{D>z\tau\}$ attains this bound if $(\mathcal L_-\cup\mathcal L_+)\cap F_s^{(m_{\rm dep})}=\varnothing$, and no valid test attains it if any label time lies in $F_s^{(m_{\rm dep})}$.
\end{proposition}

Isolation carries two prices. First, it tests whether $\mu$ differs between the separated label blocks rather than at $s$ itself, missing brief events that end before the labels begin. Second, it needs room: for a footprint of half-width $w$ and $N$ labels per side, the plateaus of constant mean must last at least $w+m_{\rm dep}+N$ steps, or about $w+m_{\rm dep}+q(N+K)$ when $K$ baselines per side are spaced every $q$th time, roughly 90 days in \S\,\ref{sec:airquality}; for whole-record rules, pre-search splitting avoids footprint overlap at the cost of reducing the sample available to the detector (Section~\ref{sec:S6.6}).

\subsection{Regression and limited drift}\label{sec:levels}

Subtracting a multiple of the AI reading at the label times can improve precision, and might rescue an in-window check if drift is controlled. Let $\mathcal R_-$ and $\mathcal R_+$ be disjoint baseline blocks of $K$ times each, outside $F_s$ and disjoint from the label blocks, on which only $\hat Y_t$ is read. Put $x_t=\hat Y_t$ and
\[
D_\gamma=D-\gamma u,\qquad u=\{\bar x(\mathcal L_+)-\bar x(\mathcal R_+)\}-\{\bar x(\mathcal L_-)-\bar x(\mathcal R_-)\} .
\]

\begin{namedcond}{Condition (C)}
The mean $\mu$ is constant on $\mathcal L_-$ and on $\mathcal L_+$, and $m$ is constant on $\mathcal L_-\cup\mathcal R_-$ and on $\mathcal L_+\cup\mathcal R_+$.
\end{namedcond}

\begin{proposition}\label{prop:levels}
Let Condition (P) hold, let the rule be local at $s$ with $\pr(A_s)>0$, let the label and baseline blocks be fixed, and write $V(N,R)=(2\sigma^2/N)\{1-\rho^2(1-N/R)\}$ for positive integers $N$ and $R$.
\begin{enumerate}
\item[(a)] Labels outside. If $\mathcal L_\pm\cap F_s=\varnothing$ and (C) holds, then for every $\gamma$ the contrast $D_\gamma$ has the same law given $A_s$ as unconditionally, with mean $d$. Its variance is least at $\gamma=gK/(N+K)$, where it equals $V(N,N+K)$.
\item[(b)] Labels anywhere. Unconditionally $D_g$ has variance $V(N,K)$. If (C) and (L) hold, it has the same law given $A_s$ as unconditionally, with mean $d$. If (C) holds but (L) fails, then with $\chi_\perp(e)=E(\varepsilon_t\mid e_t=e)-ge$,
\[
E(D_g\mid A_s)-d=N^{-1}E\Bigl\{\sum_{t\in\mathcal L_+}\chi_\perp(e_t)-\sum_{t\in\mathcal L_-}\chi_\perp(e_t)\Bigm|A_s\Bigr\} .
\]
\item[(c)] Unequal AI means. If $m$ varies within the blocks named in (C), the mean of $D_\gamma$ in (a) changes by $-\gamma\Upsilon_s$ and that of $D_g$ in (b) by $-g\Upsilon_s$, where $\Upsilon_s=\{\bar m(\mathcal L_+)-\bar m(\mathcal R_+)\}-\{\bar m(\mathcal L_-)-\bar m(\mathcal R_-)\}$. If $m$ equals $m_-$ on $\mathcal R_-$ and $m_+>m_-$ on $\mathcal R_+$, and $m_-\leq m_t\leq m_+$ at every label time, then, for $g>0$,
\[
-g\Upsilon_s=g[\{m_+-\bar m(\mathcal L_+)\}+\{\bar m(\mathcal L_-)-m_-\}]\geq0 .
\]
\end{enumerate}
\end{proposition}

Outside the footprint, regression serves precision alone, with the prediction-powered slope $gK/(N+K)$ \citep{ji2026predictions}; baselines must still lie outside $F_s$, because after a threshold alarm in-window baselines restore the full bias of $D$ when labels also lie in the window and inject positive bias when labels lie outside (Proposition~\ref{prop:inbaseline}). Moving the labels does not cost precision when baselines are drawn from the same pool of outside readings, because an isolated label time counts as a baseline as well.

\begin{corollary}\label{cor:equal}
Let Condition (P) hold, let the rule be local at $s$ with $\pr(A_s)>0$, let $R>N$ AI readings per side be available outside $F_s$ in disjoint pools, and let $m$ be constant on each side over these readings and the label times. The contrast $D_g$ with labels in the scan window and all $R$ readings as baselines, and the contrast of least variance with labels at $N$ of the $R$ times and the other $R-N$ as baselines, both have variance $V(N,R)$. Under Condition (L) both have it given $A_s$ as well.
\end{corollary}

In practice the slope is estimated, and we studentize as in double sampling \citep{tamhane1978inference,engel1991increasing}; with normal errors the estimator $\hat d$ in the resulting statistic $T_{\rm out}$ has smaller variance than $D$ for $N\geq3$ if and only if $\rho^2>1/(2N-3)$ (Section~\ref{sec:S5.3}). Two practical refinements address departures from Condition~(C) and strict independence. First, dividing each outside pool of $N+K$ ordered times into $N$ consecutive strata and selecting one label at random per stratum cancels linear trends in expectation while bounding realized time imbalance to half a stratum width, making $E(\Upsilon_s)=0$ identically by design under arbitrary nonlinear or periodic outside drift (giving exact unbiasedness for fixed-slope regression; with an estimated slope $\hat g$, within-stratum nonlinear drift still adds an $O(N^{-1})$ design-variance term not captured by $\hat V_1+\hat V_2$, so $T_{\rm out}$ under stratified randomization is assessed numerically rather than calibrated unconditionally; Section~\ref{sec:S5.3}). Second, because interleaving baselines compresses the spacing of the AI pool relative to the labels, residual serial correlation can inflate $T_{\rm out}$; on a uniformly spaced grid under Condition~(C), replacing the two variance components by AR(1)-prewhitened Bartlett long-run variance estimates \citep{andrews1992improved,marriott1954bias} yields an autocorrelation-robust statistic $T_{\rm out}^{\rm HAC}$ that remains asymptotically valid under mixing when residual and pool errors are uncorrelated across lags (and standard normal whenever the finite-sample variance floors do not bind) with minimal power loss under independence (Proposition~\ref{prop:hac}, Section~\ref{sec:S5.3}). With $N=2$ labels per side the ordinary two-sample $t$ test is exact and more powerful at typical correlations, and Section~\ref{sec:S5.3} notes an exact Gaussian regression alternative for $N=3$ or strict multiple-testing levels.

When an alarm is raised by gradual drift or lands a few steps from a jump, the AI mean at in-window labels lags its new level on the baselines, so $-\Upsilon_s>0$ and Proposition~\ref{prop:levels}(c) tilts $D_g$ back towards the alarm. Theorem~\ref{thm:place} allows unrestricted drift; Proposition~\ref{prop:levels}(b) requires $\Upsilon_s=0$. The next theorem bridges the two by bounding the lag $0\leq-\Upsilon_s\leq B$, showing when staying in the window can beat moving outside.

\begin{theorem}\label{thm:drift}
Let Condition (G) hold with $\rho>0$ and known covariance, let $A$ be as in Theorem~\ref{thm:place}, and let $\mathcal L_-\subset H_s^-$ and $\mathcal L_+\subset H_s^+$ be fixed blocks of $N$ label times each, with $\mu$ constant on each block. Let $\mathcal R_-$ and $\mathcal R_+$ be fixed disjoint baseline blocks of $K$ times each outside the footprint on each of which the AI mean is constant, and let its lag at the label times satisfy $0\leq-\Upsilon_s\leq B$ for a given $B\geq0$.
\begin{enumerate}
\item[(a)] Consider the tests based on the labels and the AI series that reject with probability at most $\alpha/2$ given $A$ at every such AI mean whenever $\mu$ takes a single value at the label times. At a change $d>0$ with $\Upsilon_s=0$ each of them rejects with probability less than $1-\Phi(z-\Delta_B)$ given $A$, where
\[
\Delta_B^2=\frac{d^2}{\tau^2}+\frac{\max(0,\rho\sigma_ed/\sigma-B)^2}{(2\sigma_e^2/N)(1-\rho^2+N/K)} .
\]
\item[(b)] Let $R>N$ AI readings per side with a constant AI mean on each side be available outside the footprint, in disjoint pools. The regression check with isolated labels at $N$ of these times and the other $R-N$ as baselines, with $\mu$ constant on each label block and $\bar\mu_+-\bar\mu_-=d>0$, has power $1-\Phi\{z-d/V(N,R)^{1/2}\}$. It is more powerful than every test in (a) with $K=R$ if $B\geq B^\ast$, where, with $f=N/R$,
\[
B^\ast=\frac{\rho\sigma_ed}{\sigma}\Bigl[1-\Bigl\{1-\frac{f^2}{1-\rho^2+\rho^2f}\Bigr\}^{1/2}\Bigr] .
\]
\end{enumerate}
\end{theorem}

The null chosen in the proof of part (a) minimizes the unselected Mahalanobis distance within the allowed null class and has a direct interpretation: the gold-standard mean is flat, while in a symmetric realization the detector's mean at the label times falls short of its baseline plateaus by $\min(B,\rho\sigma_ed/\sigma)/2$ on each side, mimicking gradual drift (any decomposition with the same net lag $-\Upsilon_s$ gives the same contrast). Even when $B=0$ ($\Upsilon_s=0$), an in-window test can exploit the AI readings at the label times only up to $\Delta_0^2=d^2/V(N,N+R)$, slightly above $d^2/V(N,R)$ outside; at zero alternative lag, $B^\ast$ is a sufficient threshold guaranteeing that outside labels strictly win (without asserting that in-window tests win below $B^\ast$, since further shifting the null on unlabelled window times can tighten the conditional bound even further). Table~\ref{tab:drift_compare} evaluates these bounds in the design with $\rho=0.8$, $N=10$, $R=30$, $h=20$ and $d=\sigma$, where $B^\ast=0.082\sigma_e$ ($0.041\sigma_e$ per side when split symmetrically). Even without drift, the upper bound in the window exceeds the power outside by less than 3.4 percentage points (0.8730 against 0.8397), and after a threshold alarm the conditional Neyman--Pearson bound for this simple null pair falls to 0.860--0.864 at the four gaps in Table~\ref{tab:drift_compare}, leaving at most 2.5 percentage points at any of them.

Two structural features govern the size of $B^\ast$. First, as $f=N/R\to0$ with plentiful outside baselines, $B^\ast$ shrinks at rate $O(f^2)$ (falling to $0.009\sigma_e$ at $R=100$), whereas on tight plateaus with $f\to1$ it rises towards $\rho\sigma_ed/\sigma$ ($0.423\sigma_e$ at $R=12$). Second, even if the detector's mean is required to be constant across each entire half-window $H_s^\pm$ when $N<h$, the $h-N$ unlabelled window times act as internal baselines and yield a closed-form flat-window bound $\Delta_{B,{\rm flat}}^2$ bridging $d^2/V(N,R+h)$ at $B=0$ and $d^2/V(N,h)$ as $B\to\infty$ (Proposition~\ref{prop:flat}). Whenever $R>h$, isolated outside labels still strictly dominate once $B$ reaches $B^\ast_{\rm flat}$: in Table~\ref{tab:drift_compare}, the $B=0$ upper bound shifts only from 0.873 to 0.893, and $B^\ast_{\rm flat}=0.184\sigma_e$---still below one-tenth of a standard deviation per side.

\begin{table}[tbp]
\tbl{Power at a change of $d=\sigma$ under limited drift $0\leq-\Upsilon_s\leq B$ ($\rho=0.8$, $N=10$, $R=30$, $h=20$)}{%
\begin{tabular}{@{}lcccc@{}}
\toprule
 & \multicolumn{3}{c}{In scan window} & \\
Allowed lag $B$ (units of $\sigma_e$) & Upper bound & Flat-window bound & NP bound & Isolated outside \\
\midrule
0 & 0.873 & 0.893 & 0.860--0.864 & 0.840\\
$B^\ast=0.082$ ($0.041$ per side) & 0.840 & 0.869 & 0.821--0.826 & 0.840\\
$B^\ast_{\rm flat}=0.184$ ($0.092$ per side) & 0.794 & 0.840 & 0.764--0.773 & 0.840\\
0.30 & 0.742 & 0.810 & 0.695--0.708 & 0.840\\
Unrestricted & 0.609 & 0.774 & 0.459--0.501 & 0.840 (0.609 unadjusted)\\
\bottomrule
\end{tabular}}
\label{tab:drift_compare}
\begin{tabnote}
Upper bound: $1-\Phi(z-\Delta_B)$ of Theorem~\ref{thm:drift}(a) with $K=R$ (sufficient threshold $B^\ast$ at zero alternative lag). Flat-window bound: $1-\Phi(z-\Delta_{B,{\rm flat}})$ when $m_t$ is constant across each entire half-window $H_s^\pm$ (Proposition~\ref{prop:flat}). NP bound: range over the four gaps $\omega_s=0,1.5,3,5$ of the exact conditional Neyman--Pearson power for the simple null pair of Theorem~\ref{thm:drift}(a) (which minimizes unselected Mahalanobis distance) after a threshold alarm. Isolated outside: regression with $N=10$ labels and $R-N=20$ baselines per side, or the unadjusted check.
\end{tabnote}
\end{table}

\subsection{Choosing a design}\label{sec:design}

Inside the scan window, an unadjusted check is tilted towards the alarm, regression requires linear errors and an AI mean matching the outside baselines, and conditional tests require known Gaussian covariance and lose power by Theorem~\ref{thm:place}. Outside the footprint, an unadjusted check keeps the level that it has without an alarm, under any error law and any drift, while regression matches the in-window variance of Corollary~\ref{cor:equal} without assuming linearity or a constant AI mean inside the window.

\medskip\noindent\textit{Procedure for checking an alarm}
\begin{enumerate}
\item[1.] Write down the alarm's footprint; if the rule uses the whole record, reserve label times before searching.
\item[2.] Set the buffer so that the verification block $(Y_{\mathcal L_\pm},\hat Y_{\mathcal R_\pm})$ is independent of the footprint block $\hat Y_{F_s}$ (Proposition~\ref{prop:isolation}); pairwise lag-by-lag independence is not enough, and under decaying dependence the conditional distortion scales as $\beta(k)/\pr(A_s)$ (Proposition~\ref{prop:beta}), requiring a wider buffer when dependence persists or alarms are rare.
\item[3.] Place $N$ labels and $K$ baselines per side beyond the buffer, spaced for independence; taking $K=2N$ captures two-thirds of the maximum variance reduction (41\% at $\rho=0.8$ and 7\% at $\rho=0.4$ with estimated slope and $N=10$). Interleaving baselines symmetrically around labels cancels linear trends in $m$, while drawing one label at random per consecutive stratum of $(N+K)/N$ candidate times gives exact expected balance $E(\Upsilon_s)=0$ under nonlinear or periodic outside drift (Section~\ref{sec:S5.3} discusses the associated $O(N^{-1})$ design variance when the slope is estimated).
\item[4.] Separate precision gain from level calibration. Under independent Gaussian errors and Condition~(C), estimated-slope regression reduces variance over the unadjusted contrast for $N\geq3$ if and only if $\rho^2>1/(2N-3)$ (Proposition~\ref{prop:estslope}(b)); otherwise use the unadjusted test. For level calibration, $T_{\rm out}$ is asymptotically valid under independent spaced pools (Proposition~\ref{prop:estslope}(a)) and $T_{\rm out}^{\rm HAC}$ is asymptotically valid under mixing on uniformly spaced grids with cross-lag orthogonality (Proposition~\ref{prop:hac}), while strict multiple-testing levels at small $N$ can use the exact Gaussian regression test of Section~\ref{sec:S5.3} (or the exact two-sample $t$ test at $N=2$).
\item[5.] Report the rejections against the alarm beside the confirmations. Where the gold-standard mean does not differ between the outside blocks ($d_s=0$) and the conditional null distribution of the test statistic given the alarm is symmetric across directions, an isolated check rejects equally often in both directions, so the expected number of rejections against the alarms is at least the expected number of false confirmations. Counts from the window give no such bound.
\end{enumerate}

Where plateaus are too short for labels beyond the footprint, pre-reserved times with interleaved baselines or a shorter scan half-window may still fit (Section~\ref{sec:S6.6}); otherwise the check must stay in the window, where labels at the far ends give higher conditional power and less drift bias than labels next to $s$ under the local-maximum alarms and monotone drift regimes studied here (whereas for threshold alarms $p^\ast=p$ and truncation depends only on $N$ and the gap), and randomized selective inference \citep{tian2018selective} offers a direction when covariance is unknown.
\section{Simulation study}\label{sec:sim}

\subsection{Inside and outside the footprint}\label{sec:simrates}

We first compare labels inside the scan window with labels outside the footprint, or at reserved times, for several alarm rules and error laws, with $h=20$, uniform threshold 3, $N=10$ labels per side, $\rho=0.8$ and known scales (Section~\ref{sec:S6}). Binary labels threshold the Gaussian gold-standard reading at 0.5. Each row of Table~\ref{tab:sim_rates} averages over 59\,400 to 111\,931 alarms.

\begin{table}[tbp]
\tbl{Rejection rates (\%) after a false alarm, in its direction and against it; the nominal rate is 2.5 each}{%
\begin{tabular}{@{}llcccc@{}}
\toprule
 & & \multicolumn{2}{c}{Labels in window} & \multicolumn{2}{c}{Labels outside}\\
Alarm rule & Errors & With & Against & With & Against\\
\midrule
Threshold, $\omega_s=3$ & Gaussian & 45.1 & 0.0 & 2.5 & 2.5 \\
Threshold, $\omega_s=3$ & Binary$^{a}$ & 18.5 & 0.0 & 1.4 & 1.3 \\
Threshold, no buffer & Autoregressive$^{b}$ & 50.9 & 0.0 & 3.5 & 1.7 \\
Threshold, buffer 5 & Autoregressive$^{b}$ & 50.9 & 0.0 & 2.6 & 2.4 \\
Local maximum, no change & Gaussian & 49.5 & 0.0 & 2.6 & 2.5 \\
Local maximum near a jump$^{c}$ & Gaussian & 7.3 & 0.4 & 2.5 & 2.5 \\
Segmentation, all times$^{d}$ & Gaussian & 36.6 & 0.0 & 11.5 & 0.2 \\
Segmentation, even times$^{d}$ & Gaussian & 41.7 & 0.0 & 2.5 & 2.5 \\
\bottomrule
\end{tabular}}
\label{tab:sim_rates}
\begin{tabnote}
$N=10$, $h=20$, $\rho=0.8$, threshold 3, known scales; Monte Carlo standard errors at most 0.2. $^{a}$ The same test without selection rejects at 1.4\% in each direction. $^{b}$ First-order autoregressive errors with coefficient 0.5, innovation correlation 0.8, threshold 3 in long-run units and exact contrast standard error; results for coefficient 0.7 and estimated-slope $T_{\rm out}^{\rm HAC}$ appear in Table~\ref{tab:sim_dependence}. $^{c}$ Jump of $1.5\sigma_e$ in the AI mean, alarms within $h$ of it. $^{d}$ Labels outside: 20 to 30 time points from the alarm when all times are searched, at reserved odd times when the even times are searched.
\end{tabnote}
\end{table}

Inside the window every rule and error law over-confirms false alarms and suppresses opposite rejections, as Theorem~\ref{thm:naive}(a) guarantees for threshold and local-maximum alarms. Outside the footprint both rates return to those of the same test without selection, for Gaussian and for binary labels. Avoiding only the window is not enough: the ten labels just past the window of a local maximum, still inside its footprint, tilt the opposite way near an AI jump, confirming 1.3\% and rejecting against the alarm at 4.2\% (Table~\ref{tab:sim_localmax}). After whole-record binary segmentation, labels 20 to 30 steps away still confirm 11.5\% of false alarms; reserving odd times for labels and searching even times restores the 2.5\% level. With first-order autoregressive errors ($\phi=0.5$) at the same threshold 3 in long-run units and no buffer, a two-sided 5.2\% rate masks 3.5\% confirmations and 1.7\% opposite rejections; a five-step buffer removes the asymmetry, while $\phi=0.7$ requires a ten-step buffer. For outside regression, $T_{\rm out}^{\rm HAC}$ restores the 5\% level even at consecutive spacing, where $T_{\rm out}$ inflates to 15.1\% (Table~\ref{tab:sim_dependence}).

\subsection{Correcting in place or moving the labels}\label{sec:four}

We next compare remedies at local-maximum alarms in series of 240 steps across six regimes: no change; an AI jump of $1.5\sigma_e$; gradual AI drift of $1.5\sigma_e$ over 40 steps; a wide curved AI drift extending across both the scan window and the outside blocks; a persistent true change of $\sigma$ paired with the AI jump; and a brief 30-step true change usually ending before the outside blocks begin (Table~\ref{tab:sim_remedies}, Section~\ref{sec:S6.7}). Each check uses $N=10$ labels and at most $R=30$ outside AI readings per side, with estimated slope and variances except for the exact test $p^\ast$ of Section~\ref{sec:S2.6}, which uses the true covariance.

\begin{table}[tbp]
\setlength{\tabcolsep}{4pt}
\tbl{Directional confirmation rates (\%) of local-maximum alarms, by place of the labels and correction; the nominal rate is 2.5 in the first four rows of each block and the last two rows give post-alarm confirmation rates}{%
\begin{tabular}{@{}llcccccccc@{}}
\toprule
 & & \multicolumn{3}{c}{In window, next to $s$} & \multicolumn{3}{c}{In window, far ends} & \multicolumn{2}{c}{Outside}\\
Errors & Means & Unadj. & Regr. & Cond. & Unadj. & Regr. & Cond. & Unadj. & Regr.\\
\midrule
Gaussian & Nothing changes & 45.9 & 3.1 & 2.5 & 38.7 & 3.0 & 2.6 & 2.4 & 2.5 \\
 & AI jump only & 6.9 & 11.0 & 2.4 & 4.4 & 2.7 & 2.4 & 2.5 & 2.5 \\
 & Gradual AI drift (40 steps) & 16.3 & 70.8 & 2.5 & 9.3 & 22.8 & 2.5 & 2.4 & 2.5 \\
 & Wide curved AI drift$^{a}$ & 26.1 & 74.3 & 2.4 & 17.5 & 44.9 & 2.6 & 2.5 & 2.7 (2.6) \\
 & Persistent true change & 62.5 & 82.3 & 41.7 & 65.9 & 79.6 & 51.5 & 56.0 & 80.6 (80.7) \\
 & Brief true change (30 steps)$^{b}$ & 63.2 & 1.4 & 42.0 & 65.8 & 1.0 & 51.2 & 2.5 & 2.7 (2.7) \\[3pt]
Binary & Nothing changes & 24.9 & 3.8 & 2.2 & 20.8 & 3.6 & 2.2 & 1.9 & 2.6 \\
 & AI jump only & 4.5 & 7.1 & 2.1 & 3.0 & 2.7 & 1.7 & 1.8 & 2.5 \\
 & Gradual AI drift (40 steps) & 9.4 & 36.1 & 2.3 & 5.7 & 12.1 & 2.2 & 1.8 & 2.5 \\
 & Wide curved AI drift$^{a}$ & 13.9 & 39.5 & 2.3 & 10.2 & 22.2 & 2.2 & 1.8 & 2.4 (2.8) \\
 & Persistent true change & 43.5 & 54.9 & 33.8 & 46.4 & 52.6 & 39.2 & 38.5 & 51.3 (51.4) \\
 & Brief true change (30 steps)$^{b}$ & 44.1 & 4.9 & 34.5 & 46.6 & 4.8 & 39.4 & 1.9 & 2.4 (2.4) \\
\bottomrule
\end{tabular}}
\label{tab:sim_remedies}
\begin{tabnote}
$N=10$ labels per side, $h=20$, threshold 3, $\rho=0.8$ before any thresholding. Unadj.: two-sample $t$ test. Regr.: regression with estimated slope and variances, with 30 baselines per side for labels in the window and 20 for labels outside (parentheses: stratified-randomized outside placement, \S\,\ref{sec:levels}; the persistent-change outside regression entries show the same-batch paired comparison of interleaved vs.\ randomized placement, while the original batch gives 80.4\% for Gaussian and 51.5\% for binary, Section~\ref{sec:S6.7}). Cond.: the sharper conditional test $p^\ast$ of \S\,\ref{sec:place}, with known covariance ($M=500$ in the four original rows; $M=250$ in rows $^{a}$, $^{b}$ and randomized runs). $^{a}$ Smooth drift $m_t=1.5\sigma_e\Phi\{(t-120)/30\}$ extending through both the scan window and the outside blocks. $^{b}$ Pulse of duration 30 steps ($\mu_t=\sigma$, $m_t=1.5\sigma_e$ on $121\leq t\leq 150$), ending before the outside blocks begin at over 99\% of alarms (for $100\leq s\leq 108$, about 0.7\% of alarms, the fixed outside block touches times 142--150, and far-end in-window blocks can straddle time 120, so placements do not share identical effective $d$). Standard errors at most 0.2 (0.23 in the brief-change rows and 0.4 in the wide-drift rows, with 17\,644--100\,316 alarms per row).
\end{tabnote}
\end{table}

For Gaussian errors, regression in place repairs size when nothing changes, but fails under drift: next to $s$ it confirms 11.0\% of false alarms at an abrupt AI jump, 70.8\% under 40-step gradual drift and 74.3\% under wide curved drift, and at the far ends it still confirms 22.8\% and 44.9\%. The test $p^\ast$ holds size across all drift regimes and pays in power on persistent changes, confirming 51.5\% at the far ends and 41.7\% next to $s$, below the 56.0\% of the unadjusted two-sample $t$ test outside, as Theorem~\ref{thm:place} leads one to expect. Isolated regression keeps size near 2.5\% across every null and drift regime---even when curved drift passes directly through the outside blocks (2.7\% interleaved, 2.6\% with stratified randomization)---and raises directional confirmation on persistent changes to 80.4\% in the base run (80.6\% interleaved against 80.7\% randomized in the paired batch of Section~\ref{sec:S6.7}), matching the 79.6\% of far-end regression (Corollary~\ref{cor:equal}); the 82.3\% next to $s$ includes the drift bias of Proposition~\ref{prop:levels}(c). The brief 30-step pulse exposes the mirror limitation: because the pulse ends before the isolated blocks start at over 99\% of alarms, outside checks confirm at only 2.5\%--2.7\%, and in-window regression collapses to 1.0\%--1.4\% because outside baselines sit past the pulse and subtract the signal via Proposition~\ref{prop:levels}(c), so only in-window conditional $p^\ast$ retains substantial confirmation rate (51.2\% at the far ends) while controlling null size across the drift rows (same-$d$ power comparisons appear in Fig.~\ref{fig:placement} and Table~\ref{tab:drift_compare}). Binary labels show the same pattern across all six regimes. Further checks of $T_{\rm out}$, $T_{\rm out}^{\rm HAC}$, rare binary labels, strict levels, $\rho=0.4$, plug-in calibrated $p^\ast$, unknown local-maximum scales and short plateaus appear in Sections~\ref{sec:S6.4}--\ref{sec:S6.7}.

\section{Applications}\label{sec:apps}

\subsection{Sleep spindles}\label{sec:spindles}

\begin{figure}[tbp]
\centering
\figwidth=0.92\linewidth
\includegraphics[width=\figwidth]{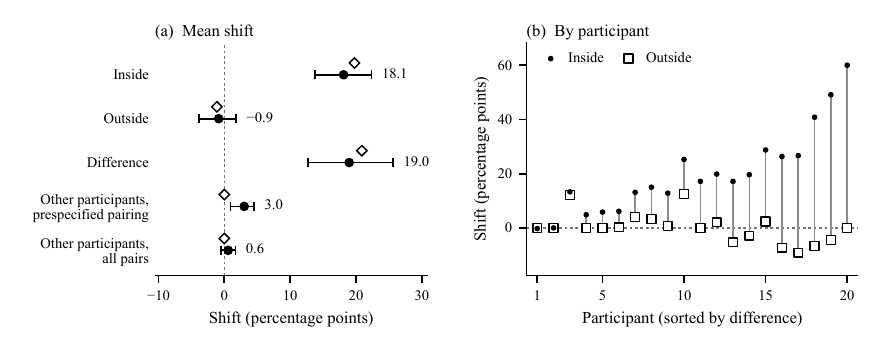}
\caption{Shift of expert markings in the direction of the alarm at 216 sleep-spindle alarms, centred at participant-and-reference means. (a) Mean shift inside the scan window, outside the footprint and their difference, with 95\% bootstrap intervals, plus other-participant controls. Circles: estimates; diamonds: calibration-slope predictions (zero for controls). (b) Means for the 20 participants, sorted by the difference.}\label{fig:sleep}
\end{figure}

This study asks whether blind expert labels lean towards an automated alarm inside the scan window and stop leaning once moved outside its footprint (Theorem~\ref{thm:naive} and Proposition~\ref{prop:isolation}). Across 216 sleep-spindle alarms, centred expert markings shift by 18.1 percentage points in the direction of the alarm inside the scan window, matching an out-of-sample calibration prediction of 19.8, against $-0.9$ percentage points outside the footprint, a difference of 19.0 points (95\% interval 12.7 to 25.7; Fig.~\ref{fig:sleep}).

In the Massive Online Data Annotation study \citep{lacourse2020moda,dataset-moda}, trained technologists marked 0.5- to 2-second sleep spindles on 25-second electroencephalogram displays years before the detector SUMOv2 was trained on separate participants \citep{grieger2026sleep,dataset-sumov2}; the experts were blind to the detector, yet both read the same waveform. On each display we set one technologist aside at random to supply labels and took the majority of an odd panel of other viewers as reference, centring both labels and the detector's 0.1-second binary output at their participant-and-reference means away from the alarm (Section~\ref{sec:S7}). Twelve calibration participants gave a 1-second block correlation of 0.40 (95\% interval 0.28 to 0.51) and slope 0.474; in the other 24 participants, local-maximum alarms ($h=1$~s, threshold 3, footprint about $\pm 2$~s) yielded 216 alarms across 20 participants (from 126 detected spindles) with room for isolated blocks starting 1~s beyond the footprint.

Pairing other participants as a negative control gives 0.6 percentage points ($-0.5$ to 1.7) averaged over all partners and 3.0 (0.9 to 4.5, exceeded by 41 of 2000 random pairings across the 11 pairs) in the prespecified pairing (Section~\ref{sec:S7.3}). At the 57 alarms whose reference shows no spindle anywhere, an in-window two-proportion $z$ test rejects 23 times, all with the alarm, against four rejections outside (two each way) and a matched baseline rate near 6\%; because another technologist marked a spindle in the window at 53 of the 57 and at all 23 confirmed, shared misreadings and faint missed spindles remain mixed (Section~\ref{sec:S7.3}, Table~\ref{tab:sleep_alarms}). At 110 alarms with a clear reference spindle, in-window checks confirm 100 whereas outside checks reject 24 times and only nine with the alarm, because a 1-second burst ends before isolated blocks begin. Beyond the footprint the shift is gone. Brief bursts leave no room to move the labels, however, and have to be checked in the window, where an unadjusted check is tilted and the corrections of \S\,\ref{sec:isolation} need assumptions that binary markings meet only approximately.

\subsection{Air-quality monitors}\label{sec:airquality}

This study asks how the workflow of \S\,\ref{sec:design} operates on long autocorrelated records that leave room for isolation, and how rejection directions differ inside the scan window and outside the footprint. Across 126 alarms (46 14-day episodes across six cities), an in-window check rejects 101 times (80.2\%, city-clustered standard error 5.8 percentage points; 30:0 on the chronologically earliest alarm of each episode, invariant across all 17 same-day ties), all 101 with the alarm and zero against it, matching a 94.1\% all-with-alarm rate in simulated constant-mean series with the same autocorrelation. Outside the footprint, the prewhitened autocorrelation-robust check $T_{\rm out}^{\rm HAC}$ rejects 35 times (27.8\%, city-clustered standard error 8.7 points), 30 with the alarm and five against it (16 of 46 episodes; 6:2 on earliest alarms per episode under alphabetical sensor tie-breaking, ranging 6--8 with and 1--3 against across all same-day ties), whereas at windows placed every ten days without regard to alarms rejections split evenly, 58 with the seven-day sensor contrast and 60 against it across the 425 windows with a defined contrast (27.8\%; 28.4\% across all 559 ten-day windows).

Two public archives of the U.S. Environmental Protection Agency pair low-cost fine-particle sensors with regulatory monitors at the same sites \citep{dataset-epa-ltpp,dataset-epa-amt}; here the sensor serves as a proxy for an automated detector, the monitor for the expert and daily air variation for shared noise. Local-maximum alarms use a seven-day log-scale moving-sum contrast reaching twice a pilot-site scale, and isolated checks take $N=8$ labels and $K=16$ baselines per side spaced at least three days apart beyond a five-day buffer, comparing spans roughly 110 days apart; full design details and sensitivity to the initial protocol appear in Section~\ref{sec:S8.1}. In six cities the three-day design fits at 126 of 259 alarms, and at each alarm an average of 10.3 of the 16 label days lie in another alarm's footprint. Because missing days make at least one side's realized spacing non-uniform at 94 of the 126 six-city alarms and 17 of the 24 second-archive alarms, departing from the uniform-grid assumption of Proposition~\ref{prop:hac}, the air-quality records serve as a descriptive illustration of nominal interval precision and benchmark error rather than a proof of realized coverage.

In regular-grid autoregressive simulations matched to the two archives, $T_{\rm out}^{\rm HAC}$ removes the 6.5\%--9.7\% size inflation of unadjusted $T_{\rm out}$, holding simulated levels at 5.0\%--5.4\% (Section~\ref{sec:S8.2}). In the six cities, $T_{\rm out}^{\rm HAC}$ narrows nominal 95\% intervals in every city to a median width ratio of 0.709 (0.628--0.803) and the regression point estimate lowers benchmark mean absolute error from 0.141 to 0.090; independent per-side stratified-randomized placement gives virtually identical nominal precision (width ratio 0.708, 26.9\% rejections). In the second archive (24 of 59 alarms), where detrended lag-three autocorrelation is stronger (0.13 against 0.02, and 0.25 within spans without detrending), $T_{\rm out}^{\rm HAC}$ widens nominal intervals accordingly (median width ratio 1.015 against 0.726 for $T_{\rm out}$, while the regression point estimate still cuts benchmark mean absolute error by 34\%) and reduces rejections from 14 (7:7) to six (5:1). Tightening the spacing to two days under $T_{\rm out}^{\rm HAC}$ recovers 170 of 259 alarms (66\% against 49\%) at 87-day separation, with a nominal width ratio of 0.765 and a higher rejection rate at alarms (29.4\%, 37:13) than at ten-day windows (22.4\%). Moving outside thus breaks the 101:0 in-window echo lock-in and makes opposite rejections visible, at the price of testing multi-month stretches rather than seven-day spikes and losing alarms without enough room.

\section{Discussion}\label{sec:discussion}

New data are the usual safeguard against testing a hypothesis on the data that suggested it. When detector and expert read the same record, new data are not enough: neither blinding the expert nor buying more labels in the window removes the error that they share. What helps is the place of the labels. The analyst writes down the footprint and the range of dependence, and labels outside both if the claimed change lasts that far. For independent Gaussian errors with nonzero contemporaneous correlation, known covariance and arbitrary drift, no fixed-placement check valid given the alarm with a label in the footprint attains the power of an unadjusted check outside it for a common persistent change (Theorem~\ref{thm:place}), and under the $m_{\rm dep}$-dependent Gaussian conditions of Proposition~\ref{prop:buffered} ($0\leq m_{\rm dep}\leq h/2$, separated labels, symmetric nonnegative cross-lag covariance with $\gamma(0),\gamma(m_{\rm dep})>0$) the exclusion region extends to the buffered footprint; even under limited drift at zero alternative lag, any in-window advantage is small and in our benchmark of Table~\ref{tab:drift_compare} outside labels are guaranteed to win once allowed lag reaches a sufficient threshold of $0.041\sigma_e$ per side when split symmetrically (Theorem~\ref{thm:drift}, Proposition~\ref{prop:flat}). Under other error laws isolation keeps the unselected level (Proposition~\ref{prop:isolation}); stratified randomization removes expected imbalance under nonlinear outside drift (Section~\ref{sec:S5.3}), and prewhitened variance estimation targets residual autocorrelation on regular grids (Proposition~\ref{prop:hac}).

The limitations are geometric and statistical. Isolation requires plateaus at least as long as half the footprint, the buffer and a label block together, and tests a difference between separated blocks rather than a brief event at $s$ (as both the 30-step pulse of Table~\ref{tab:sim_remedies} and the 1-second spindles of \S\,\ref{sec:spindles} illustrate). Deep detectors that ingest long signal windows can induce dependence across the whole window, and empirical zero correlation does not rule out nonlinear dependence beyond a chosen buffer (Section~\ref{sec:S4.2}).

Two theoretical directions remain open. First, Theorems~\ref{thm:place} and~\ref{thm:drift} and Proposition~\ref{prop:buffered} establish power bounds and drift thresholds under known Gaussian covariance; extending these optimality results to unknown error distributions, or to binary labels, is open. Second, under a fixed labelling budget across many alarms, choosing which alarms to verify, how many labels to allocate and how far outside the footprint to place them links our design problem to active inference \citep{zrnic2024active}, which does not yet account for dependence between an alarm and nearby labels.

\section*{Declaration of the use of generative AI and AI-assisted technologies}
During the preparation of this paper, the authors utilized Claude (Anthropic) to improve the spelling, grammar, formatting and flow of the manuscript, and assist code for simulating experiment which was reviewed and verified by the authors for accuracy.

\section*{Funding and competing interests}
The authors received no specific funding for this work and declare no competing interests.

\section*{Data and code availability}
The markings of the Massive Online Data Annotation study \citep{dataset-moda}, the SUMOv2 predictions \citep{dataset-sumov2} and the archives of the U.S. Environmental Protection Agency \citep{dataset-epa-ltpp,dataset-epa-amt} are publicly available; replication code and derived data are provided in the accompanying replication archive and are available from the corresponding authors upon request.

\section*{Supplementary material}
The Supplementary Material (Sections~\ref{sec:S1}--\ref{sec:S8} below) includes the remaining proofs, results under serial dependence, and further details of the simulations and the two applications.

\appendix
\section*{Appendix}
\addcontentsline{toc}{section}{Appendix}
\setcounter{lemma}{0}
\renewcommand{\thelemma}{A\arabic{lemma}}
\renewcommand{\theHlemma}{A\arabic{lemma}}

\begin{lemma}\label{lem:convex}
Let $P_0$ and $P_1$ be normal laws on $\mathbb R^p$ with different means and a common nonsingular covariance matrix, let $\Delta$ be the Mahalanobis distance of the means, and let $X$ be the standardized log-likelihood ratio, which is $N(0,1)$ under $P_0$ and $N(\Delta,1)$ under $P_1$. Let $A$ be a convex event of positive probability. A test that rejects with probability at most $\alpha/2$ under $P_0$ given $A$ rejects with probability at most $1-\Phi(z-\Delta)$ under $P_1$ given $A$, and it can attain this bound only if $A$ is independent of $X$.
\end{lemma}

\begin{proof}
The likelihood ratio is $\exp(\Delta X-\Delta^2/2)$, and the law of the data given $X$ is identical under $P_0$ and $P_1$. Applying an invertible linear transformation maps the Gaussian vector to $(X,Z)$ with $Z\sim N(0,I_{p-1})$ independent of $X$ and sends $A$ to a convex subset of $\mathbb R\times\mathbb R^{p-1}$; hence $\Lambda(x)=\pr(A\mid X=x)$ is log-concave by Pr\'ekopa's theorem \citep[Theorem~3.3]{saumard2014log} on this nondegenerate product space. By the Neyman--Pearson lemma given $A$, any level-$\alpha/2$ test under $P_0(\cdot\mid A)$ rejects under $P_1(\cdot\mid A)$ with probability at most $P_1(X>q\mid A)$, where $P_0(X>q\mid A)=\alpha/2$. Put $\eta=q-z$ and let $\nu$ be the $N(\eta,1)$ law, which also gives probability $\alpha/2$ to $(q,\infty)$. Given $A$, the density of $X$ under $P_0$ divided by that of $\nu$ is $R(x)\propto\Lambda(x)e^{-\eta x}$, which is log-concave, and $\int(R-1)\,{\rm d}\nu=0$ over $(q,\infty)$ and over $(-\infty,q)$.

If $R$ is constant almost everywhere, the two laws agree and the bound $1-\Phi(z-\Delta)$ is attained. Then $\Lambda(x)$ is a multiple of $e^{\eta x}$ almost everywhere; since $0\leq\Lambda(x)\leq1$, we must have $\eta=0$ and $\Lambda$ constant, so $A$ is independent of $X$. If $R$ is not constant, it cannot equal one almost everywhere on either side of $q$, because log-concavity would force $R\leq1$ on the other side and the zero integral would make $R$ constant. Hence $R-1$ changes sign on both sides of $q$, and by log-concavity there are $x_1<q<x_2$ with $R\geq1$ on $(x_1,x_2)$ and $R\leq1$ outside, strictly on sets of positive measure. Because $e^{\Delta x}$ is strictly increasing,
\begin{align*}
\int_q^\infty(R-1)e^{\Delta x}\,{\rm d}\nu&=\int_q^\infty(R-1)(e^{\Delta x}-e^{\Delta x_2})\,{\rm d}\nu<0,\\
\int_{-\infty}^q(R-1)e^{\Delta x}\,{\rm d}\nu&=\int_{-\infty}^q(R-1)(e^{\Delta x}-e^{\Delta x_1})\,{\rm d}\nu>0 .
\end{align*}
Multiplying by $e^{\Delta x}$ turns the two laws, up to normalizing constants, into the law of $X$ under $P_1$ given $A$ and into $N(\eta+\Delta,1)$, so $P_1(X>q\mid A)<1-\Phi(q-\eta-\Delta)=1-\Phi(z-\Delta)$.
\end{proof}

\begin{proof}[Proof of Theorem~\ref{thm:naive}(a)]
First, the indicator of $A$ is nondecreasing in $e_t$ for $t\in H_s^+$ and nonincreasing for $t\in H_s^-$, whatever the other AI errors. Up to a common positive factor every scan $T_{s'}$ has coefficients $-1$, $0$ and $1$, while $T_s$ has $1$ on $H_s^+$ and $-1$ on $H_s^-$, so $T_s-T_{s'}$ and $T_s+T_{s'}$ have nonnegative coefficients on $H_s^+$ and nonpositive coefficients on $H_s^-$, with $m_t$ entering as additive constants. Thus $A$ is an intersection of events monotone in the stated directions. Second, $1_{\{D-d>c\}}$ is nondecreasing in $\varepsilon_t$ on $\mathcal L_+$ and nonincreasing on $\mathcal L_-$. Because $1_A$ depends only on $e$ and $1_{\{D-d>c\}}$ only on $\varepsilon$, conditioning on the remaining pairs preserves coordinatewise monotonicity in each pair $(e_t,\varepsilon_t)$ in turn; applying Theorem~1 of \citet{lehmann1966some} inductively across the $2N$ independent label pairs yields $\pr(A\cap\{D-d>c\})\geq\pr(A)\,\pr(D-d>c)$.
\end{proof}

\begin{proof}[Proof of Theorem~\ref{thm:place}]
(a) Let $P_1$ be the joint normal law of $(Y_{\mathcal L},\hat Y)$ under the given means, and let $P_0$ have the same covariance with gold-standard mean shifted by $-d/2$ on $\mathcal L_+$ and $+d/2$ on $\mathcal L_-$ (hence constant over the labels) and AI mean $m_t-b_td$, where $b_t=\cov(\hat Y_t,D)/\tau^2$. Then $D$ is uncorrelated with, hence independent of, $Y_t-D/2$ on $\mathcal L_+$, $Y_t+D/2$ on $\mathcal L_-$ and $W_t=\hat Y_t-b_tD$, all of which share the same law under $P_0$ and $P_1$. Thus the standardized log-likelihood ratio is $X=D/\tau$ with $\Delta=d/\tau$. The alarm $A$ is an intersection of linear half-spaces in $\hat Y$, hence convex, with $\pr(A)>0$ under Condition (G), so Lemma~\ref{lem:convex} gives the bound $1-\Phi(z-d/\tau)$.

(b) When $(\mathcal L_-\cup\mathcal L_+)\cap F_s=\varnothing$, $D$ is independent of $A$, and the unadjusted test $\{D>z\tau\}$ has level $\alpha/2$ and power $1-\Phi(z-d/\tau)$ given $A$.

(c) By Lemma~\ref{lem:convex}, attainment requires $A$ to be independent of $D$. Suppose first that some label lies in the scan window $H_s^-\cup H_s^+$. Because $\mathcal L_-$ precedes $s$ and $\mathcal L_+$ follows $s$, every label in the window contributes with the same sign to $\cov(T_s,D)=\rho\sigma\{|\mathcal L_+\cap H_s^+|+|\mathcal L_-\cap H_s^-|\}/\{N(2h)^{1/2}\}\neq0$. Writing $T_s=aD+U_s$ with $a\neq0$ and $U_s$ independent of $D$, $\pr(A\mid D=x)\leq\pr(T_s>\lambda\mid D=x)\to0$ as $ax\to-\infty$, so $A$ is not independent of $D$. Suppose next that $A$ is the local-maximum alarm, no label lies in the scan window, and at least one label of $\mathcal L_+$ lies in $(s+h,s+2h]$ (the case $\mathcal L_-\cap(s-2h,s-h]\neq\varnothing$ is symmetric via $T_s-T_{s-h}\geq0$). Since $2h\leq s\leq n-2h$, the requirement $T_s-T_{s+h}\geq0$ enters $A$. Its coefficients vanish on $(s-2h,s-h]$ and equal $-\{\sigma_e(2h)^{1/2}\}^{-1}$ on $(s+h,s+2h]$, giving $\cov(T_s-T_{s+h},D)=-\rho\sigma|\mathcal L_+\cap(s+h,s+2h]|/\{N(2h)^{1/2}\}\neq0$. Hence $\pr(A\mid D=x)\leq\pr(T_s-T_{s+h}\geq0\mid D=x)\to0$ in one tail, again ruling out independence.
\end{proof}

\begin{proof}[Proof of Proposition~\ref{prop:buffered}]
Because all $2N$ label times are more than $m_{\rm dep}$ apart, Condition~(M) makes $(\varepsilon_t)_{t\in\mathcal L_-\cup\mathcal L_+}$ mutually independent, so $D\sim N(d,\tau^2)$ with $\tau^2=2\sigma^2/N$ and $\cov(Y_t,D)=\pm\tau^2/2$ on $\mathcal L_\pm$. Define $P_0$ with the same nonsingular covariance as $P_1$, gold-standard mean shifted by $-d/2$ on $\mathcal L_+$ and $+d/2$ on $\mathcal L_-$, and AI mean $m_t-b_td$ where $b_t=\cov(\hat Y_t,D)/\tau^2$ for all $t=1,\ldots,n$. Then $Y_{\mathcal L_+}-(D/2)\mathbf 1$, $Y_{\mathcal L_-}+(D/2)\mathbf 1$ and $W_t=\hat Y_t-b_tD$ are uncorrelated with $D$ and have identical distributions under $P_0$ and $P_1$. Thus the standardized log-likelihood ratio is $X=D/\tau$ with $\Delta=d/\tau$, and Lemma~\ref{lem:convex} gives the upper bound $1-\Phi(z-d/\tau)$, with equality only if $A$ is independent of $D$.

If $(\mathcal L_-\cup\mathcal L_+)\cap F_s^{(m_{\rm dep})}=\varnothing$, then every label time is more than $m_{\rm dep}$ from $F_s$, so $D$ is independent of $A$ by Proposition~\ref{prop:isolation}(a) and $\{D>z\tau\}$ attains the bound. Suppose now that some label lies in $F_s^{(m_{\rm dep})}$. Consider first the buffered scan window $W_s^{(m_{\rm dep})}=(s-h-m_{\rm dep},s+h+m_{\rm dep}]$. For any $t\in\mathcal L_+$ (so $t\geq s+1$),
\[
\sigma_e(2h)^{1/2}\cov(T_s,\varepsilon_t)=\sum_{u=s+1}^{s+h}\gamma(u-t)-\sum_{u=s-h+1}^{s}\gamma(u-t) .
\]
Write $t=s+k$ ($k\geq1$). If $1\leq k\leq m_{\rm dep}$, then $h-k\geq h-m_{\rm dep}\geq m_{\rm dep}$ (since $m_{\rm dep}\leq h/2$), so the nonzero lags in the negative sum are $\{-m_{\rm dep},\ldots,-k\}$ while the positive sum contains all lags $\{-(k-1),\ldots,m_{\rm dep}\}$; by symmetry $\gamma(-j)=\gamma(j)$, lags $\{k,\ldots,m_{\rm dep}\}$ cancel identically, leaving $\gamma(0)+2\sum_{j=1}^{k-1}\gamma(j)\geq\gamma(0)>0$. If $m_{\rm dep}<k\leq h$, the negative sum vanishes and the positive sum is at least $\gamma(0)>0$. If $t=s+h+r$ with $1\leq r\leq m_{\rm dep}$, the negative sum vanishes and the positive sum equals $\sum_{j=r}^{m_{\rm dep}}\gamma(j)\geq\gamma(m_{\rm dep})>0$. If $t>s+h+m_{\rm dep}$, both sums vanish. Symmetrically, for every $t\in\mathcal L_-$, $\cov(T_s,-\varepsilon_t)$ is strictly positive on $(s-h-m_{\rm dep},s]$ and zero otherwise. Hence whenever $(\mathcal L_-\cup\mathcal L_+)\cap W_s^{(m_{\rm dep})}\neq\varnothing$, every label contributes nonnegatively and at least one strictly positively to $\cov(T_s,D)>0$, ruling out independence of $A$ and $D$.

Finally, let $A$ be the local-maximum alarm, suppose no label lies in $W_s^{(m_{\rm dep})}$, and suppose $\mathcal L_+\cap(s+h+m_{\rm dep},s+2h+m_{\rm dep}]\neq\varnothing$ (the left case is symmetric via $T_s-T_{s-h}\geq0$). The linear form $\sigma_e(2h)^{1/2}(T_s-T_{s+h})$ has coefficients $-1$ on $(s-h,s]$, $+2$ on $(s,s+h]$ and $-1$ on $(s+h,s+2h]$. Every $t\in\mathcal L_-$ satisfies $t\leq s-h-m_{\rm dep}$ and is more than $m_{\rm dep}$ from $(s-h,s+2h]$, giving $\cov(T_s-T_{s+h},\varepsilon_t)=0$. Every $t\in\mathcal L_+$ satisfies $t>s+h+m_{\rm dep}$ and is more than $m_{\rm dep}$ from $(s-h,s+h]$, so it interacts solely with $(s+h,s+2h]$, where every coefficient is $-1$: for $t\in(s+h+m_{\rm dep},s+2h]$ the scaled covariance $\sigma_e(2h)^{1/2}\cov(T_s-T_{s+h},\varepsilon_t)$ is at most $-\gamma(0)<0$, for $t=s+2h+r$ ($1\leq r\leq m_{\rm dep}$) it is $-\sum_{j=r}^{m_{\rm dep}}\gamma(j)\leq-\gamma(m_{\rm dep})<0$, and for $t>s+2h+m_{\rm dep}$ it is zero. Therefore $\cov(T_s-T_{s+h},D)<0$, again ruling out independence of $A$ and $D$ and giving strict inequality by Lemma~\ref{lem:convex}.
\end{proof}

\begin{proof}[Proof of Theorem~\ref{thm:drift}]
(a) Put $c=\rho\sigma_e/\sigma$, $\upsilon=\min(B,cd)$, $s_K^2=(2\sigma_e^2/N)(1-\rho^2+N/K)$, $a_u=(\upsilon-cd)/s_K^2\leq0$, $a_D=d/\tau^2-ca_u$ and $L=a_DD+a_uu=(d/\tau^2)D+a_u(u-cD)$. Let $P_1$ be the joint law of $(Y_{\mathcal L},\hat Y)$ under $d>0$ and $\Upsilon_s=0$, and define $P_0$ with the same covariance by subtracting $\cov(Z,L)$ from the mean of each coordinate $Z$. Direct calculation gives $\cov(Y_t,L)=\pm d/2$ on $\mathcal L_\pm$, so $\mu$ is constant under $P_0$; $\cov(\hat Y_t,L)=\mp a_u\sigma_e^2/K$ on $\mathcal R_\pm$, so the AI mean stays constant on each baseline block; and $\cov(u,L)=cd+a_us_K^2=\upsilon$, so under $P_0$ the lag is $-\Upsilon_s=\upsilon\in[0,B]$ and $P_0$ lies in the allowed null class. Because $D$ and $u-cD$ are independent with variances $\tau^2$ and $s_K^2$, the squared Mahalanobis distance is $\var(L)=d^2/\tau^2+(\upsilon-cd)^2/s_K^2=\Delta_B^2$, with standardized log-likelihood ratio $X=(L-E_{P_0}L)/\Delta_B$. Since $\mathcal L_\pm\subset H_s^\pm$ and $\mathcal R_\pm\cap F_s=\varnothing$,
\[
\cov(T_s,L)=\frac{2}{(2h)^{1/2}}(a_D\rho\sigma+a_u\sigma_e)=\frac{N}{\sigma_e(2h)^{1/2}}\frac{\upsilon(1-\rho^2)+cd(N/K)}{1-\rho^2+N/K}>0,
\]
because $\upsilon\geq0$, $\rho\in(0,1)$ and $cd>0$. Thus $\pr(A\mid X=x)\leq\pr(T_s>\lambda\mid X=x)\to0$ as $x\to-\infty$, so $A$ is not independent of $X$, and Lemma~\ref{lem:convex} yields strict inequality $<1-\Phi(z-\Delta_B)$.

(b) By Proposition~\ref{prop:levels}(a) and Corollary~\ref{cor:equal}, the isolated regression check is independent of $A$ with variance $V(N,R)=\tau^2(1-\rho^2+\rho^2f)$ and power $1-\Phi\{z-d/V(N,R)^{1/2}\}$. With $K=R$, subtracting $d^2/\tau^2$ and multiplying by $s_R^2$ shows that $\Delta_B^2\leq d^2/V(N,R)$ is equivalent to $\max(0,cd-B)^2\leq(cd)^2(1-f)(1-\rho^2+f)/(1-\rho^2+\rho^2f)$. Since $(1-f)(1-\rho^2+f)=(1-\rho^2+\rho^2f)-f^2$, taking square roots gives $B\geq B^\ast$, under which part (a) makes the isolated regression check strictly more powerful.
\end{proof}

\clearpage
\begin{center}
  {\LARGE\bfseries Supplementary Material}\\[6pt]
  {\large Where to check an AI alarm: gold-standard labels inside and outside its footprint}\\[4pt]
  {\normalsize Tianming Xu, Kaiming Cheng and Keming Yu}
\end{center}
\vspace{8pt}
\addcontentsline{toc}{section}{Supplementary Material}

\setcounter{section}{0}
\setcounter{equation}{0}
\setcounter{theorem}{0}
\setcounter{lemma}{0}
\setcounter{corollary}{0}
\setcounter{proposition}{0}
\setcounter{remark}{0}
\setcounter{assumption}{0}
\setcounter{table}{0}
\setcounter{figure}{0}

\renewcommand{\thesection}{S\arabic{section}}
\renewcommand{\theequation}{S\arabic{equation}}
\renewcommand{\thetheorem}{S\arabic{theorem}}
\renewcommand{\thelemma}{S\arabic{lemma}}
\renewcommand{\thecorollary}{S\arabic{corollary}}
\renewcommand{\theproposition}{S\arabic{proposition}}
\renewcommand{\theremark}{S\arabic{remark}}
\renewcommand{\theassumption}{S\arabic{assumption}}
\renewcommand{\thetable}{S\arabic{table}}
\renewcommand{\thefigure}{S\arabic{figure}}

\renewcommand{\theHsection}{S\arabic{section}}
\renewcommand{\theHequation}{S\arabic{equation}}
\renewcommand{\theHtheorem}{S\arabic{theorem}}
\renewcommand{\theHlemma}{S\arabic{lemma}}
\renewcommand{\theHcorollary}{S\arabic{corollary}}
\renewcommand{\theHproposition}{S\arabic{proposition}}
\renewcommand{\theHremark}{S\arabic{remark}}
\renewcommand{\theHassumption}{S\arabic{assumption}}
\renewcommand{\theHtable}{S\arabic{table}}
\renewcommand{\theHfigure}{S\arabic{figure}}
\section{Notation}\label{sec:S1}

Numbers without the prefix S refer to the main text, whose notation and conditions we keep. Section~\ref{sec:S2} concerns labels inside the scan window, Section~\ref{sec:S3} serial dependence, Section~\ref{sec:S4} isolation and Section~\ref{sec:S5} regression. Sections~\ref{sec:S6}--\ref{sec:S8} give further details of the simulations, the sleep-spindle study and the air-quality study.

The functions $\varphi$, $\Phi$ and $\psi(x)=\varphi(x)/\Phi(-x)$ are the standard normal density, distribution function and hazard, $\varphi_2(\cdot,\cdot\,;r)$ and $\Phi_2(\cdot,\cdot\,;r)$ are the density and distribution function of a standard bivariate normal pair with correlation $r$, and $z=\Phi^{-1}(1-\alpha/2)$. The pairs of errors are $X_t=(\varepsilon_t,e_t)$, $S_\pm=\sum_{t\in H_s^\pm}e_t$, and $U$ is the randomization of the alarm rule. The location $s$ of a scan $T_s$ is also called its centre.

\section{Labels inside the scan window}\label{sec:S2}

\subsection{Theorem 1}\label{sec:S2.1}

The Appendix proves part (a) of Theorem~\ref{thm:naive}.

\begin{proof}[Proof of Theorem~\ref{thm:naive}(b) and (c)]
(b) Exchanging the pairs at two times of $H_s^+$ changes neither their joint law nor $T_s$, so $E(\varepsilon_t\mid T_s>\lambda)$ is constant on $H_s^+$, and likewise on $H_s^-$. The averages over the label blocks have these constants as conditional means. Under (L), $E(\varepsilon_t\mid e)=ge_t$, and the difference of the two constants is $g/h$ times the conditional mean of $\sum_{H_s^+}e_t-\sum_{H_s^-}e_t=\sigma_e(2h)^{1/2}Z_s$.

(c) $Z_N=(D-d)/\{\sigma(2/N)^{1/2}\}$ and $Z_s$ are standard normal, and the $2N$ shared times give them correlation $N^{-1}(2N\rho\sigma\sigma_e)/\{\sigma(2/N)^{1/2}\sigma_e(2h)^{1/2}\}=\rho(N/h)^{1/2}=r$. Hence $\pr(Z_N>z,Z_s>\omega_s)=\Phi_2(-z,-\omega_s;r)$ and $\pr(Z_N<-z,Z_s>\omega_s)=\Phi_2(-z,-\omega_s;-r)$. At $r=0$ both equal $(\alpha/2)\Phi(-\omega_s)$. Their derivatives in $r$ are $\varphi_2(z,\omega_s;r)>0$ and $-\varphi_2(z,\omega_s;-r)<0$. The ratio $\varphi_2(z,\omega_s;r)/\varphi_2(z,\omega_s;-r)=\exp\{2rz\omega_s/(1-r^2)\}$ shows that the sum of the derivatives has the sign of $\omega_s$, and $r$ increases with $N$.
\end{proof}

The argument for part (a) covers more alarms and unequal numbers of labels, and it shows what changes between the scan window and the end of the footprint.

\begin{proposition}\label{prop:direction}
Let Condition (I) hold, and let $\mathcal L_-$ and $\mathcal L_+$ be fixed nonempty sets of times, not necessarily of equal size, with $\mathcal L_-\subset H_s^-$ and $\mathcal L_+\subset H_s^+$ except in part (c). Let $A$ be an event determined by $\hat Y$ and $U$, with $\pr(A)>0$, such that for every value of $U$ and of the AI readings outside the scan window its indicator is nondecreasing in $\hat Y_t$ for $t\in H_s^+$ and nonincreasing in $\hat Y_t$ for $t\in H_s^-$.
\begin{enumerate}
\item[(a)] If the errors satisfy the assumption of Theorem~\ref{thm:naive}(a), then $\pr(D-d>c\mid A)\geq\pr(D-d>c)$ for every real $c$, and $E(D\mid A)\geq d$. If instead $\pr(e_t>a,\varepsilon_t>b)\leq\pr(e_t>a)\,\pr(\varepsilon_t>b)$ for all real $a$ and $b$ at every label time, both inequalities reverse.
\item[(b)] The condition on $A$ holds for the upward threshold alarm $\{T_s>\lambda\}$, and for upward alarms that add to it $T_s\geq|T_{s'}|$, or $T_s\geq T_{s'}$, at any set of other centres $s'$. It continues to hold when the scale and the threshold are computed from readings outside the scan window.
\item[(c)] Let $2h\leq s\leq n-2h$, and let $A=\{T_s>\lambda\}\cap\{T_s\geq T_{s'}\text{ for }1\leq|s'-s|\leq h\}$ have $\pr(A)>0$. If the labels lie between the scan window and the end of the footprint, $\mathcal L_-\subset(s-2h,s-h]$ and $\mathcal L_+\subset(s+h,s+2h]$, the inequalities in (a) are reversed.
\end{enumerate}
\end{proposition}

\begin{proof}
(a) The second step of the proof of Theorem~\ref{thm:naive}(a) in the Appendix uses only the stated property of $A$, and it does not use the equality of the block sizes. If the inequality for a single pair is reversed, so is the result. For the mean, write
\[
E(D-d\mid A)=\int_0^\infty\pr(D-d>c\mid A)\,{\rm d}c-\int_{-\infty}^0\{1-\pr(D-d>c\mid A)\}\,{\rm d}c
\]
and compare with the same expression without conditioning, which is $E(D-d)=0$.

(b) The first step of the same proof gives the signs of the coefficients of $T_s$, $T_s-T_{s'}$ and $T_s+T_{s'}$ inside the window for every $s'$. A scale or threshold computed from outside readings is a constant once those readings are fixed.

(c) On $(s+h,s+2h]$ the coefficient of $T_s$ is zero and, up to the same positive factor, that of $T_{s'}$ is zero or one, so $T_s-T_{s'}$ has nonpositive coefficients there. On $(s-2h,s-h]$ the coefficient of $T_{s'}$ is zero or $-1$, and $T_s-T_{s'}$ has nonnegative coefficients. With the other readings fixed, the indicator of $A$ is therefore nonincreasing in $\hat Y_t$ at the later of these times and nondecreasing at the earlier ones, whereas $D-d$ is nondecreasing in $\varepsilon_t$ at the later and nonincreasing at the earlier label times. In each pair the two are monotone in opposite directions, which reverses the inequality for a single pair and hence the result.
\end{proof}

With the rule of the paper, which requires $T_s\geq|T_{s'}|$, the signs in (c) differ between $T_s-T_{s'}$ and $T_s+T_{s'}$, and neither direction is guaranteed. Section~\ref{sec:S6.5} gives simulated rates for labels just beyond the window. The inequalities concern one tail at a time. They do not extend to $|D-d|$: by Theorem~\ref{thm:naive}(c) the two-sided rate is below its nominal value when $\omega_s<0$.

\subsection[The two-sample t statistic]{The two-sample $t$ statistic}\label{sec:S2.3}

\begin{proposition}\label{prop:studentized}
Let Condition (G) hold with $\rho>0$, let $\mathcal L_-\subset H_s^-$ and $\mathcal L_+\subset H_s^+$ be fixed blocks of $N\geq2$ label times each, let $\mu$ be constant on each label block, let $\hat\sigma^2$ be the pooled within-block variance of the labels on $2N-2$ degrees of freedom and let $t^\star$ be the $1-\alpha/2$ quantile of the corresponding $t$ distribution. Put $t_N=(D-d)/\{\hat\sigma(2/N)^{1/2}\}$. Given $T_s>\lambda$, for every gap $\omega_s$, $\pr(t_N>t^\star)>\alpha/2>\pr(t_N<-t^\star)$, and the first probability increases and the second decreases strictly with $\rho$. Their sum exceeds $\alpha$ if $\omega_s>0$, equals $\alpha$ if $\omega_s=0$ and is below $\alpha$ if $\omega_s<0$.
\end{proposition}

\begin{proof}
For $t\in\mathcal L_+$ the deviation $\varepsilon_t-\bar\varepsilon(\mathcal L_+)$ is uncorrelated with $\bar\varepsilon(\mathcal L_+)$, with $S_+$ and with $S_-$, and similarly on $\mathcal L_-$. By joint normality $\hat\sigma$ is therefore independent of $(D,T_s)$. Given $\hat\sigma=v\sigma$, the event $t_N>t^\star$ is $D-d>t^\star v\sigma(2/N)^{1/2}$, and the formulae of Theorem~\ref{thm:naive}(c) apply with $z$ replaced by $t^\star v>0$. Their monotonicity in $r$, and the sign of the derivative of their sum, hold at every positive critical value. Average over $v$; without selection the two probabilities are $\alpha/2$.
\end{proof}

\subsection{Local maxima when nothing changes}\label{sec:S2.4}

For $|r|<1$ let $\alpha_r(c)=\{\Phi_2(-z,-c;r)+\Phi_2(-z,-c;-r)\}/\Phi(-c)$ be the two-sided rate of Theorem~\ref{thm:naive}(c) at gap $c$. If $(Z_\ast,X_\ast)$ is standard bivariate normal with correlation $r$, then $\alpha_r(c)=E\{\pi_r(X_\ast)\mid X_\ast>c\}$ with
\[
\pi_r(x)=\pr(|Z_\ast|>z\mid X_\ast=x)=\Phi\Bigl\{\frac{rx-z}{(1-r^2)^{1/2}}\Bigr\}+\Phi\Bigl\{\frac{-rx-z}{(1-r^2)^{1/2}}\Bigr\},
\]
which is even and, for $r\neq0$, strictly increasing on $(0,\infty)$.

\begin{proposition}\label{prop:localmax}
Let $2h\leq s\leq n-2h$, let Condition (G) hold, let $m$ be constant on $(s-2h,s+2h]$, and let $\mathcal L_-=H_s^-$ and $\mathcal L_+=H_s^+$ (so $N=h$). For $\lambda\geq0$ let $A=\{|T_s|>\lambda\}\cap\{|T_s|\geq|T_{s'}|\text{ for }1\leq|s'-s|\leq h\}$. Then
\[
\pr\{|D-d|>z\sigma(2/h)^{1/2}\mid A\}\geq\alpha_\rho(\lambda),
\]
strictly if $\rho\neq0$. The right side is the two-sided rate after the threshold alarm $T_s>\lambda$ under the same conditions.
\end{proposition}

\begin{proof}
Since $N=h$, $(D-d)/\{\sigma(2/h)^{1/2}\}=\rho T_s+\zeta$, where $\zeta\sim N(0,1-\rho^2)$ is independent of the AI series, so the left side is $E\{\pi_\rho(T_s)\mid A\}$. The variables $T_{s'}$ with $|s'-s|\leq h$ are centred, have unit variance, and have correlation $\varrho_k=1-3k/(2h)\in[-1/2,1)$ with $T_s$ for $k=|s'-s|\geq1$. Write $T_{s'}=\varrho_kT_s+T^\circ_{s'}$ with $T^\circ$ independent of $T_s$. Given $T_s=x$, the comparisons hold if and only if ${\rm sgn}(x)T^\circ$ lies in the box $\prod_{s'}[-|x|(1+\varrho_k),|x|(1-\varrho_k)]$. Its probability $\Xi(|x|)$ is nondecreasing in $|x|$, because $1\pm\varrho_k>0$, and tends to one. Given $A$, $|T_s|$ has density proportional to $\Xi(x)\varphi(x)$ on $(\lambda,\infty)$. With $Q_\lambda$ the law of $X_\ast$ given $X_\ast>\lambda$,
\[
E\{\pi_\rho(T_s)\mid A\}=\frac{E_{Q_\lambda}(\pi_\rho\,\Xi)}{E_{Q_\lambda}(\Xi)}\geq E_{Q_\lambda}(\pi_\rho)=\alpha_\rho(\lambda)
\]
by Chebyshev's association inequality, and the inequality is strict when $\pi_\rho$ is strictly increasing because $\Xi$ is not constant on $(\lambda,\infty)$.
\end{proof}

\subsection{Conditional tests in the window}\label{sec:S2.6}

Suppose that Condition (G) holds with $\rho>0$ and known covariance, and let the label blocks be fixed inside the scan window. Put $\tau=\sigma(2/N)^{1/2}$ and $W_t=\hat Y_t-b_tD$, where $b_t=\cov(\hat Y_t,D)/\tau^2$ is $\rho\sigma_e/(2\sigma)$ on $\mathcal L_+$, $-\rho\sigma_e/(2\sigma)$ on $\mathcal L_-$ and zero elsewhere. For the threshold alarm let $\mathcal G$ consist of $T_s-\lambda$, and for the local maximum let it contain in addition $T_s-T_{s'}$ and $T_s+T_{s'}$ for the centres $s'$ with which $T_s$ is compared. Up to the null event $T_s=\lambda$ the alarm requires every member of $\mathcal G$ to be nonnegative. Write a member as $G=a_G+\sum_tc_{G,t}\hat Y_t$ and put $r_G=\sum_tc_{G,t}b_t$. Then
\[
\kappa(W)=D-\min_{G\in\mathcal G:\,r_G>0}G/r_G .
\]
For $G=T_s-\lambda$, $r_G=2N\{\sigma_e(2h)^{1/2}\}^{-1}\rho\sigma_e/(2\sigma)=r/\tau$ with $r=\rho(N/h)^{1/2}$, so for a threshold alarm the bound lies $(T_s-\lambda)/r$ standard errors below $D$. An alarm that only just clears the threshold therefore leaves little to test, and further labels bring the bound closer.

\begin{proposition}\label{prop:conditional}
Let Condition (G) hold with $\rho>0$ and known covariance, let the label blocks be fixed inside the scan window, and let $A$ be the upward threshold alarm or the upward local-maximum alarm at $s$. At every deterministic AI mean, $D$ has, given $A$ and $W$, the $N(d,\tau^2)$ law truncated to $[\kappa(W),\infty)$. If $d=0$,
\[
p=\frac{1-\Phi(D/\tau)}{1-\Phi\{\kappa(W)/\tau\}}
\]
is uniformly distributed given $A$.
\end{proposition}

\begin{proof}
Under (G) the vector $(D,\hat Y_1,\ldots,\hat Y_n)$ is jointly normal. By the choice of $b_t$, $\cov(W_t,D)=0$ for every $t$, so $W$ is independent of $D\sim N(d,\tau^2)$. Since $\hat Y_t=W_t+b_tD$, $G=G^W+r_GD$ with $G^W=a_G+\sum_tc_{G,t}W_t$. The Appendix shows that the coefficients $c_{G,t}$ are nonnegative for $t\in H_s^+$ and nonpositive for $t\in H_s^-$. As $b_t>0$ on $\mathcal L_+$, $b_t<0$ on $\mathcal L_-$ and $b_t=0$ elsewhere, $r_G\geq0$, and $r_G>0$ for $G=T_s-\lambda$. For $r_G>0$ the requirement $G\geq0$ is $D\geq-G^W/r_G$; for $r_G=0$ it concerns $W$ only. Hence, up to a null event, $A=\{W\in\mathcal W\}\cap\{D\geq\kappa(W)\}$ with $\mathcal W$ the set where $G^W\geq0$ for every $G$ with $r_G=0$, and $\kappa(W)=\max_{r_G>0}(-G^W/r_G)$, which is finite and equals the expression above. Since $D$ is independent of $W$, its law given $A$ and $W$ is $N(d,\tau^2)$ truncated to $[\kappa(W),\infty)$. The AI mean enters only through the law of $W$. If $d=0$, $p$ is the upper tail probability of this truncated law at $D$, so it is uniform given $A$ and $W$, and hence given $A$.
\end{proof}

For every real $c$, Proposition~\ref{prop:conditional} gives
\[
\pr(D-d>c\mid A,W)=\min\Bigl[1,\frac{1-\Phi(c/\tau)}{1-\Phi\{(\kappa(W)-d)/\tau\}}\Bigr]>1-\Phi(c/\tau),
\]
so under (G) with $\rho>0$ the inequality of Theorem~\ref{thm:naive}(a) is strict for every AI mean. The same conditional law yields confidence limits for $d$, but because the truncation has one side only the equal-tailed interval has infinite expected length \citep[Proposition~1]{kivaranovic2021length}. For a downward alarm the signs are reversed.

The test $p$ conditions on more than it needs. Let $\mu$ be constant on each label block, let $\zeta$ be the vector of deviations of the labels from their block means, and let $S_0$ consist of the sum of the two label averages, of $\hat Y_t-(\rho\sigma_e/\sigma)Y_t$ at the label times and of $\hat Y_t$ at all other times. Then $D$, $\zeta$ and $S_0$ are independent, the law of $\zeta$ is known, and $W$ is a function of $(S_0,\zeta)$, so that we may write $\kappa(S_0,\zeta)$ for $\kappa(W)$. If $d=0$,
\[
p^\ast=\frac{E_\zeta\bigl(1-\Phi[\max\{D,\kappa(S_0,\zeta)\}/\tau]\bigr)}{E_\zeta\bigl[1-\Phi\{\kappa(S_0,\zeta)/\tau\}\bigr]}
\]
is uniformly distributed given $A$ and $S_0$, where $E_\zeta$ averages over the law of $\zeta$ with $S_0$ and $D$ held fixed. Indeed, as in Proposition~\ref{prop:conditional}, the alarm is the event $D\geq\kappa(S_0,\zeta)$ together with requirements on $S_0$ alone, because a requirement with $r_G=0$ has zero coefficients at all label times. Given $A$ and $S_0$ both tests have level $\alpha/2$, and by the Neyman--Pearson lemma the one that rejects for large $D$, which is $p^\ast\leq\alpha/2$, is at least as powerful at every $d>0$. For a threshold alarm $\kappa$ does not depend on $\zeta$ and $p^\ast=p$.

When labels lie in the outer part of the footprint, $(s-2h,s-h]\cup(s+h,s+2h]$, or straddle the window boundary, some requirements in $\mathcal G$ have $r_G<0$ and give an upper truncation bound as well, and a requirement with $r_G=0$ can still depend on $\zeta$; writing $I(S_0,\zeta)=\{t\in\mathbb R: G^W(S_0,\zeta)+r_Gt\geq0\text{ for all }G\in\mathcal G\}$ for the resulting truncation interval (possibly empty), the same formula for $p^\ast$, with the survival probabilities replaced by the probabilities of $[D,\infty)\cap I(S_0,\zeta)$ and $I(S_0,\zeta)$ under $N(0,\tau^2)$, remains exact.

\citet{carrington2025improving} average in this way over the deviations within one series. The averages can be computed from draws without losing exactness. Replace the law of $\zeta$ by the $M$ vectors that consist of the observed $\zeta$ and $M-1$ independent draws from its law. Given $S_0$, the alarm and the set of these vectors, but not which of them was observed, $D$ has density proportional to $\varphi(x/\tau)$ times the number of vectors whose bound $\kappa(S_0,\cdot)$ is at most $x$. The ratio above, with both averages taken over the $M$ vectors, is the upper tail probability of this law at $D$, so it is uniformly distributed for every $M$ \citep[Theorem~2]{carrington2025improving}. In \S\,\ref{sec:four} of the main text, $M=500$ in the original four regimes and $M=250$ in the wide-drift, brief-pulse, randomized and $\rho=0.4$ sensitivity runs (Section~\ref{sec:S6.7}).

\section{Serial dependence}\label{sec:S3}

Fix $s$, and let the blocks $\mathcal L_\pm\subset H_s^\pm$ be deterministic sets of $N$ consecutive times. The pairs are now part of a strictly stationary process $(X_t)_{t\in\mathbb Z}$ with mean zero, finite variances and absolutely summable autocovariances. Let $\Omega_{\rm LR}=\sum_{k\in\mathbb Z}\cov(X_0,X_k)$, with diagonal entries $\sigma^2_{\varepsilon,{\rm LR}}$ and $\sigma^2_{e,{\rm LR}}$, both positive, and off-diagonal entry $\rho_{\rm LR}\sigma_{\varepsilon,{\rm LR}}\sigma_{e,{\rm LR}}$. Put
\[
Z^0=\frac{D-d}{\sigma_{\varepsilon,{\rm LR}}(2/N)^{1/2}},\qquad T_s=\frac{\sum_{t\in H_s^+}\hat Y_t-\sum_{t\in H_s^-}\hat Y_t}{\sigma_{e,{\rm LR}}(2h)^{1/2}}=\theta_s+T^0_s,
\]
so that $\theta_s$ and $\omega_s=\lambda-\theta_s$ are in long-run units, and $A_s=\{T^0_s>\omega_s\}$. For $|r|\leq1$ let $(Z_\ast,X_\ast)$ be standard bivariate normal with correlation $r$.

\begin{namedcond}{Condition (D)}
Let $0=u_0<u_1<\cdots<u_k=2$ be any partition of $[0,2]$. As $h\to\infty$, the $k$ vectors $h^{-1/2}\sum_{hu_{j-1}<t\leq hu_j}X_t$ converge jointly in distribution to independent normal vectors with mean zero and covariance matrices $(u_j-u_{j-1})\Omega_{\rm LR}$.
\end{namedcond}

This is the finite-dimensional part of a functional central limit theorem. It holds for $m_{\rm dep}$-dependent sequences with finite variances, and for strongly mixing sequences under conditions on moments and mixing rates such as those of \citet{herrndorf1984functional}: sums over blocks separated by long gaps are asymptotically independent, the gaps are negligible in mean square, and the Cram\'er--Wold device reduces the sum over one block to a univariate central limit theorem.

\begin{theorem}\label{thm:dep}
Let Condition~(D) hold, and let $h\to\infty$ with $N/h\to q\in(0,1]$ and $\omega_s\to\omega\in\mathbb R$. Put $r=\rho_{\rm LR}q^{1/2}$.
\begin{enumerate}
\item[(a)] $(Z^0,T^0_s)\to(Z_\ast,X_\ast)$ in distribution, and $\sup_x|\pr(Z^0\leq x\mid A_s)-\pr(Z_\ast\leq x\mid X_\ast>\omega)|\to0$, uniformly over the positions of the label blocks in the half-windows. In particular, if $|r|<1$,
\begin{align*}
\pr(Z^0>z\mid A_s)&\to\Phi_2(-z,-\omega;r)/\Phi(-\omega),\\
\pr(Z^0<-z\mid A_s)&\to\Phi_2(-z,-\omega;-r)/\Phi(-\omega),
\end{align*}
the formulae of Theorem~\ref{thm:naive}(c) with $\rho$ replaced by $\rho_{\rm LR}$ and $N/h$ by $q$.
\item[(b)] $E(Z^0\mid A_s)\to r\psi(\omega)$. Equivalently $E(D\mid A_s)-d=\sigma_{\varepsilon,{\rm LR}}(2/h)^{1/2}\{\rho_{\rm LR}\psi(\omega)+o(1)\}$, and the leading term does not involve $N$.
\end{enumerate}
\end{theorem}

\begin{proof}
(a) By stationarity take $s=h$, so that the window is $\{1,\ldots,2h\}$. It suffices to show that every subsequence has a further subsequence along which the claims hold. Let $\mathcal L_+=\{h+a_h+1,\ldots,h+a_h+N\}$ and $\mathcal L_-=\{h-c_h-N+1,\ldots,h-c_h\}$, choose the subsequence so that $a_h/h\to a$ and $c_h/h\to c$, and let $\mathcal L_+^\circ$ and $\mathcal L_-^\circ$ be the sets of times $t$ with $t/h$ in $(1+a,1+a+q]$ and in $(1-c-q,1-c]$. A sum of $\varepsilon_t$ over a set $B$ of times has second moment at most $|B|\sum_k|\cov(\varepsilon_0,\varepsilon_k)|$, and $\mathcal L_\pm$ and $\mathcal L_\pm^\circ$ differ in $o(h)$ times. Replacing $\mathcal L_\pm$ by $\mathcal L_\pm^\circ$ therefore changes $Z^0$ by a term that tends to zero in mean square. After this change $(Z^0,T^0_s)$ is, up to factors tending to one, a fixed linear function of the block sums in Condition~(D) for the partition with interior points $1-c-q$, $1-c$, $1$, $1+a$ and $1+a+q$, where coinciding points are merged. Its limit is normal with mean zero, unit variances and covariance $(2q)^{-1/2}2^{-1/2}(q+q)\rho_{\rm LR}=r$, whatever $a$ and $c$. Hence $\pr(Z^0\leq x,T^0_s>\omega_s)\to\pr(Z_\ast\leq x,X_\ast>\omega)$ for every $x$, and $\pr(A_s)\to\Phi(-\omega)>0$. The limiting conditional distribution function is continuous, so by P\'olya's theorem the convergence is uniform in $x$.

(b) By absolute summability the variance of $\sum_{\mathcal L_+}\varepsilon_t-\sum_{\mathcal L_-}\varepsilon_t$ is $2N\sigma^2_{\varepsilon,{\rm LR}}\{1+o(1)\}$, so $E\{(Z^0)^2\}\to1=E(Z_\ast^2)$. Together with $(Z^0)^2\to Z_\ast^2$ in distribution this makes $(Z^0)^2$ uniformly integrable, and $E\{Z^01(T^0_s>\omega_s)\}\to E\{Z_\ast1(X_\ast>\omega)\}=r\varphi(\omega)$. Divide by $\pr(A_s)$, and multiply by $\sigma_{\varepsilon,{\rm LR}}(2/N)^{1/2}$ for the second form.
\end{proof}

\begin{proposition}\label{prop:gaussdep}
Let the pairs be jointly Gaussian, let $v_Z=\var(Z^0)$ and $v_T=\var(T^0_s)$ be positive, and let $r_h=\corr(Z^0,T^0_s)$ satisfy $|r_h|<1$. For every $h$, every threshold and every deterministic choice of the label sets, inside the window or not, with $\omega'=\omega_sv_T^{-1/2}$ and $z'=zv_Z^{-1/2}$,
\[
\pr(Z^0>z\mid A_s)=\frac{\Phi_2(-z',-\omega';r_h)}{\Phi(-\omega')},\qquad\pr(Z^0<-z\mid A_s)=\frac{\Phi_2(-z',-\omega';-r_h)}{\Phi(-\omega')},
\]
and $E(Z^0\mid A_s)=r_hv_Z^{1/2}\psi(\omega')$.
\end{proposition}

\begin{proof}
$(Z^0/v_Z^{1/2},T^0_s/v_T^{1/2})$ is standard bivariate normal with correlation $r_h$, and $A_s$ is the event that its second coordinate exceeds $\omega'$.
\end{proof}

By Theorem~\ref{thm:naive}(c) and the limits in Theorem~\ref{thm:dep}(a), a check with labels in the window is asymptotically valid in both directions at every gap if and only if $\rho_{\rm LR}=0$. Zero correlation at equal times does not suffice. If $\varepsilon_t=(u_t+v_{t-1})/2^{1/2}$ and $e_t=v_t$, with $u$ and $v$ independent sequences of independent standard normal variables, then $\corr(\varepsilon_t,e_t)=0$ and $\rho_{\rm LR}=2^{-1/2}$. The formulae refer to a contrast scaled by its long-run standard deviation; with another scale the critical value changes in proportion. Proposition~\ref{prop:gaussdep} supplies the theoretical values of Table~\ref{tab:sim_dependence}.

\section{Isolation}\label{sec:S4}

\subsection{Proof of Proposition 1}\label{sec:S4.1}

\begin{lemma}\label{lem:sepM}
Let Condition (M) hold, and let $B_1,\ldots,B_k$ be disjoint finite sets of times, any two of them more than $m_{\rm dep}$ apart. Then $X_{B_1},\ldots,X_{B_k}$ are mutually independent.
\end{lemma}

\begin{proof}
Sort $\bigcup_jB_j$ in time and cut it into maximal runs of consecutive elements that belong to the same set. Successive runs belong to different sets, so they are more than $m_{\rm dep}$ apart, and Condition (M), applied at the end of each run in turn, shows that the runs are mutually independent. The vectors $X_{B_j}$ are functions of disjoint collections of runs.
\end{proof}

\begin{proof}[Proof of Proposition~\ref{prop:isolation}]
(a) By Lemma~\ref{lem:sepM}, $X_{\mathcal V}$ is independent of $X_{F_s}$, and hence of $(X_{F_s},U)$, because $U$ is independent of all pairs. The event $A$ is determined by $(X_{F_s},U)$.

(b) In the same way $X_{\mathcal V}$ is independent of $(X_{\mathcal S},U)$. The number of alarms, their locations and the sets $\mathcal V_j$ are functions of $(X_{\mathcal S},U)$ with finitely many values. Given $(X_{\mathcal S},U)$, every statistic of $X_{\mathcal V}$ and of these sets therefore has the law it has when the sets are fixed in advance at their realized values. If the sets are more than $m_{\rm dep}$ apart, Lemma~\ref{lem:sepM} makes $X_{\mathcal V_1},\ldots,X_{\mathcal V_J}$ mutually independent at such fixed sets. A $p$-value $p_j$ that is valid at fixed times satisfies $\pr(p_j\leq u)\leq u$ there when its null hypothesis holds, so given $(X_{\mathcal S},U)$ the $p$-values are independent and those of true null hypotheses are valid. Holm's procedure then controls the familywise error rate and the procedure of \citet{benjamini1995controlling} the false discovery rate, both given $(X_{\mathcal S},U)$ and, on averaging, unconditionally. When $J=0$ nothing is rejected.
\end{proof}

\begin{figure}[tbp]
\centering
\figwidth=0.94\linewidth
\includegraphics[width=\figwidth]{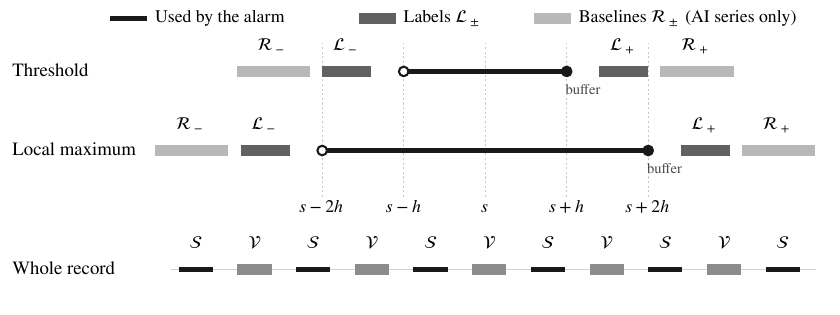}
\caption{Footprints and label placements. Top and middle: readings used by a threshold alarm at $s$ with half-window $h$, $(s-h,s+h]$, and by a local-maximum alarm, $(s-2h,s+2h]$, with label blocks $\mathcal L_\pm$ and baselines $\mathcal R_\pm$, on which only the AI series is read, placed beyond a buffer. Bottom: for a rule whose decisions use the whole record, the times are divided before the search into selection times $\mathcal S$ and verification times $\mathcal V$, reserved for labels, with buffers between them.}\label{fig:footprint}
\end{figure}

The principle is that of sample splitting \citep{cox1975note}. \citet{hore2026conformal} split one series into odd and even times and treat segmentation on one fold and inference on the other. For independent observations, \citet{ouerfelli2026post} locate changes on one part of a multivariate series and test predefined blocks of coordinates on the other. Figure~\ref{fig:footprint} illustrates the footprints and label placements for local and whole-record rules.

\subsection{Dependence that decays}\label{sec:S4.2}

For two laws $P$ and $Q$ let $\dtv(P,Q)=\sup_B|P(B)-Q(B)|$, and let $\mathbb L(\cdot)$ denote the law of a random element. The coefficient of absolute regularity is
\[
\beta(k)=\sup_t\dtv\{\mathbb L(X_{\leq t},X_{\geq t+k}),\ \mathbb L(X_{\leq t})\otimes\mathbb L(X_{\geq t+k})\}\qquad(k\geq1) .
\]
It does not increase with $k$, and Condition (M) holds if and only if $\beta(m_{\rm dep}+1)=0$; \citet{bradley2005basic} surveys such coefficients.

\begin{proposition}\label{prop:beta}
Let $F_s$ be a nonempty interval of times, let $A$ be an event determined by $\hat Y_{F_s}$ and $U$ with $\pr(A)>0$, and let $\mathcal V$ lie at distance at least $k$ from $F_s$. The law of $X_{\mathcal V}$ given $A$ and its unconditional law differ in total variation by at most $\{\beta(k)+\tfrac{1}{2}\beta(2k)\}/\pr(A)$, and by at most $\beta(k)/\{2\pr(A)\}$ when $\mathcal V$ lies on one side of $F_s$.
\end{proposition}

\begin{proof}
Two facts are used. Total variation does not increase under a measurable map applied to both laws, and it is unchanged by a common independent factor. And if a law $P$ on a product space has marginals $P_1$ and $P_2$, then $|P(B_1\times B_2)-P_1(B_1)P_2(B_2)|\leq\dtv(P,P_1\otimes P_2)/2$ for all measurable $B_1$ and $B_2$: because the marginals agree, the set $(B_1\times B_2)\cup(B_1^{\rm c}\times B_2^{\rm c})$ contributes twice the difference on the left.

Let $\mathsf V_1$ and $\mathsf V_3$ be the parts of $X_{\mathcal V}$ before and after $F_s$ and let $\mathsf V_2=(X_{F_s},U)$. Let $P$ be the joint law of the three and $P_1$, $P_{12}$ and so on its marginals. By the second fact $|\pr(A,X_{\mathcal V}\in B)-\pr(A)\pr(X_{\mathcal V}\in B)|\leq\dtv(P,P_2\otimes P_{13})/2$ for every measurable $B$, and by the triangle inequality
\[
\dtv(P,P_2\otimes P_{13})\leq\dtv(P,P_{12}\otimes P_3)+\dtv(P_{12},P_1\otimes P_2)+\dtv(P_1\otimes P_3,P_{13}) .
\]
By the first fact the first two terms are at most $\beta(k)$ because each compares a joint law with a product law across a gap of at least $k$, while $\mathsf V_1$ and $\mathsf V_3$ are separated by at least $2k+|F_s|-1\geq2k$, so the third term is at most $\beta(2k)$. When $\mathcal V$ lies on one side there is a single term bounded by $\beta(k)$. Dividing by $2\pr(A)$ gives the result.
\end{proof}

Under geometric $\beta$-mixing $\beta(k)\leq C\theta^k$ ($\theta\in(0,1)$), the bound vanishes whenever $\beta(k_n)/\pr(A_s)\to0$. In particular, when $\pr(A_s)$ decays at most polynomially in $n$---for instance, $\pr(A_s)\gtrsim n^{-\gamma}\lambda_n^{-1}$ at a threshold $\lambda_n=(2\gamma\log n)^{1/2}$ under Gaussian tails and non-adversarial drift---choosing a logarithmic buffer $k_n=\lceil\{(\gamma+\epsilon)/\log(1/\theta)\}\log n\rceil$ for any $\epsilon>0$ gives $\beta(k_n)/\pr(A_s)=O(n^{-\epsilon}\log^{1/2}n)\to0$; by contrast, adverse drift making $\pr(A_s)$ decay exponentially in $k_n$ can offset geometric mixing and requires $\beta(k_n)/\pr(A_s)\to0$ directly.

\begin{remark}\label{rem:smoother}
Condition (M) can be read off the algorithm when the raw pairs $(e^{\rm raw}_t,\varepsilon_t)$ are independent over time: if $e_t$ is a function of $e^{\rm raw}_{t-w_0+1},\ldots,e^{\rm raw}_t$, then (M) holds with $m_{\rm dep}=w_0-1$. Absence of correlation beyond some lag is weaker. Let $e_t$ and $V_t$ be independent standard normal sequences and $\varepsilon_t=0.8e_t+0.6V_t+0.5(e_{t-6}^2-1)$. Every covariance between $\varepsilon_t$ and $e_u$ with $u\neq t$ is zero, but given the alarm $|e_{t-6}|>2$ the mean of $\varepsilon_t$ is $\varphi(2)/\Phi(-2)=2.37$.
\end{remark}

\section{Regression}\label{sec:S5}

\subsection{Proof of Proposition 3}\label{sec:S5.1}

For any slope $\gamma$, writing $\hat Y_t=m_t+e_t$ and $Y_t=\mu_t+\varepsilon_t$ in the definition of $D_\gamma$,
\begin{equation}\label{eq:S-identity}
D_\gamma=d+\{\bar\varepsilon(\mathcal L_+)-\bar\varepsilon(\mathcal L_-)\}-\gamma\{\bar e(\mathcal L_+)-\bar e(\mathcal L_-)\}+\gamma w-\gamma\Upsilon_s ,\qquad w=\bar e(\mathcal R_+)-\bar e(\mathcal R_-),
\end{equation}
and with $\gamma=g$ the first three terms become $d+\bar\xi(\mathcal L_+)-\bar\xi(\mathcal L_-)$. Condition (C) implies $\Upsilon_s=0$.

\begin{proof}[Proof of Proposition~\ref{prop:levels}]
(a) The noise terms in (\ref{eq:S-identity}) are functions of $X_{\mathcal L_\pm}$ and $X_{\mathcal R_\pm}$, at times outside $F_s$, so under Condition (P) they are independent of $A_s$. Their mean is zero. The contributions of $\bar\varepsilon-\gamma\bar e$ over the labels and of $\gamma w$ are independent, with variances $(2/N)(\sigma^2-2\gamma\rho\sigma\sigma_e+\gamma^2\sigma_e^2)$ and $2\gamma^2\sigma_e^2/K$. The sum is a quadratic in $\gamma$ with minimum at $\gamma=(\rho\sigma/\sigma_e)/(1+N/K)=gK/(N+K)$, where it equals $(2\sigma^2/N)\{1-\rho^2K/(N+K)\}=V(N,N+K)$.

(b) At $\gamma=g$ the random part of (\ref{eq:S-identity}) is $\bar\xi(\mathcal L_+)-\bar\xi(\mathcal L_-)+gw$. Under (P) its three terms are uncorrelated, because the labels and the baselines are at different times, and its variance is $2\sigma_c^2/N+2g^2\sigma_e^2/K=(2\sigma^2/N)\{1-\rho^2+\rho^2N/K\}=V(N,K)$. Under (L) the $2n$ variables $\xi_t$ and $e_t$ are mutually independent. With (C), $D_g-d$ is then a function of $\xi_{\mathcal L_\pm}$ and $e_{\mathcal R_\pm}$, whereas $A_s$ is determined by $e_{F_s}$ and $U$, and $\mathcal R_\pm$ avoids $F_s$. So $D_g-d$ is independent of $A_s$ and has mean zero. Without (L), $w$ is still independent of $A_s$, and $E(\varepsilon_t-ge_t\mid A_s)=E\{\chi_\perp(e_t)\mid A_s\}$ because $A_s$ is determined by $e$ and $U$.

(c) The last term of (\ref{eq:S-identity}) is not random. If $m=m_-$ on $\mathcal R_-$ and $m=m_+$ on $\mathcal R_+$, then $-\Upsilon_s=\{m_+-\bar m(\mathcal L_+)\}+\{\bar m(\mathcal L_-)-m_-\}$, and both braces are nonnegative when $m_-\leq m_t\leq m_+$ at the label times.
\end{proof}

\begin{remark}\label{rem:relax}
Part (a) of Proposition~\ref{prop:levels} needs less than Condition (P). Under Condition (M), if all label and baseline times are more than $m_{\rm dep}$ from $F_s$, $D_\gamma$ keeps its unconditional law by Proposition~\ref{prop:isolation}(a), and its mean is $d$ whatever the laws of the errors on the two sides. This includes binary labels on either side of a true change. The correction in part (b) has the form of that of \citet{jia2026screening} for screening in Mendelian randomization, with an independent external estimate in place of the baselines.
\end{remark}

\subsection{Baselines inside the scan window}\label{sec:S5.2}

\begin{proposition}\label{prop:inbaseline}
Let Conditions (P) and (C) hold, let the alarm be $\{T_s>\lambda\}$ with $0<\pr(T_s>\lambda)<1$, and let $\mathcal R_\pm\subset H_s^\pm$. If $\mathcal L_\pm\subset H_s^\pm$, then $E(D_\gamma\mid T_s>\lambda)-d$ equals the bias of $D$ in Theorem~\ref{thm:naive}(b), for every $\gamma$, $N$ and $K$. If $\mathcal L_\pm\cap F_s=\varnothing$, it equals $\gamma\sigma_e(2/h)^{1/2}E(Z_s\mid Z_s>\omega_s)$, which is positive for $\gamma>0$.
\end{proposition}

\begin{proof}
By the symmetry of Theorem~\ref{thm:naive}(b) the conditional means of $e_t$, and those of $\varepsilon_t$, are constant over each half-window. Hence $E(w\mid T_s>\lambda)=E\{(S_+-S_-)/h\mid T_s>\lambda\}=\sigma_e(2/h)^{1/2}E(Z_s\mid Z_s>\omega_s)$. If the labels are in the window, $E\{\bar e(\mathcal L_+)-\bar e(\mathcal L_-)\mid T_s>\lambda\}$ has the same value, so the two terms in $\gamma$ cancel in (\ref{eq:S-identity}). If the labels are outside, only $\gamma w$ has a nonzero conditional mean. Since $E(Z_s)=0$ and $0<\pr(Z_s>\omega_s)<1$, $E(Z_s\mid Z_s>\omega_s)>0$.
\end{proof}

\subsection{Estimated slope, randomization and autocorrelation-robust variance}\label{sec:S5.3}

Let $\hat g$ be the least-squares slope of the labels on the AI readings at the label times, with a separate intercept for each block, $S_{\mathcal L}$ the sum of squares of those AI readings about their block means, and $\hat\sigma_c^2$ the residual sum of squares divided by $2N-3$. Let $\hat\sigma_e^2$ be the sum of squares of the AI readings on $\mathcal L_\pm\cup\mathcal R_\pm$ about their mean on each side, divided by $2N+2K-2$. Put
\[
\hat d=D-\hat g\frac{K}{N+K}u,\qquad\hat V_1=\hat\sigma_c^2\Bigl\{\frac2N+\Bigl(\frac{K}{N+K}\Bigr)^2\frac{u^2}{S_{\mathcal L}}\Bigr\},\qquad\hat V_2=\frac{2\hat g^2\hat\sigma_e^2}{N+K} .
\]
Labels and baselines form a monotone missing-data pattern \citep{anderson1957maximum}, for which $\hat d$ is the Gaussian maximum likelihood estimator of $d$. It is the regression estimator of double sampling, which \citet{conniffe1972double} developed for comparative studies; \citet{little1976inference} and \citet{tamhane1978inference} studentized it for a single mean, and \citet{kloareg2009double}, with a different standard error, for two groups. The variance estimate $\hat V_1+\hat V_2$ is that of \citet{engel1991increasing} for a regression coefficient, here the coefficient of an indicator of the side. We refer
\[
T_{\rm out}=\frac{\hat d-d}{(\hat V_1+\hat V_2)^{1/2}}
\]
to the $t$ distribution with $(\hat V_1+\hat V_2)^2/\{\hat V_1^2/(2N-3)+\hat V_2^2/(2N+2K-2)\}$ degrees of freedom \citep{welch1947generalization}, capped at $2N+2K-2$.

\begin{proposition}\label{prop:estslope}
Let the labels and baselines be isolated as in Proposition~\ref{prop:isolation}, let the error pairs at these $2(N+K)$ times be mutually independent, and let (C) hold. The following hold given $A_s$.
\begin{enumerate}
\item[(a)] Let the pairs on each side of $s$ be identically distributed, with positive finite variances and a correlation of absolute value less than one; the two sides may have different laws. Then $T_{\rm out}\to N(0,1)$ in distribution as $N\to\infty$ and $K/N\to c\in(0,\infty)$.
\item[(b)] Let all the pairs have one bivariate normal law with correlation $\rho$, and let $N\geq3$. Then $\hat d$ is unbiased, and its variance is smaller than that of $D$ if and only if $\rho^2>1/(2N-3)$, for every $K$.
\end{enumerate}
\end{proposition}

\begin{proof}
By Proposition~\ref{prop:isolation}, and because the error pairs at the label and baseline times are mutually independent, we may argue without conditioning. Write $S_{xy}$ for the within-block sum of products of $\hat Y_t$ and $Y_t$ over the labels and $S_{yy}$ for the within-block sum of squares of the labels, so that $\hat g=S_{xy}/S_{\mathcal L}$, and let $w$ be as in (\ref{eq:S-identity}). When $S_{\mathcal L}=0$ put $\hat g=0$, and when the estimated variance is zero put $T_{\rm out}=0$; these events have probability tending to zero under the conditions of (a), and probability zero under those of (b).

(a) Let $\sigma_\pm^2$ and $\sigma_{e,\pm}^2$ be the variances of $\varepsilon_t$ and $e_t$ on the two sides and $\rho_\pm$ their correlations, and put
\[
\Sigma=\sigma_+^2+\sigma_-^2,\qquad v=\sigma_{e,+}^2+\sigma_{e,-}^2,\qquad g_0=(\rho_+\sigma_+\sigma_{e,+}+\rho_-\sigma_-\sigma_{e,-})/v,\qquad k=c/(1+c) .
\]
By the weak law of large numbers $S_{\mathcal L}/N\to v$, $S_{xy}/N\to g_0v$ and $S_{yy}/N\to\Sigma$ in probability. Both sides have $N$ labels and $K$ baselines, so the sum of squares in the definition of $\hat\sigma_e^2$, divided by $N+K$, tends to $v$ as well. Hence $\hat g\to g_0$, $\hat\sigma_e^2\to v/2$ and $\hat\sigma_c^2\to(\Sigma-g_0^2v)/2$, which is positive by the Cauchy--Schwarz inequality, while $N^{1/2}u=O_p(1)$ and $u^2/S_{\mathcal L}=O_p(N^{-2})$. With $\gamma_N=g_0K/(N+K)$, (\ref{eq:S-identity}) gives
\[
\hat d-d=\Bigl[\{\bar\varepsilon(\mathcal L_+)-\gamma_N\bar e(\mathcal L_+)\}-\{\bar\varepsilon(\mathcal L_-)-\gamma_N\bar e(\mathcal L_-)\}+\gamma_Nw\Bigr]-(\hat g-g_0)\frac{K}{N+K}u .
\]
The bracket combines four independent averages of independent, identically distributed variables with finite variances, and $\gamma_N\to kg_0$. So $N^{1/2}$ times the bracket tends in distribution to a normal law with mean zero and variance
\[
\Sigma-2kg_0^2v+k^2g_0^2v(1+1/c)=\Sigma-kg_0^2v,
\]
and the last term is $o_p(N^{-1/2})$. By the same limits $N(\hat V_1+\hat V_2)\to(\Sigma-g_0^2v)+g_0^2v/(1+c)=\Sigma-kg_0^2v$ in probability, and Slutsky's lemma gives $T_{\rm out}\to N(0,1)$. The degrees of freedom are at least $2N-3$, so the critical values tend to those of the normal distribution.

(b) Condition on all AI readings. Then $\hat g$ is unbiased for $g$, $E(\hat d\mid\hat Y)-d=g\{\bar e(\mathcal L_+\cup\mathcal R_+)-\bar e(\mathcal L_-\cup\mathcal R_-)\}$ and $\var(\hat d\mid\hat Y)=\sigma_c^2[2/N+\{K/(N+K)\}^2u^2/S_{\mathcal L}]$. The first has mean zero and variance $2\rho^2\sigma^2/(N+K)$. The variables $u\sim N\{0,2\sigma_e^2(N+K)/(NK)\}$ and $S_{\mathcal L}\sim\sigma_e^2\chi^2_{2N-2}$ are independent, and $E(1/\chi^2_{2N-2})=1/(2N-4)$ for $N\geq3$. Therefore
\[
\var(\hat d)=V(N,N+K)+\frac{2\sigma^2}{N}\,\frac{K}{N+K}\,\frac{1-\rho^2}{2N-4} .
\]
Exact variances of this kind, for one normal sample with missing observations, are due to \citet{morrison1971expectations}. Subtracting $\var(D)=2\sigma^2/N$ leaves $(2\sigma^2/N)\{K/(N+K)\}\{(1-\rho^2)/(2N-4)-\rho^2\}$, which is negative if and only if $\rho^2(2N-3)>1$. The corresponding condition for a single mean, $\rho^2>1/(N-2)$, is given by \citet[\S\,2.2]{tamhane1978inference}.
\end{proof}

With $K=2N$ the formula gives a reduction in variance by 41\% at $\rho=0.8$ and $N=10$ and by 7\% at $\rho=0.4$. Because $T_{\rm out}$ estimates its degrees of freedom from $\hat V_1$ on $2N-3$ degrees of freedom, it can over-reject with $N\leq3$ labels per side or at very small levels under high correlation. For $N=2$ the ordinary two-sample $t$ test is exact and more powerful at typical correlations (except as $|\rho|\to1$); for $N\geq3$ and $K\geq N$ under bivariate normality, replacing $\hat Y_{\mathcal L_\pm}$ in the label regression by $\hat Y_{\mathcal L_\pm}-\mathbf A\hat Y_{\mathcal R_\pm}$ with an $N\times K$ matrix satisfying $\mathbf A 1_K=1_N$ and $\mathbf A\mathbf A^\T=(N/K)I_N$ \citep{scheffe1943solutions} yields an exact $t_{2N-3}$ test at the cost of variance inflation $(2N-3)/(2N-4)$, dependence on baseline ordering and reduced power at strict levels (Section~\ref{sec:S6.4}).

To protect against nonlinear or periodic outside drift in $m$, divide the $R=N+K$ ordered candidate times on each side into $N$ consecutive strata of equal size $q_0=R/N$ (for integer $q_0$, such as triples when $K=2N$) and choose one label uniformly at random within each stratum, independently of the data and across sides, leaving the remaining times as baselines. For any deterministic outside trajectory $m_t$, each stratum's label mean has exact expectation equal to the stratum's full average, so $E\{\bar m(\mathcal L_\pm)\}=\bar m(\mathcal L_\pm\cup\mathcal R_\pm)$ and hence $E(\Upsilon_s)=0$ identically, while the time imbalance between labels and baselines stays within $q_0/2$ grid steps (at most $(q_0-1)/2$ grid steps between each label and its stratum midpoint, that is, one grid step for triples). For a fixed slope $\gamma$, this yields exact design unbiasedness $E(D_\gamma)=d$; when $\hat g$ is estimated from the same randomized labels, $\hat g$ and $\Upsilon_s$ share the stratum draws so exact finite-sample unbiasedness $E(\hat g u)=0$ does not follow from $E(\Upsilon_s)=0$ alone, though design balance removes systematic phase-alignment bias under moderate within-stratum drift (verified numerically in Table~\ref{tab:sim_remedies} and the period-3 artefact check of Section~\ref{sec:S6.7}). When $m_t$ varies nonlinearly or periodically within strata, random assignment adds a bounded design-variance component of order $O(N^{-1})$---the same order as the sampling variance---to $\bar m(\mathcal L_\pm)$ that is not captured by $\hat V_1+\hat V_2$: for example, with Gaussian errors ($\rho=4/5$), $K=2N$ and repeated within-stratum sensor means $(-1/2,-1/2,1)$ (variance $w=1/2$), the estimated slope converges to $g_0=\rho/(1+w)=8/15$ and the ratio of actual to reported asymptotic variance is $\{1-2kg_0\rho+kg_0^2+g_0^2w\}/(1-kg_0\rho)=515/483$ ($k=2/3$), raising the limiting two-sided nominal 5\% size to 5.77\% (and to 5.4\% in the finite-$N$ period-3 artefact check of Section~\ref{sec:S6.7}). Thus stratified randomization guarantees exact unbiasedness for fixed-slope regression, whereas $T_{\rm out}$ under nonlinear within-stratum drift requires accounting for design variance to obtain a general level guarantee. Randomized label positions also produce uneven label spacing, departing from the uniform label-grid assumption of Proposition~\ref{prop:hac}, so combining stratified randomization with $T_{\rm out}^{\rm HAC}$ (as in \S\,\ref{sec:airquality}) is an empirical sensitivity check rather than covered by Proposition~\ref{prop:hac}.

When serial correlation persists along the ordered outside pools $\mathcal P_\pm=\mathcal L_\pm\cup\mathcal R_\pm$ of length $R=N+K$ per side with $N\geq3$, write $a_{\pm,j}=\hat Y_{\mathcal P_\pm,j}-\bar{\hat Y}(\mathcal P_\pm)$ ($j=1,\ldots,R$) and $r_{\pm,i}=(Y_{\mathcal L_\pm,i}-\bar Y_\pm)-\hat g(\hat Y_{\mathcal L_\pm,i}-\bar{\hat Y}(\mathcal L_\pm))$ ($i=1,\ldots,N$) in time order. Given a centred pair of series $(v_{-,1},\ldots,v_{-,m})$ and $(v_{+,1},\ldots,v_{+,m})$ with raw variance $\hat s^2=\nu^{-1}\sum_{b\in\{-,+\}}\sum_{j=1}^m v_{b,j}^2$ ($\nu\geq3$), let $\hat\phi_0=(\sum_{b,j\geq2}v_{b,j}v_{b,j-1})/(\sum_{b,j\geq2}v_{b,j-1}^2)$ be the pooled lag-one autocorrelation (set to zero if the denominator vanishes), and define the positive-part prewhitening coefficient with the $O(m^{-1})$ finite-sample demeaning adjustment of \citet{marriott1954bias},
\[
\hat\phi=\min\Bigl[0.85,\max\Bigl\{0,\,\hat\phi_0+\frac{1+3\max(0,\hat\phi_0)}{m}\Bigr\}\Bigr] .
\]
Form prewhitened residuals $\tilde v_{b,j}=v_{b,j+1}-\hat\phi v_{b,j}$ ($j=1,\ldots,m-1$) with $\tilde\gamma_0=(\nu-2)^{-1}\sum_{b,j}\tilde v_{b,j}^2$ and lag-$\ell$ autocovariance $\tilde\gamma_\ell=\{2(m-1-\ell)\}^{-1}\sum_{b,j}\tilde v_{b,j}\tilde v_{b,j+\ell}$, compute the Bartlett long-run variance $\tilde\omega^2=\max\{\frac{1}{2}\tilde\gamma_0,\,\tilde\gamma_0+2\sum_{\ell=1}^L\{1-\ell/(L+1)\}\tilde\gamma_\ell\}$ and recolour via \citet{andrews1992improved}:
\[
\hat\omega^2(v;L,\nu)=\max\Bigl\{\tfrac{1}{2}\hat s^2,\,\frac{\tilde\omega^2}{(1-\hat\phi)^2}\Bigr\} .
\]
Applying this to $r_\pm$ with $L_c=\max(1,\lfloor N^{1/3}\rfloor-1)$ (giving $L_c=1$ for $N\leq26$) and $\nu_1=2N-3$ yields $\hat\omega_c^2$, and to $a_\pm$ with $L_e=\lfloor R^{1/3}\rfloor$ and $\nu_2=2R-2$ yields $\hat\omega_e^2$. Setting
\[
\hat V_1^{\rm HAC}=\hat\omega_c^2\Bigl\{\frac2N+\Bigl(\frac{K}{N+K}\Bigr)^2\frac{u^2}{S_{\mathcal L}}\Bigr\},\qquad \hat V_2^{\rm HAC}=\frac{2\hat g^2\hat\omega_e^2}{N+K},\qquad T_{\rm out}^{\rm HAC}=\frac{\hat d-d}{(\hat V_1^{\rm HAC}+\hat V_2^{\rm HAC})^{1/2}},
\]
we refer $T_{\rm out}^{\rm HAC}$ to the $t$ distribution with Welch degrees of freedom using $\nu_1$ and the effective Bartlett degrees of freedom $\nu_2^{\rm HAC}=\min\{\nu_2,\,3R/(L_e+1)\}$.

\begin{proposition}\label{prop:hac}
Let $(X_t)$ be strictly stationary, and suppose either that Condition~(M) holds with finite fourth moments and uniformly spaced outside pools $(\mathcal P_-,\mathcal P_+)$ are separated from $F_s$ and from each other by more than $m_{\rm dep}$, or that $(X_t)$ is $\alpha$-mixing with finite $(4+\delta)$ moments for some $\delta>0$ and $\sum_{k=1}^\infty k^2\alpha_{\rm mix}(k)^{\delta/(4+\delta)}<\infty$, with $F_s$ a nonempty interval separating the uniformly spaced outside pools $(\mathcal P_-,\mathcal P_+)$ and buffer $k_n\to\infty$ satisfying $\beta(k_n)/\pr(A_s)\to0$ (as in Proposition~\ref{prop:beta}). Let Condition~(C) hold with labels placed at constant integer stride $q_0=R/N\geq2$ in $\mathcal P_\pm$ ($N\geq3$), and put $g_0=\cov(\varepsilon_t,e_t)/\var(e_t)$. Suppose the residual process $\xi_t=\varepsilon_t-g_0e_t$ is uncorrelated with $(e_u)$ at all sampled lags on $\mathcal P_\pm$ (as holds whenever $\varepsilon_t=g_0e_t+\xi_t$ with $(\xi_t)$ independent of $(e_t)$) and has positive long-run variance $\omega_{c,{\rm LR}}^2>0$ on the label grid, while $(e_t)$ has positive long-run variance $\omega_{e,{\rm LR}}^2>0$ on the pool grid. If $N\to\infty$, $L_c\to\infty$ with $L_c=o(N^{1/2})$, and $L_e\to\infty$ with $L_e=o(R^{1/2})$, then given $A_s$, $T_{\rm out}^{\rm HAC}\to N(0,\sigma_\infty^2)$ in distribution with $0<\sigma_\infty^2\leq1$, so $T_{\rm out}^{\rm HAC}$ is asymptotically valid. Moreover, $\sigma_\infty^2=1$ (exact asymptotic standard normality) whenever the fixed $\frac{1}{2}$ variance floors do not bind asymptotically---that is, $\omega_{\rm LR}^2\geq\frac{1}{2}\var(v_j)$ and $(1-\phi^\ast)^2\omega_{\rm LR}^2\geq\frac{1}{2}\var(v_{j+1}-\phi^\ast v_j)$ for both $v=e$ on the pool grid and $v=\xi$ on the label grid, where $\phi^\ast=\min[0.85,\max\{0,\corr(v_j,v_{j-1})\}]$ (which holds, in particular, for every stationary first-order autoregressive process with lag-one correlation at least $-1/3$)---or if the fixed $\frac{1}{2}$ floors are replaced by any sequence $\epsilon_m\to0$.
\end{proposition}

\begin{proof}
By Proposition~\ref{prop:isolation}(a) under Condition~(M) or Proposition~\ref{prop:beta} under $\beta(k_n)/\pr(A_s)\to0$, the conditional law of $X_{\mathcal P_-\cup\mathcal P_+}$ given $A_s$ agrees asymptotically in total variation with the product of its unconditional marginals on $\mathcal P_-$ and $\mathcal P_+$, so we argue unconditionally with independent sides. By ergodic laws of large numbers on the two grids, $\hat g\to g_0$ in probability, $N^{1/2}u=O_p(1)$ and $u^2/S_{\mathcal L}=O_p(N^{-2})$. Writing $\hat d-d=\{\bar\xi(\mathcal L_+)-\bar\xi(\mathcal L_-)\}+g_0\{\bar e(\mathcal P_+)-\bar e(\mathcal P_-)\}-(\hat g-g_0)\{K/(N+K)\}u$, the final term is $o_p(N^{-1/2})$. On each side $b\in\{-,+\}$, group the pool into $N$ consecutive strata of length $q_0$ so that $N^{1/2}\{\bar\xi(\mathcal L_b)+g_0\bar e(\mathcal P_b)\}=N^{-1/2}\sum_{i=1}^N W_{b,i}$ for the stationary $q_0$-stratum variables $W_{b,i}=\xi_{\mathcal L_b,i}+(g_0/q_0)\sum_{r=1}^{q_0}e_{\mathcal P_b,(i-1)q_0+r}$, which inherit the $m_{\rm dep}$-dependence or $\alpha$-mixing and moment bounds and have zero cross-lag covariance between the $\xi$ and $e$ parts; applying the $m_{\rm dep}$-dependent or strong-mixing central limit theorem \citep{herrndorf1984functional} on each independent side yields limiting variance $\omega_{c,{\rm LR}}^2+g_0^2\omega_{e,{\rm LR}}^2/q_0$ per side, hence $N^{1/2}(\hat d-d)\to N(0,V_\infty)$ in distribution with $V_\infty=2\omega_{c,{\rm LR}}^2+2g_0^2\omega_{e,{\rm LR}}^2/q_0$. For the pool series, $\hat\phi\to\phi_e^\ast\in[0,0.85]$ in probability (the $O(R^{-1})$ Marriott--Pope term vanishes), $\hat s_e^2\to\sigma_e^2=\var(e_j)$, $\tilde\gamma_{0,e}\to\tilde\sigma_e^2=\var(e_{j+1}-\phi_e^\ast e_j)$, and the prewhitened process $e_{j+1}-\phi_e^\ast e_j$ has exact long-run variance $(1-\phi_e^\ast)^2\omega_{e,{\rm LR}}^2$. Under the fourth-moment and mixing conditions with $L_e\to\infty$ and $L_e=o(R^{1/2})$, consistency of the plug-in Bartlett kernel estimator \citep{andrews1992improved} gives $\tilde\omega_e^2\to\max\{\frac{1}{2}\tilde\sigma_e^2,(1-\phi_e^\ast)^2\omega_{e,{\rm LR}}^2\}$ in probability, and hence
\[
\hat\omega_e^2\to\omega_{e,\infty}^2=\max\Bigl\{\tfrac{1}{2}\sigma_e^2,\,\frac{\tilde\sigma_e^2}{2(1-\phi_e^\ast)^2},\,\omega_{e,{\rm LR}}^2\Bigr\}\geq\omega_{e,{\rm LR}}^2 .
\]
For the regression residuals $r_{b,i}=(\xi_{\mathcal L_b,i}-\bar\xi_b)-(\hat g-g_0)(e_{\mathcal L_b,i}-\bar e(\mathcal L_b))$, the finite $(4+\delta)$ moments and mixing rate yield $\hat g-g_0=O_p(N^{-1/2})$ and hence $|\hat\phi_c-\phi_c^\ast|=O_p(N^{-1/2})$ by the $1$-Lipschitz truncation map; propagating this estimation error into each lag-$\ell$ prewhitened autocovariance adds $O_p(N^{-1/2})$, so the $L_c$-lag Bartlett sum differs from the oracle-residual sum by $O_p(L_cN^{-1/2})=o_p(1)$ since $L_c=o(N^{1/2})$, giving $\hat\omega_c^2\to\omega_{c,\infty}^2\geq\omega_{c,{\rm LR}}^2$ in probability. Therefore $N(\hat V_1^{\rm HAC}+\hat V_2^{\rm HAC})\to V_{\rm HAC}=2\omega_{c,\infty}^2+2g_0^2\omega_{e,\infty}^2/q_0\geq V_\infty>0$ in probability, the Welch degrees of freedom diverge, and Slutsky's lemma yields $T_{\rm out}^{\rm HAC}\to N(0,\sigma_\infty^2)$ with $\sigma_\infty^2=V_\infty/V_{\rm HAC}\in(0,1]$. Equality $\sigma_\infty^2=1$ holds whenever neither floor binds ($\omega_{e,\infty}^2=\omega_{e,{\rm LR}}^2$ and $\omega_{c,\infty}^2=\omega_{c,{\rm LR}}^2$) or when the $\frac{1}{2}$ floors are replaced by $\epsilon_m\to0$. For a stationary first-order autoregressive process with parameter $\phi$, $\omega_{\rm LR}^2/\sigma_v^2=(1+\phi)/(1-\phi)\geq1/2$ for $\phi\geq-1/3$; when $\phi\geq0$, $\phi^\ast=\min(0.85,\phi)\in[0,\phi]$ gives $\tilde\sigma_v^2=\sigma_v^2\{1+(\phi^\ast)^2-2\phi\phi^\ast\}$ and $(1-\phi^\ast)^2\omega_{\rm LR}^2-\tilde\sigma_v^2=2\sigma_v^2(\phi-\phi^\ast)(1-\phi\phi^\ast)/(1-\phi)\geq0$, so $(1-\phi^\ast)^2\omega_{\rm LR}^2/\tilde\sigma_v^2\geq1>1/2$ (with equality for $\phi\in[0,0.85]$), while for $\phi\in[-1/3,0)$, $\phi^\ast=0$ so both floor ratios equal $(1+\phi)/(1-\phi)\geq1/2$.
\end{proof}

If residual and detector dynamics differ across lags (for instance, bivariate AR(1) errors with $\phi_\varepsilon\neq\phi_e$), the cross-lag covariance between $\xi_t$ and $e_u$ enters the asymptotic variance of $\hat d$, and splitting into $\hat V_1^{\rm HAC}+\hat V_2^{\rm HAC}$ is no longer guaranteed to be conservative; applying a single Bartlett HAC variance directly to the $N$ stratum scores $W_{b,i}$ avoids the cross-lag orthogonality condition at the price of reducing the effective pool sample size from $R$ to $N$.

\subsection{Flat half-window null for Theorem 3}\label{sec:S5.flat}

When $N<h$, the null chosen in Theorem~\ref{thm:drift}(a) (which minimizes unselected Mahalanobis distance) shifts $m_t$ on $\mathcal L_\pm$ and $\mathcal R_\pm$ while keeping $m_t$ fixed on the $h-N$ unlabelled times $U_\pm=H_s^\pm\setminus\mathcal L_\pm$. The next proposition tightens the null class by requiring $m_t$ to be constant across each entire half-window $H_s^\pm$.

\begin{proposition}\label{prop:flat}
In the setting of Theorem~\ref{thm:drift} with $N<h$ (the case $N=h$ reduces to Theorem~\ref{thm:drift}), restrict the allowed AI means so that $m_t$ is constant on all of $H_s^-$ and on all of $H_s^+$, as well as on each baseline block $\mathcal R_\pm$, with $0\leq-\Upsilon_s\leq B$. Put $c=\rho\sigma_e/\sigma$, $p_L=N/\{2\sigma_e^2(1-\rho^2)\}$, $p_U=(h-N)/(2\sigma_e^2)$ and $p_R=K/(2\sigma_e^2)$.
\begin{enumerate}
\item[(a)] At a change $d>0$ with constant AI mean across each of $H_s^-\cup\mathcal R_-$ and $H_s^+\cup\mathcal R_+$, every level-$\alpha/2$ test valid over this flat-window null class given $A$ rejects with probability strictly less than $1-\Phi(z-\Delta_{B,{\rm flat}})$ given $A$, where
\[
\Delta_{B,{\rm flat}}^2=\frac{d^2}{V(N,h)}+\frac{p_R(p_L+p_U)}{p_L+p_U+p_R}\max\!\Bigl(0,\,\frac{p_L}{p_L+p_U}cd-B\Bigr)^2 .
\]
In particular, $\Delta_{0,{\rm flat}}^2=d^2/V(N,K+h)$ and $\lim_{B\to\infty}\Delta_{B,{\rm flat}}^2=d^2/V(N,h)$.
\item[(b)] If $K=R>h$, the isolated regression check of Theorem~\ref{thm:drift}(b) is strictly more powerful than every test in (a) whenever $B\geq B^\ast_{\rm flat}$, where
\[
B^\ast_{\rm flat}=\frac{p_L}{p_L+p_U}cd-\Bigl[\frac{p_L+p_U+p_R}{p_R(p_L+p_U)}\Bigl\{\frac{d^2}{V(N,R)}-\frac{d^2}{V(N,h)}\Bigr\}\Bigr]^{1/2} .
\]
\end{enumerate}
\end{proposition}

\begin{proof}
(a) Consider a null law $P_0$ with the same covariance as $P_1$, constant gold-standard mean on $\mathcal L_\pm$, and AI mean shifted by $\mp\delta_m/2$ across all of $H_s^\pm$ and by $\mp(\delta_m-\upsilon)/2$ across $\mathcal R_\pm$, where $\delta_m\in\mathbb R$ and $\upsilon\in[0,B]$ gives lag $-\Upsilon_s=\upsilon$. The mean differences between $P_1$ and $P_0$ depend on the data only through four mutually independent normal contrasts: $D$ (variance $\tau^2$, mean shift $d$), $w_L=\{\bar{\hat Y}(\mathcal L_+)-\bar{\hat Y}(\mathcal L_-)\}-cD$ (variance $p_L^{-1}$, shift $\delta_m-cd$), $w_U=\bar{\hat Y}(U_+)-\bar{\hat Y}(U_-)$ (variance $p_U^{-1}$, shift $\delta_m$) and $w_R=\bar{\hat Y}(\mathcal R_+)-\bar{\hat Y}(\mathcal R_-)$ (variance $p_R^{-1}$, shift $\delta_m-\upsilon$). The squared Mahalanobis distance is
\[
\Delta^2(\delta_m,\upsilon)=\frac{d^2}{\tau^2}+p_L(\delta_m-cd)^2+p_U\delta_m^2+p_R(\delta_m-\upsilon)^2 .
\]
Minimizing first over $\delta_m$ gives $\delta_m(\upsilon)=\{p_Lcd+p_R\upsilon\}/(p_L+p_U+p_R)>0$ and value $d^2/\tau^2+\{p_Lp_U/(p_L+p_U)\}(cd)^2+\{p_R(p_L+p_U)/(p_L+p_U+p_R)\}\{\upsilon-p_Lcd/(p_L+p_U)\}^2$. Direct algebra shows $d^2/\tau^2+\{p_Lp_U/(p_L+p_U)\}(cd)^2=d^2/V(N,h)$, and minimizing over $\upsilon\in[0,B]$ at $\upsilon^\ast=\min\{B,p_Lcd/(p_L+p_U)\}$ yields $\Delta_{B,{\rm flat}}^2$ (and $d^2/V(N,K+h)$ at $B=0$). For the resulting log-likelihood ratio $L=(d/\tau^2)D+p_L(\delta_m^\ast-cd)w_L+p_U\delta_m^\ast w_U+p_R(\delta_m^\ast-\upsilon^\ast)w_R$, writing $\sigma_e(2h)^{1/2}T_s=N(w_L+cD)+(h-N)w_U$ gives $\sigma_e(2h)^{1/2}\cov(T_s,L)=Ncd+N(\delta_m^\ast-cd)+(h-N)\delta_m^\ast=h\delta_m^\ast>0$. Hence $A$ is not independent of $L$, and Lemma~\ref{lem:convex} gives strict inequality. Part (b) follows by solving $\Delta_{B,{\rm flat}}^2\leq d^2/V(N,R)$, which has a unique solution $B^\ast_{\rm flat}>0$ whenever $R>h$ because $V(N,R)<V(N,h)$.
\end{proof}

\subsection{Estimated slope with labels in the window}\label{sec:S5.5}

For labels that stay in the window let $\hat\sigma_{e,\mathcal R}^2$ be the pooled variance of the AI readings within $\mathcal R_-$ and within $\mathcal R_+$, on $2K-2$ degrees of freedom, and put
\begin{equation}\label{eq:S-Tin}
T_{\rm in}=\frac{D-\hat gu-d}{(\hat V_{1}^{\rm in}+\hat V_{2}^{\rm in})^{1/2}},\qquad\hat V_1^{\rm in}=\hat\sigma_c^2\Bigl(\frac2N+\frac{u^2}{S_{\mathcal L}}\Bigr),\qquad\hat V_2^{\rm in}=\frac{2\hat g^2\hat\sigma_{e,\mathcal R}^2}{K} .
\end{equation}
We refer it to the $t$ distribution with $(\hat V_1^{\rm in}+\hat V_2^{\rm in})^2/\{(\hat V_1^{\rm in})^2/(2N-3)+(\hat V_2^{\rm in})^2/(2K-2)\}$ degrees of freedom, capped at $\max(2N-3,2K-2)$.

\begin{proposition}\label{prop:inwindow}
Let Condition (L) hold, let (C) hold with $\mathcal R_\pm$ disjoint from $F_s$ and from the label blocks, wherever the labels are, and let $N\to\infty$ and $K/N\to c\in(0,\infty)$ for a sequence of local rules with $\pr(A_s)$ bounded away from zero. Then $T_{\rm in}\to N(0,1)$ in distribution given $A_s$.
\end{proposition}

\begin{proof}
By (\ref{eq:S-identity}), $D-\hat gu-d=\{\bar\xi(\mathcal L_+)-\bar\xi(\mathcal L_-)+gw\}-(\hat g-g)u$. The braces are independent of $A_s$ by the proof of Proposition~\ref{prop:levels}(b), and $(N/2)^{1/2}$ times them tends to $N(0,\sigma_c^2+g^2\sigma_e^2/c)$ in distribution. Without conditioning, $\hat g\to g$, $\hat\sigma_c^2\to\sigma_c^2$, $\hat\sigma_{e,\mathcal R}^2\to\sigma_e^2$, $u^2/S_{\mathcal L}=O_p(N^{-2})$ and $N^{1/2}(\hat g-g)u\to0$ in probability. An event of probability tending to zero has conditional probability tending to zero given $A_s$, since $\pr(A_s)$ is bounded below, so these limits hold given $A_s$, and Slutsky's lemma applies.
\end{proof}

Threshold alarms with bounded gaps satisfy the condition on $\pr(A_s)$. A local maximum where the AI mean is constant under continuous errors with a complete comparison neighbourhood ($n\geq3h$, excluding ties) does not: two local maxima are more than $h$ apart, so its probability at any one time is at most $1/h$, and $N\leq h$. There the use of $T_{\rm in}$ rests on the simulations of Section~\ref{sec:S6.7}.

\section{Simulation study}\label{sec:S6}

\subsection{Designs}\label{sec:S6.1}

The AI errors and the Gaussian gold-standard errors have unit variance. Gaussian pairs have correlation $\rho=0.8$ and are generated as $\varepsilon_t=0.8e_t+0.6\zeta_t$ with independent standard normal $e_t$ and $\zeta_t$. A binary label equals one when the Gaussian gold-standard reading exceeds 0.5. Where the gold-standard mean is zero its success probability is 0.309, its standard deviation is 0.462 and its correlation with the AI error is 0.610. Autoregressive pairs follow a first-order model with coefficient 0.5 or 0.7 in both series and innovation correlation 0.8, so that $\rho_{\rm LR}=0.8$. One-dependent pairs are $e_t=v_t$ and $\varepsilon_t=(w_t+v_{t-1})/2^{1/2}$ with independent standard normal sequences $v$ and $w$; their correlation is zero at equal times and $\rho_{\rm LR}=2^{-1/2}$.

The half-window is $h=20$ unless stated otherwise. Threshold alarms are raised at a fixed time when $T_s>3$ (in long-run units for dependent errors). Local maxima satisfy $|T_s|>3$ and $|T_s|\geq|T_{s'}|$ for $|s'-s|\leq h$ and have the direction of the sign of $T_s$. Binary segmentation uses the cumulative-sum statistic with known scale, threshold 3 and minimum segment length 30, or 15 when it searches the even times only. Labels inside the window are the $N$ time points nearest to $s$ on each side, or the $N$ farthest where stated; labels outside are the first $N$ time points beyond the footprint and any buffer. Unless stated otherwise the standard deviation of the contrast is known. Table~\ref{tab:sim_experiments} lists the experiments, including the placement-curve runs behind Fig.~\ref{fig:placement} (constant AI mean over 270\,000 series of length 400 and AI jump of $1.5\sigma_e$ conditioned on an alarm at the jump $s=80$ over 180\,000 series of length 160, using $M=160$ Monte Carlo draws for $p^\ast$). Standard errors are binomial, and where one series can contribute several alarms the series is the sampling unit.

\begin{table}[!htbp]
\tbl{Simulation experiments}{%
\begin{tabular}{@{}llrr@{}}
\toprule
Alarm rule & Errors & Replications & Alarms \\
\midrule
\emph{Fixed time, known scale} & & & \\
\quad $T_s>3$, $\omega_s=3$ & Gaussian and binary & $7.5\times10^{7}$ & 101\,053 \\
\quad $T_s>3$, $\omega_s=1.5$ & Gaussian and binary & $1.5\times10^{6}$ & 100\,441 \\
\quad $T_s>3$, $\omega_s=0$ & Gaussian and binary & $2\times10^{5}$ & 100\,104 \\
\quad $T_s>3$, $\omega_s=-1.5$ & Gaussian and binary & $1.1\times10^{5}$ & 102\,565 \\
\quad $T_s>3$, long-run units & Autoregressive ($\phi=0.5,0.7$) & Conditional & 100\,000 \\
\quad $T_s>3$, all times & One-dependent & Conditional & 100\,000 \\
\quad $T_s>3$, every fourth time & One-dependent & Conditional & 100\,000 \\
\emph{Local maxima, known scale} & & & \\
\quad No change, $n=400$ & Gaussian and binary & $2.5\times10^{5}$ & 69\,827 \\
\quad AI jump of $1.5\sigma_e$, $n=360$ & Gaussian & $6\times10^{4}$ & 59\,400 \\
\emph{Local maxima, placement curves (Fig.~\ref{fig:placement})} & & & \\
\quad Constant AI mean, $n=400$ & Gaussian & $2.7\times10^{5}$ & 74\,989 \\
\quad AI jump of $1.5\sigma_e$ at $s=80$, $n=160$ & Gaussian & $1.8\times10^{5}$ & 66\,282 \\
\emph{Binary segmentation, known scale, $n=400$} & & & \\
\quad Search over all times & Gaussian and binary & $2\times10^{6}$ & 111\,931 \\
\quad Search over even times & Gaussian and binary & $2\times10^{6}$ & 102\,172 \\
\emph{Local maxima, comparison of remedies, $n=240$} & & & \\
\quad No change & Gaussian and binary & $10^{6}$ & 100\,316 \\
\quad AI jump of $1.5\sigma_e$ & Gaussian and binary & $10^{5}$ & 99\,037 \\
\quad AI drift of $1.5\sigma_e$ over 40 time points & Gaussian and binary & $10^{5}$ & 80\,845 \\
\quad Wide curved AI drift & Gaussian and binary & $6\times10^{4}$ & 17\,644 \\
\quad Change of $\sigma$ with AI jump of $1.5\sigma_e$ & Gaussian and binary & $10^{5}$ & 98\,981 \\
\quad Brief true change (30 steps) & Gaussian and binary & $5\times10^{4}$ & 47\,525 \\
\bottomrule
\end{tabular}}
\label{tab:sim_experiments}
\begin{tabnote}
Replications are windows in the first block (or exact conditional Gaussian draws given $T_s>3$ for dependent errors) and series in the others. An alarm is counted if labels in all placements fit into the series and, in the rows with a jump, a drift or a change, if it lies within $h$ of its centre (or at $s=80$ in the placement-curve jump row; both placement-curve rows use $M=160$ draws for $p^\ast$; the wide-drift and brief-change rows yield 17\,796 and 47\,549 alarms in their binary replicates). Where Gaussian and binary labels are listed together they share the AI series and the alarms, except in the wide-drift and brief-change rows. The experiments of the first two and fourth blocks have counterparts without selection, in which the location is fixed or drawn at random, for the rates quoted as rates without selection. The scale of the contrast of the labels is known except in the last block (other than the conditional test) and in the outside-regression block of Table~\ref{tab:sim_dependence}. The scale of the scan is known throughout.
\end{tabnote}
\end{table}

\subsection{Threshold alarms}\label{sec:S6.2}

Table~\ref{tab:sim_threshold} gives the two-sided rates behind Fig.~\ref{fig:paradox} and the corresponding results for binary labels. The bias does not depend on the number or the placement of the labels, as Theorem~\ref{thm:naive}(b) states, for binary labels as well as for Gaussian errors. For binary labels its theoretical value follows from the Gaussian reading behind the label. Given $Z_s$, that reading has mean $\pm0.8(2h)^{-1/2}Z_s$ and variance $1-0.64/(2h)$ at a time in $H_s^\pm$, so the success probability at each time is a normal probability, to be averaged over $Z_s>\omega_s$. The rates for binary labels do not increase steadily with $N$, because the rejection region of a binomial comparison changes in jumps; without selection the rate already varies between 0 and 9.1\%.

\begin{table}[!htbp]
\setlength{\tabcolsep}{4pt}
\tbl{Labels inside the window of a threshold alarm}{%
\begin{tabular}{@{}lccccc@{}}
\toprule
 & $\omega_s=3$ & $\omega_s=1.5$ & $\omega_s=0$ & $\omega_s=-1.5$ & Outside \\
\midrule
\emph{Gaussian errors} & & & & & \\
\quad Rate, $N=1$ & 8.6 [8.7] & 6.1 [6.1] & 4.9 [5.0] & 4.9 [4.9] & 5.0 [5.0] \\
\quad Rate, $N=2$ & 12.4 [12.4] & 7.1 [7.1] & 5.0 [5.0] & 4.9 [4.8] & 5.1 [5.0] \\
\quad Rate, $N=5$ & 24.2 [24.2] & 10.4 [10.3] & 5.0 [5.0] & 4.6 [4.6] & 5.1 [5.0] \\
\quad Rate, $N=10$ & 45.1 [45.1] & 15.5 [15.6] & 5.0 [5.0] & 4.2 [4.2] & 5.0 [5.0] \\
\quad Rate, $N=15$ & 66.3 [66.3] & 20.8 [21.0] & 5.0 [5.0] & 3.8 [3.9] & 4.9 [5.0] \\
\quad Rate, $N=20$ & 85.3 [85.3] & 26.5 [26.6] & 5.0 [5.0] & 3.4 [3.5] & 5.0 [5.0] \\
\quad Bias, theory & 0.831 & 0.490 & 0.202 & 0.035 & 0 \\
\quad Bias, range over $N$ & 0.829 to 0.836 & 0.485 to 0.500 & 0.201 to 0.206 & 0.034 to 0.038 & -- \\[3pt]
\emph{Binary labels} & & & & & \\
\quad Rate, $N=1$ & 0.0 & 0.0 & 0.0 & 0.0 & 0.0 [0.0] \\
\quad Rate, $N=2$ & 15.0 & 10.8 & 9.1 & 8.9 & 9.2 [9.1] \\
\quad Rate, $N=5$ & 21.9 & 12.2 & 8.1 & 8.0 & 8.2 [8.1] \\
\quad Rate, $N=10$ & 18.5 & 6.6 & 2.7 & 2.4 & 2.7 [2.7] \\
\quad Rate, $N=15$ & 46.7 & 18.9 & 7.4 & 6.5 & 7.3 [7.3] \\
\quad Rate, $N=20$ & 54.5 & 19.3 & 5.9 & 4.9 & 5.9 [5.8] \\
\quad Bias, theory & 0.288 & 0.172 & 0.071 & 0.012 & 0 \\
\quad Bias, range over $N$ & 0.287 to 0.292 & 0.171 to 0.174 & 0.070 to 0.074 & 0.012 to 0.014 & -- \\
\bottomrule
\end{tabular}}
\label{tab:sim_threshold}
\begin{tabnote}
Two-sided rates (\%) given $T_s>3$, $h=20$, known scale; between 100\,104 and 102\,565 alarms per column, standard errors at most 0.16. Brackets: Theorem~\ref{thm:naive}(c), or the level of the test without selection, which for binary labels is an exact binomial calculation. Outside: first $N$ times beyond the window at $\omega_s=3$. The range of the bias also covers $N=1,5$ at the far ends of the window. At all four gaps, every binary rate outside the window, and every in-window rate when the two errors are uncorrelated, lies within 0.21 of its exact value.
\end{tabnote}
\end{table}

\subsection{Regression with known slope}\label{sec:S6.3}

The results in Table~\ref{tab:sim_regression} agree with Proposition~\ref{prop:levels} and Proposition~\ref{prop:inbaseline}. With labels and baselines outside the footprint the test keeps its level and the variance falls as predicted. With labels in the window and baselines outside, the contrast is unbiased for Gaussian errors, and for binary labels a bias of $-0.005$ remains out of 0.288, because the success probability is nearly linear in the AI error over the range that matters. With baselines inside the window the whole bias returns.

\begin{table}[!htbp]
\setlength{\tabcolsep}{4pt}
\tbl{Regression with known slope after a threshold alarm}{%
\begin{tabular}{@{}lcccc@{}}
\toprule
 & $\omega_s=3$ & $\omega_s=1.5$ & $\omega_s=0$ & $\omega_s=-1.5$ \\
\midrule
\emph{Labels outside, baselines outside} & & & & \\
\quad Gaussian, rate [5.0] & 4.9 & 5.0 & 5.0 & 5.0 \\
\quad Gaussian, variance ratio [0.424] & 0.421 & 0.424 & 0.426 & 0.423 \\
\quad Binary, rate [5.0] & 4.9 & 4.9 & 5.0 & 5.0 \\
\quad Binary, bias [0] & 0.002 & 0.000 & $-$0.001 & 0.001 \\
\emph{Labels in the window, baselines outside} & & & & \\
\quad Gaussian, rate [5.0] & 4.9 & 5.0 & 5.1 & 4.9 \\
\quad Gaussian, bias [0] & 0.000 & $-$0.001 & $-$0.001 & 0.000 \\
\quad Binary, bias [theory] & $-$0.005 [$-$0.005] & $-$0.001 [0.000] & $-$0.001 [0.000] & 0.000 [0.000] \\
\emph{Labels in the window, baselines in the window} & & & & \\
\quad Gaussian, bias [theory] & 0.830 [0.831] & 0.490 [0.490] & 0.202 [0.202] & 0.036 [0.035] \\
\quad Binary, bias [theory] & 0.287 [0.288] & 0.172 [0.172] & 0.071 [0.071] & 0.013 [0.012] \\
\emph{Labels outside, baselines in the window} & & & & \\
\quad Gaussian, bias [theory] & 0.831 [0.831] & 0.490 [0.490] & 0.201 [0.202] & 0.036 [0.035] \\
\quad Binary, bias [theory] & 0.294 [0.292] & 0.172 [0.173] & 0.070 [0.071] & 0.013 [0.012] \\
\bottomrule
\end{tabular}}
\label{tab:sim_regression}
\begin{tabnote}
Two-sided rates (\%), and biases of the adjusted contrast, with known slope $g$, known variances, $N=10$ and $K=100$; inside the window the baselines are the two half-windows. Same alarms as Table~\ref{tab:sim_threshold}; standard errors at most 0.1 for rates, 0.003 for variance ratios and 0.002 for biases. Theory: Proposition~\ref{prop:levels}(a,b) and Proposition~\ref{prop:inbaseline}. The variance ratio is $1-\rho^2(1-N/K)$, as in Proposition~\ref{prop:levels}(b), because the slope is $g$ in every row. For binary labels the adjusted test rejects 5.0\% without selection.
\end{tabnote}
\end{table}

\subsection{Tests with an estimated slope}\label{sec:S6.4}

For Table~\ref{tab:sim_tests} the label and baseline blocks are drawn directly, without an alarm, because by Proposition~\ref{prop:isolation}(a) isolated blocks have the same law given any alarm whose footprint they avoid. Besides the laws of Section~\ref{sec:S6.1} the table uses bivariate $t_4$ errors scaled to unit variance and correlation 0.8, and Gaussian errors whose laws differ between the two sides, as Proposition~\ref{prop:estslope}(a) allows.

The statistic $T_{\rm out}$ keeps its size between 4.7\% and 5.2\% in all sixteen settings of Table~\ref{tab:sim_tests}, and it has the highest power in all thirteen settings with a shift. In each of these the correlation is at least 0.5; when it is near zero regression has nothing to gain, and by Proposition~\ref{prop:estslope}(b) the estimated slope makes the contrast slightly more variable. The exact Gaussian test of Section~\ref{sec:S5.3} is less powerful than $T_{\rm out}$ by 0.1 to 2.1 percentage points and is not available when $K<N$.

Three finite-sample regimes merit explicit calibration checks (each over $10^5$--$2\times10^5$ draws). First, at strict levels relevant for Holm or Benjamini--Hochberg multiple testing ($\rho=0.8$, $K=2N$), $T_{\rm out}$ shows mild tail inflation for small $N$: at $\alpha=0.5\%$ and $0.1\%$, its rejection rates are 0.62\% and 0.17\% for $N=5$, 0.57\% and 0.13\% for $N=8$, 0.56\% and 0.12\% for $N=10$, and 0.55\% and 0.11\% for $N=20$, while the exact Scheff\'e test holds nominal size throughout (0.50\% and 0.10\% at $N=5$, at a power cost of 51.8\% against 73.5\% for $T_{\rm out}$ at shift $2\sigma$, $\alpha=0.5\%$); with $N=2$ the ordinary two-sample $t$ test is exact and more powerful (21.8\% against 14.5\% at shift $2\sigma$, $\alpha=5\%$). Second, for rare binary labels ($\rho=0.8$ before thresholding, $K=2N$), both unadjusted $t$ and $T_{\rm out}$ remain conservative under the null without size inflation, though all-zero label blocks become common once $Np_0\lesssim1$: at $p_0=0.10$, null sizes are 1.0\% (unadjusted) and 2.4\% ($T_{\rm out}$, 12.0\% zero residual variance) for $N=10$, improving to 3.9\% and 4.0\% (1.5\% zero variance) for $N=20$, with $T_{\rm out}$ raising power at a $1\sigma$ latent shift ($p_1=0.39$) from 27.3\% to 37.7\% ($N=10$) and from 59.5\% to 68.8\% ($N=20$); at $p_0=0.05$, null sizes are 0.1\% and 1.0\% ($N=10$, 35.8\% zero variance) and 1.2\% and 1.9\% ($N=20$, 13.0\% zero variance, power 47.5\% to 52.7\%); at $p_0=0.02$, zero-variance rates reach 66.7\% ($N=10$) and 44.3\% ($N=20$), calling for larger $N$ or exact count tests. Third, under independent Gaussian errors ($\rho=0.8$, paired 50\,000-draw comparison), the prewhitened statistic $T_{\rm out}^{\rm HAC}$ keeps size at 5.01\% ($N=8,K=16$) and 4.99\% ($N=10,K=20$) with 1.8--2.0 percentage points less power at a $0.5\sigma$ shift than $T_{\rm out}$ (22.5\% against 24.3\% and 27.4\% against 29.4\%, compared with 24.0\% and 29.2\% in Table~\ref{tab:sim_tests}), while holding size at 4.11\% under MA(1) ($\theta=0.5$, where $T_{\rm out}$ reaches 8.58\%) and 3.99\% under negative AR(1) ($\phi=-0.4$, where $T_{\rm out}$ gives 2.28\%, both at $N=10,K=20$).

\begin{table}[!htbp]
\setlength{\tabcolsep}{5pt}
\tbl{Tests with an estimated slope on isolated labels}{%
\begin{tabular}{@{}lccccccccc@{}}
\toprule
 & & & & \multicolumn{3}{c}{No shift} & \multicolumn{3}{c}{Shift of $0.5\sigma$} \\
Errors & $N$ & $K$ & $\rho$ & Unadjusted & Regression & Exact & Unadjusted & Regression & Exact \\
\midrule
Gaussian & \phantom{0}5 & 100 & 0.80 & 5.1 & 5.2 & 5.0 & 10.7 & 18.8 & 17.8 \\
 & \phantom{0}8 & \phantom{0}16 & 0.00 & 5.0 & 4.8 & 5.1 & -- & -- & -- \\
 & \phantom{0}8 & \phantom{0}16 & 0.80 & 5.1 & 5.1 & 4.9 & 15.3 & 24.0 & 21.9 \\
 & \phantom{0}8 & \phantom{0}16 & 0.95 & 4.9 & 5.0 & 4.9 & -- & -- & -- \\
 & 10 & \phantom{00}5 & 0.80 & 5.0 & 4.9 & -- & 18.6 & 22.6 & -- \\
 & 10 & \phantom{0}20 & 0.80 & 5.0 & 5.1 & 5.0 & 18.4 & 29.2 & 27.2 \\
 & 10 & 100 & 0.00 & 5.0 & 5.0 & 5.0 & -- & -- & -- \\
 & 10 & 100 & 0.50 & 5.0 & 4.9 & 4.9 & 18.6 & 21.8 & 21.7 \\
 & 10 & 100 & 0.80 & 4.9 & 4.9 & 4.9 & 18.5 & 36.6 & 35.4 \\
 & 20 & 100 & 0.80 & 5.1 & 5.0 & 4.9 & 33.8 & 61.5 & 60.4 \\
 & 20 & 100 & 0.90 & 4.9 & 4.9 & 4.9 & 33.5 & 77.8 & 76.0 \\
Unequal & 10 & \phantom{0}20 & 0.80 & 4.8 & 5.0 & 5.1 & 18.7 & 27.5 & 25.8 \\
Binary & 10 & 100 & 0.61 & 3.7 & 5.0 & 5.0 & 11.9 & 18.0 & 17.8 \\
 & 20 & 100 & 0.61 & 5.3 & 5.1 & 5.0 & 22.5 & 31.9 & 31.5 \\
$t_4$ & 10 & 100 & 0.80 & 4.5 & 4.7 & 4.7 & 21.5 & 42.2 & 40.8 \\
 & 20 & 100 & 0.80 & 4.7 & 4.8 & 4.8 & 37.5 & 65.0 & 64.1 \\
\bottomrule
\end{tabular}}
\label{tab:sim_tests}
\begin{tabnote}
Rejection rates (\%) of two-sided 5\% tests with $N$ labels and $K$ baselines per side, from $10^5$ draws per entry; standard errors at most 0.16, and 0.07 for a rate of 5\%. Here $\rho$ is the correlation of label and AI reading without a shift. Unadjusted: two-sample $t$ test. Regression: the statistic $T_{\rm out}$. Exact: the exact $t_{2N-3}$ test of Section~\ref{sec:S5.3}, undefined for $K<N$. Three settings were run only without a shift. Unequal: Gaussian errors, with twice the standard deviation of the AI errors after the change. Binary labels are Gaussian readings thresholded at 0.5; before thresholding their correlation with the AI reading is 0.8, and the shift, also applied before thresholding, raises the success probability from 0.309 to 0.500. The $t_4$ pairs are bivariate $t$ with four degrees of freedom and unit variances. With binary labels and $N=10$ the residual variance was zero in 62 of the 200\,000 draws, which count as no rejection.
\end{tabnote}
\end{table}

\FloatBarrier

\subsection{Serial dependence, local maxima and segmentation}\label{sec:S6.5}

The simulated values in Table~\ref{tab:sim_dependence} agree with Proposition~\ref{prop:gaussdep} at the uniform threshold $T_s>3$ in long-run units. With labels just outside the window and no buffer the two-sided rate stays near 5\% while the rates with and against the alarm diverge (3.5\% against 1.7\% at $\phi=0.5$, and 5.4\% against 1.0\% at $\phi=0.7$), so the two-sided rate alone hides the echo. Stronger dependence requires a wider buffer (ten steps at $\phi=0.7$ against five at $\phi=0.5$), matching Proposition~\ref{prop:beta}. Errors that are uncorrelated at equal times echo as strongly as their long-run correlation implies. In the bottom block, interleaving baselines without autocorrelation adjustment inflates $T_{\rm out}$ to 15.1\% at consecutive spacing ($q=1$, $\phi=0.5$) and to 10.0\% at $q=3$, $\phi=0.7$; the prewhitened statistic $T_{\rm out}^{\rm HAC}$ restores two-sided size to 5.0\%--5.2\% (2.4\%--2.7\% per direction) in every regime.

In Table~\ref{tab:sim_localmax} the unadjusted check with labels in the window rejects too often with the alarm and too seldom against it in every row, whatever the distance from the jump, as Theorem~\ref{thm:naive}(a) requires. Near a jump of the AI mean the rate with the alarm need not grow with the number of labels, because labels far from $s$ are less tilted there. The two-sided rate grows with the distance of the alarm from the jump, because an alarm far from the jump needs favourable noise. Labels just beyond the window, still inside the footprint, are tilted the other way in both experiments. The last three rows show the mechanism of Proposition~\ref{prop:levels}(c): regression in place keeps its level when no label lies across the jump, and it confirms almost a third of the false alarms when some do.

After segmentation of the whole series, labels 20 to 30 time points away from the alarm are still inside the footprint (Table~\ref{tab:sim_segmentation}). Reserving the odd times before the search restores, in both directions, the rates of the test without selection.

\begin{table}[!htbp]
\tbl{Serially dependent errors after a threshold alarm ($T_s>3$ in long-run units)}{%
\begin{tabular}{@{}lccccc@{}}
\toprule
 & With & Against & Two-sided & Theory & Bias [theory] \\
\midrule
\emph{Autoregressive ($\phi=0.5$, known exact contrast SD)} & & & & & \\
\quad In window, $N=2$ & 12.1 & 0.2 & 12.3 & 12.3 & 0.793 [0.793] \\
\quad In window, $N=5$ & 26.4 & 0.0 & 26.5 & 26.1 & 1.183 [1.176] \\
\quad In window, $N=10$ & 50.9 & 0.0 & 50.9 & 51.1 & 1.375 [1.375] \\
\quad In window, $N=20$ & 89.5 & 0.0 & 89.5 & 89.4 & 1.428 [1.428] \\
\quad Outside, buffer 0, $N=10$ & 3.5 & 1.7 & 5.2 & 5.2 & 0.109 [0.106] \\
\quad Outside, buffer 5, $N=10$ & 2.6 & 2.4 & 5.1 & 5.0 & 0.005 [0.003] \\
\quad Outside, buffer 10, $N=10$ & 2.5 & 2.5 & 5.1 & 5.0 & 0.001 [0.000] \\
\emph{Autoregressive ($\phi=0.7$, known exact contrast SD)} & & & & & \\
\quad In window, $N=10$ & 59.8 & 0.0 & 59.8 & 59.7 & 1.790 [1.787] \\
\quad Outside, buffer 0, $N=10$ & 5.4 & 1.0 & 6.4 & 6.4 & 0.331 [0.326] \\
\quad Outside, buffer 5, $N=10$ & 2.9 & 2.2 & 5.1 & 5.0 & 0.053 [0.055] \\
\quad Outside, buffer 10, $N=10$ & 2.5 & 2.4 & 5.0 & 5.0 & 0.010 [0.009] \\
\quad Outside, buffer 15, $N=10$ & 2.5 & 2.4 & 4.9 & 5.0 & 0.001 [0.002] \\
\emph{One-dependent errors, no correlation at equal times} & & & & & \\
\quad In window, $N=5$ & 14.1 & 0.1 & 14.2 & 14.3 & 0.588 [0.587] \\
\quad In window, $N=20$ & 59.3 & 0.0 & 59.3 & 59.4 & 0.679 [0.679] \\
\quad Outside, buffer 0, $N=10$ & 3.1 & 2.1 & 5.1 & 5.1 & 0.036 [0.037] \\
\quad Outside, buffer 1, $N=10$ & 2.6 & 2.5 & 5.1 & 5.0 & 0.001 [0.000] \\
\quad Reserved times, buffer 0, $N=5$ & 35.3 & 0.0 & 35.3 & 35.1 & 1.031 [1.028] \\
\quad Reserved times, buffer 1, $N=5$ & 2.4 & 2.5 & 4.9 & 5.0 & 0.001 [0.000] \\
\midrule
\emph{Outside regression ($N=10$, $K=20$, estimated slope)} & & & & & \\[2pt]
\quad $\phi=0.5$, buffer 5, spacing $q=1$: $T_{\rm out}$ / $T_{\rm out}^{\rm HAC}$ & 7.5 / 2.5 & 7.5 / 2.6 & 15.1 / 5.1 & -- & -- \\[2pt]
\quad $\phi=0.5$, buffer 5, spacing $q=3$: $T_{\rm out}$ / $T_{\rm out}^{\rm HAC}$ & 3.1 / 2.5 & 2.9 / 2.4 & 6.0 / 5.0 & -- & -- \\[2pt]
\quad $\phi=0.7$, buffer 10, spacing $q=3$: $T_{\rm out}$ / $T_{\rm out}^{\rm HAC}$ & 5.0 / 2.7 & 5.0 / 2.6 & 10.0 / 5.2 & -- & -- \\[2pt]
\quad $\phi=0.7$, buffer 15, spacing $q=3$: $T_{\rm out}$ / $T_{\rm out}^{\rm HAC}$ & 5.0 / 2.6 & 4.9 / 2.5 & 9.9 / 5.1 & -- & -- \\
\bottomrule
\end{tabular}}
\label{tab:sim_dependence}
\begin{tabnote}
Rates (\%) given $T_s>3$ in long-run units, $h=20$, from $10^5$ conditional Gaussian draws per row in the first three blocks and $5\times10^4$ in the fourth; standard errors at most 0.16 for rates and 0.004 for biases. Theory: exact two-sided rate and bias from Proposition~\ref{prop:gaussdep}. Autoregressive errors have coefficient $\phi$ in both series and innovation correlation 0.8 ($\rho_{\rm LR}=0.8$). One-dependent errors are $e_t=v_t$ and $\varepsilon_t=(w_t+v_{t-1})/2^{1/2}$ ($\rho_{\rm LR}=2^{-1/2}$); the rule with reserved times searches every fourth time. The fourth block compares unadjusted $T_{\rm out}$ against the prewhitened autocorrelation-robust statistic $T_{\rm out}^{\rm HAC}$ of Section~\ref{sec:S5.3} with interleaved labels at spacing $q$.
\end{tabnote}
\end{table}

\begin{table}[!htbp]
\tbl{Local-maximum alarms}{%
\begin{tabular}{@{}lcccc@{}}
\toprule
 & With & Against & Two-sided & Theory \\
\midrule
\emph{No change} & & & & \\
\quad In window, $N=1$ & 15.3 & 0.0 & 15.3 & -- \\
\quad In window, $N=5$ & 32.9 & 0.0 & 32.9 & -- \\
\quad In window, $N=10$ & 49.5 & 0.0 & 49.5 & -- \\
\quad In window, $N=20$ & 86.0 & 0.0 & 86.0 & -- \\
\quad In window, binary, $N=20$ & 56.0 & 0.0 & 56.0 & -- \\
\quad Just beyond the window, $N=10$ & 1.8 & 2.6 & 4.3 & -- \\
\quad Outside, $N=10$ & 2.6 & 2.5 & 5.1 & 5.0 \\
\quad Outside, $N=20$ & 2.6 & 2.6 & 5.2 & 5.0 \\
\quad Outside, binary, $N=10$ & 1.3 & 1.4 & 2.7 & 2.7 \\
\quad Outside, binary, $N=20$ & 2.9 & 3.0 & 5.9 & 5.8 \\
\emph{AI jump of $1.5\sigma_e$, alarms within $h$ of it} & & & & \\
\quad In window, $N=5$ & 9.0 & 0.2 & 9.2 & -- \\
\quad In window, $N=10$ & 7.3 & 0.4 & 7.7 & -- \\
\quad In window, $N=20$ & 7.9 & 0.3 & 8.2 & -- \\
\quad \quad $N=20$, at the jump & 4.3 & 0.5 & 4.8 & -- \\
\quad \quad $N=20$, 1 to 2 steps away & 6.4 & 0.3 & 6.6 & -- \\
\quad \quad $N=20$, 3 to 5 steps away & 10.7 & 0.0 & 10.8 & -- \\
\quad \quad $N=20$, 6 to 13 steps away & 21.7 & 0.0 & 21.7 & -- \\
\quad \quad $N=20$, 14 to 20 steps away & 63.6 & 0.0 & 63.6 & -- \\
\quad Just beyond the window, $N=10$ & 1.3 & 4.2 & 5.6 & -- \\
\quad Outside, $N=10$ & 2.5 & 2.5 & 5.0 & 5.0 \\
\quad Regression in place, all alarms & 9.6 & 2.0 & 11.6 & 11.4 \\
\quad Regression in place, no label across the jump & 2.5 & 2.6 & 5.1 & 5.0 \\
\quad Regression in place, some labels across the jump & 31.1 & 0.4 & 31.5 & 30.8 \\
\bottomrule
\end{tabular}}
\label{tab:sim_localmax}
\begin{tabnote}
Rates (\%) at local maxima above 3, $h=20$, $\rho=0.8$, known scales; 69\,827 and 59\,400 alarms, standard errors clustered by series at most 0.4 except in the two rows farthest from the jump, where they are at most 0.7 and 2.5. Outside: beyond $(s-2h,s+2h]$. Just beyond the window: the first ten times of $(s+h,s+2h]$ and the last ten of $(s-2h,s-h]$. Theory: two-sided rate without selection, and in the last three rows the mean over the alarms of the rate implied by Proposition~\ref{prop:levels}(b,c) at their distances from the jump. Regression in place uses the known slope, the third to the twelfth time on each side of $s$ as labels and 100 baselines per side outside the footprint. A threshold alarm at the same distances would give two-sided rates of 4.8, 4.5 and 4.0 in the window at $N=5$, 10 and 20.
\end{tabnote}
\end{table}

\begin{table}[!htbp]
\tbl{Alarms from binary segmentation}{%
\begin{tabular}{@{}lcccccc@{}}
\toprule
 & \multicolumn{3}{c}{Gaussian} & \multicolumn{3}{c}{Binary} \\
 & With & Against & Two-sided & With & Against & Two-sided \\
\midrule
\emph{Search over all times, 111\,931 alarms} & & & & & & \\
\quad Labels in the window & 36.6 & 0.0 & 36.6 & 15.8 & 0.0 & 15.8 \\
\quad Labels 20 to 30 time points away & 11.5 & 0.2 & 11.6 & 5.1 & 0.2 & 5.3 \\
\emph{Search over even times, 102\,172 alarms} & & & & & & \\
\quad Labels at searched times & 41.7 & 0.0 & 41.7 & 17.9 & 0.0 & 17.9 \\
\quad Labels at reserved odd times & 2.5 & 2.5 & 4.9 & 1.3 & 1.4 & 2.7 \\
\bottomrule
\end{tabular}}
\label{tab:sim_segmentation}
\begin{tabnote}
Rates (\%) for $n=400$, $N=10$, known scale, threshold 3 and minimum segment length 30, over $2\times10^6$ series without a change; standard errors clustered by series at most 0.2. Without selection the two-sided rate is 5.0 for Gaussian and 2.7 for binary labels.
\end{tabnote}
\end{table}

\FloatBarrier

A scan whose scale is estimated from the searched series has the whole record as its footprint, so Proposition~\ref{prop:isolation}(a) does not cover it exactly. One scale carries little information about any label. In 150\,000 null series of length $n=240$ ($h=20$, $\rho=0.8$, $N=10$, $K=20$) with local-maximum alarms $|T_s|>3$, two-sided rejection rates outside $(s-2h,s+2h]$ are 4.78\% (unadjusted) and 5.15\% ($T_{\rm out}$) with known $\sigma_e$, 4.85\% and 4.99\% (2.51\% with, 2.47\% against) with whole-record standard deviation, 4.90\% and 5.07\% (2.50\% with, 2.57\% against) with whole-record median absolute deviation, and 4.81\% and 5.33\% (2.68\% with, 2.65\% against) with a local rolling standard deviation over $[s'-40,s'+40]$ at each candidate centre $s'$, whose effective footprint $[s-60,s+60]$ slightly overlaps the outside block (13\,375 to 16\,429 alarms per rule).

\subsection{Short plateaus}\label{sec:S6.6}

Table~\ref{tab:sim_plateaus} shows how much room isolation needs. A change in both series, of $0.6\sigma$ in the gold standard and $\sigma_e$ in the AI mean, lies between two plateaus of equal length. The entries are the percentages of series with an alarm, wherever it lies, and with an alarm that the check confirms. After a full scan with $h=20$, plateaus of 40 time points or fewer leave no room beyond $(s-2h,s+2h]$. Three alternatives operate there: pre-reserved odd times with interleaved baselines (5.2\%--10.8\% end-to-end confirmation at lengths 20--40, keeping confirmation under the 40-step gradual drift of Table~\ref{tab:sim_remedies} ($n=240$) at 2.1\% with spread labels against 18.5\% when all labels sit nearer to $s$ than the baselines); shrinking the scan half-window to $h=10$ so isolated regression fits from length 30 onwards (6.8\% at length 30 and 12.6\% at length 40, outperforming odd--even splitting at length 40 in these finite-sample runs); and staying in the window with the exact conditional test $p^\ast$ at the far ends when Gaussian covariance is known (10.6\%--14.0\% at lengths 20--40, preserving the higher detection rate of $h=20$). From plateaus of 60 time points onwards, the full scan with isolated outside regression dominates all alternatives (23.5\% at length 60 and 33.9\% at length 100, against 14.3\%--14.4\% for $p^\ast$). Labels just beyond the scan window would fit on plateaus of 30 or 40 time points, confirming 8.9\% and 12.6\%, but they lie inside the footprint and Proposition~\ref{prop:isolation} gives them no guarantee.

The alarm in this table is the largest local maximum of its series. Strictly, a rule that picks this maximum uses the whole record, so Proposition~\ref{prop:isolation}(a) does not cover the labels beyond $(s-2h,s+2h]$ exactly. The effect is small in this long-series check: in series of 240 time points without a change, taking the largest interior local maximum above 2.5 (excluding edge peaks) gives rejection rates of 4.4\% (unadjusted) and 4.8\% ($T_{\rm out}$), which serves as a long-series check rather than a short-plateau calibration.

\begin{table}[!htbp]
\setlength{\tabcolsep}{4pt}
\tbl{Detection followed by confirmation when the plateaus are short}{%
\begin{tabular}{@{}ccccccccc@{}}
\toprule
 & \multicolumn{4}{c}{Full scan ($h=20$)} & \multicolumn{2}{c}{Even times} & \multicolumn{2}{c}{Smaller scan ($h=10$)} \\
Length & Alarm & Out.\ unadj. & Out.\ regr. & In $p^\ast$ & Alarm & Odd regr. & Alarm & Out.\ regr. \\
\midrule
\phantom{0}20 & 56.7 & -- & -- & 10.6 & 22.7 & \phantom{0}5.2 & 38.7 & -- \\
\phantom{0}30 & 74.8 & -- & -- & 13.8 & 37.3 & \phantom{0}8.8 & 40.3 & \phantom{0}6.8 \\
\phantom{0}40 & 76.2 & -- & -- & 14.0 & 38.4 & 10.8 & 42.6 & 12.6 \\
\phantom{0}60 & 77.9 & 18.1 & 23.5 & 14.3 & 40.4 & 13.2 & 45.0 & 16.2 \\
100 & 79.0 & 19.1 & 33.9 & 14.4 & 44.2 & 15.6 & 51.7 & 17.7 \\
\bottomrule
\end{tabular}}
\label{tab:sim_plateaus}
\begin{tabnote}
Percentages of 20\,000 series with a change in the middle ($0.6\sigma$ in gold standard, $\sigma_e$ in AI mean; Gaussian errors, $\rho=0.8$). Alarm: largest local maximum of $|T_s|$ exceeds 3 ($h=20$ in full scan, 10 searched times per half-window in even-times split, $h=10$ in smaller scan). Out.\ unadj.\ and Out.\ regr.: isolated checks beyond $(s-2h,s+2h]$ with up to $N=10$ labels and $K=40$ baselines per side (dash where fewer than 3 labels fit). In $p^\ast$: far-end in-window conditional test with known covariance ($N=10$, $M=150$). Odd regr.: isolated regression at reserved odd times (odd unadjusted confirms 5.7, 7.2, 7.1, 7.3 and 7.1\%; smaller-scan unadjusted confirms 7.9, 9.8, 9.3 and 9.4\% at lengths 30--100). Standard errors at most 0.4. Without a change, in a long-series check ($n=240$, threshold 2.5, interior peak filter; Section~\ref{sec:S6.6}), two-sided null rates stay in 4.4--5.3\%.
\end{tabnote}
\end{table}

\subsection{The comparison of remedies}\label{sec:S6.7}

Table~\ref{tab:sim_remedies} of the main text uses series of $n=240$ time points with the change, where there is one, after time 120. The AI mean is zero before the change and $1.5\sigma_e$ after it, rises linearly from zero to $1.5\sigma_e$ between times 100 and 140, follows the wide curved drift $1.5\sigma_e\Phi\{(t-120)/30\}$ extending across the entire record (including both outside blocks), or rises by $1.5\sigma_e$ over the brief 30-step pulse $121\leq t\leq150$; the gold-standard mean is zero, rises persistently by $\sigma$ after time 120, or rises by $\sigma$ on $121\leq t\leq150$. For binary labels this is the mean of the Gaussian reading before thresholding, and the success probability rises from 0.309 to 0.691. Alarms are local maxima, in either direction, at centres from 70 to 170, and from 100 to 140 in the rows with a change or drift; rates refer to the direction of each alarm. The labels next to $s$ are the ten nearest on each side, and those at the far ends are the ten farthest from $s$ in each half-window. With labels in the window the baselines are the 30 readings on each side beyond $(s-2h,s+2h]$, and the regression test is $T_{\rm in}$ of (\ref{eq:S-Tin}). The conditional test is $p^\ast$ of Section~\ref{sec:S2.6}; for binary labels the normal law is an approximation, with the variance of a label and its covariance with the AI reading taken from the situation in which nothing changes. With labels outside, the 30 time points are divided into ten consecutive triples; fixed interleaving labels the middle time of each triple while stratified randomization draws one time uniformly at random per triple independently on each side, and both use $T_{\rm out}$. The original four rows use $M=500$ draws for $p^\ast$ (80\,845--100\,316 alarms); the wide-drift, brief-pulse and stratified-randomized comparisons use $M=250$ (in the paired persistent-change batch of 49\,454 Gaussian alarms, fixed interleaving gives 80.6\% against 80.7\% randomized, versus 80.4\% in the 98\,981-alarm base batch; in the paired 100\,000-series binary batch of 98\,995 alarms, fixed interleaving gives 51.3\% against 51.4\% randomized, versus 51.5\% in the base batch). In the brief-pulse row, alarms at $100\leq s\leq 108$ (about 0.7\% of alarms) still allow the fixed right outside block to touch the end of the pulse at times 142--150, and far-end in-window blocks can straddle time 120, so the final two rows of Table~\ref{tab:sim_remedies} compare post-alarm directional confirmation rates of the workflows rather than power at a single identical block contrast $d$.

With Gaussian errors the test $p$ of Proposition~\ref{prop:conditional} confirms 29.8\% of the persistent true changes with labels next to $s$ and 44.4\% with labels at the far ends, where $p^\ast$ confirms 41.7\% and 51.5\%. Next to $s$ some labels lie on the wrong side of the change, lowering unadjusted and conditional power while raising in-window regression power by Proposition~\ref{prop:levels}(c). In the brief 30-step pulse, outside baselines sit past the pulse where $m_t=0$, so $\Upsilon_s>0$ and subtracting $\hat gu$ cancels the true jump, collapsing in-window regression power to 1.4\% (near) and 1.0\% (far). Under wide curved drift, fixed interleaving already cancels linear trends within each triple and matches stratified randomization (2.7\% against 2.6\%); under a period-3 sensor artefact of peak-to-trough amplitude $0.75\sigma_e$ aligned with the triple centres ($N=10, K=20, \rho=0.8$, $10^5$ draws), fixed interleaving inflates two-sided size to 53.5\% whereas stratified randomization holds 5.4\% (2.7\% per tail).

Three sensitivity checks complement Table~\ref{tab:sim_remedies}. First, at moderate correlation $\rho=0.4$ (matching \S\,\ref{sec:spindles}; 50\,000--120\,000 series yielding 12\,191--49\,499 alarms per row, $M=250$), Gaussian confirmation rates under no change are 14.3\% (near) and 12.8\% (far) unadjusted, 2.5\%--2.6\% for in-window regression and $p^\ast$, and 2.3\% outside; under 40-step gradual drift, in-window regression still inflates to 15.5\% (near) and 6.6\% (far) against 2.4\% outside; on a persistent true change, far-end $p^\ast$ confirms 56.5\% against 56.5\% unadjusted outside and 59.5\% for isolated regression (59.2\% randomized), narrowing the power gap as correlation falls. Second, replacing the true label covariance in far-end $p^\ast$ by plug-in estimates $(\hat\sigma,\hat\rho)$ from an independent calibration sample of $n_{\rm cal}=100$ pairs (with known scan scale $\sigma_e$, $M=150$) yields 2.9\% false confirmations under no change (mild 0.4-point inflation) and 51.6\% power on a persistent change. Third, when nothing changes at $\rho=0.8$ and labels lie next to $s$, regression in the window rejects against the alarm in 1.9\% of cases and with it in 3.1\% (3.8\% for binary labels), while in the rows without a true change the rates against the alarm remain 2.4\%--2.6\% for $p^\ast$ and 2.5\%--2.7\% for isolated regression.

\section{Sleep-spindle study}\label{sec:S7}

\subsection{Participants, technologists and times}\label{sec:S7.1}

In the Massive Online Data Annotation study trained technologists marked spindles on central electroencephalographic waveforms \citep{lacourse2020moda,dataset-moda}. The detector SUMOv2 was trained and tuned on these markings for 144 participants, and its repository supplies its output for the 36 other participants together with the split \citep{grieger2026sleep,dataset-sumov2}. Of these 36 we drew 6 of the 18 in each of two age cohorts at random for calibration and kept the other 24 for evaluation. Each participant contributes three blocks of 115 seconds. A block was shown to the technologists in five displays of 25 seconds that overlap by 2.5 seconds, and we use the central 15 seconds of each display at the midpoints of 0.1-second intervals, so that an alarm and all its labels come from one display.

A random order of all technologists was drawn for each block before their markings were opened. On each display the first in that order who had viewed it is the set-aside technologist and supplies the labels. The next viewers in the order, in the largest odd number available and at least three, form the panel, and the reference at each midpoint is their majority. A viewer who made no mark counts as having marked no spindle. Of the 360 evaluation displays 338 have the four viewers that this requires, which gives 50\,700 midpoints. Negative onset times were set to zero, and onset and duration were each rounded to 0.01~s before they were added. A midpoint is marked when it lies at or after the start and before the end of a marked event, whatever the confidence the technologist gave it.

\subsection{Alarms, estimates and intervals}\label{sec:S7.2}

Alarms come from the detector's binary output. With $h=10$ midpoints, or one second, an alarm is raised where the absolute moving-sum contrast exceeds $3\hat\sigma(2h)^{1/2}$ and is at least as large as at every point within $h$ positions. Each of the 216 alarms studied below is the onset or the end of a detected spindle; they belong to 126 detected spindles, 90 of which give both. Where a maximum is attained at consecutive points (a plateau) we take the last of them if the contrast is positive and the first if it is negative. Because an upward plateau ends at $s$ if and only if $s$ is a local maximum and $s+1$ is not a tied local maximum of the same sign (and symmetrically at $s-1$ for downward alarms), deciding whether $s$ is reported depends only on $[s-2h,s+2h+1]$ and never on the far end of the plateau, so the footprint remains strictly local and deterministic, where $s$ is the last midpoint of the earlier half-window. The scale $\hat\sigma$ is the root mean square of the sums of centred detector output over disjoint one-second blocks, divided by $h^{1/2}$; in the calibration sample it is 0.356 and 0.330 in the two cohorts. The labels outside the footprint cover $[s-4h,s-3h-1]$ and $[s+3h+2,s+4h+1]$, which leaves a buffer of one second.

Detector output and markings are centred at their means for the same participant and the same reference state, computed without the footprint of the alarm. The shift at an alarm is the mean of the centred values over the later label block minus the mean over the earlier one, multiplied by the sign of the detector contrast. Shifts are given in percentage points. At lag 1.0~s the correlation between the two centred series in the calibration sample is 0.018 and the autocorrelation of the detector is 0.004, while that of the markings is 0.100 and falls to 0.013 at 1.5~s (Table~\ref{tab:sleep_lags}). Because the detector rescales every 115-second block and draws on about two seconds of waveform on each side of an output, its errors can be dependent beyond the footprint, and Proposition~\ref{prop:isolation}(a) does not apply to it exactly.

In the calibration sample the sums over one-second blocks have correlation 0.40, with 95\% interval 0.28 to 0.51, and the regression slope of markings on detector output is 0.474, with interval 0.29 to 0.65. Calibration parameters and out-of-sample shift predictions were fixed from the 12 calibration participants before the evaluation markings were read. Intervals are percentile intervals from resampling participants within cohorts, with 2000 resamples for the calibration sample, in which the block sums of each display were also drawn in circular runs of four, and 20\,000 for the evaluation sample. Participants without alarms stay in the sampling frame. For the control that pairs participants (Section~\ref{sec:S7.3}) the pairs are resampled.

Slopes between binary series do not by themselves identify a shared misreading. If the technologist, the detector and the panel erred independently of each other given the true state, the centred series would still be correlated wherever the panel majority is wrong, because both respond to the true state. The shifts therefore measure how the error of the labels relative to the reference follows the detector, whatever its source.

\subsection{Shifts, controls and checks of single alarms}\label{sec:S7.3}

The detector raised 432 alarms, and at 216 of them, from 20 participants, all four label blocks fit in the central 15 seconds of one display. At these alarms the calibration slope predicts shifts of 19.8 points inside the window and $-1.1$ outside, and a difference of 20.9. The observed values are 18.1, $-0.9$ and 19.0, and the 95\% interval for the difference is 12.7 to 25.7. With the slope held fixed, the observed shift inside minus its prediction is $-1.6$ points, $-7.3$ to 4.0. When participant means include the footprint the difference is 18.5 points, 12.3 to 25.1. At the 430 alarms where the shift inside the window can be computed, that shift averages 16.7 points. Buffers from 0 to 1.5~s give differences between 16.0 and 19.4 points (Table~\ref{tab:sleep_lags}).

\begin{table}[!htbp]
\tbl{Lag correlations and buffers in the sleep-spindle study}{%
\begin{tabular}{@{}lcccccccc@{}}
\toprule
\emph{Correlation by lag (s)} & 0 & 0.2 & 0.5 & 1.0 & 1.5 & 2.0 & 3.0 & 4.0 \\
\midrule
\quad Technologist and detector & 0.380 & 0.215 & 0.091 & 0.018 & $-$0.008 & $-$0.013 & 0.016 & 0.018 \\
\quad Detector & 1.000 & 0.493 & 0.170 & 0.004 & $-$0.017 & $-$0.006 & 0.007 & 0.020 \\
\quad Technologist & 1.000 & 0.577 & 0.273 & 0.100 & 0.013 & $-$0.008 & 0.022 & 0.053 \\
\midrule
\emph{Shift by buffer (s)} & 0 & 0.5 & 1.0 & 1.5 &  &  &  &  \\
\midrule
\quad Alarms & 216 & 216 & 216 & 189 &  &  &  &  \\
\quad Inside & 18.1 & 18.1 & 18.1 & 18.0 &  &  &  &  \\
\quad Outside & $-$1.1 & $-$1.3 & $-$0.9 & 2.1 &  &  &  &  \\
\quad Difference & 19.2 & 19.4 & 19.0 & 16.0 &  &  &  &  \\
\bottomrule
\end{tabular}}
\label{tab:sleep_lags}
\begin{tabnote}
Correlations are those of the centred readings of the 12 calibration participants; that of technologist and detector is the average over the two directions in time, and the other two rows are autocorrelations. Shifts and differences are in percentage points. The buffer is the time between the footprint and the labels outside; the study uses 1.0~s, and a longer buffer fits at fewer alarms.
\end{tabnote}
\end{table}

For threshold alarms the bias grows with the gap, by Theorem~\ref{thm:naive}(b) and, under serial dependence, by Theorem~\ref{thm:dep}(b), so one expects larger shifts where the gap is larger. The gap is estimated from the change of the reference between the half-windows and the mean detector output in the two reference states. At the 106 alarms with a positive gap the markings shift by 21.8 points, and at the 110 others by 14.5. The difference of 7.3 points, with interval $-1.0$ to 18.0, has the predicted sign but is smaller than the predicted 15.5, and the data do not settle how the echo varies with the gap.

Two controls use other participants. In the first, fixed in advance, the participants of each cohort were paired at random, and the shift at each alarm was computed from the partner's markings at the same block, display and time and in the same direction. Over 212 alarms in 11 pairs the difference between inside and outside is 3.0 points, 0.9 to 4.5. It should be near zero and is not, although it is less than one-sixth of the 19.0 points. The second, added later, averages over all partners, 2289 combinations of an alarm and a partner; the difference is 0.6 points, $-0.5$ to 1.7. Of 2000 other random pairings 41 give a difference at least as large as the one fixed in advance.

The set-aside technologist was the first in a random order. With the second, third and later technologists in that order, and the reference rebuilt each time, the difference is positive in every case, and it lies between 10.9 and 20.6 points for the first five, which have alarms from at least 18 participants.

Table~\ref{tab:sleep_alarms} concerns single alarms. At 67 alarms the reference is constant over the scan window, and at 57 of these also over the labels outside. A two-proportion $z$ test compares the two label blocks. Because markings at neighbouring midpoints are strongly autocorrelated, its rejection rate is compared with the rate of the same test at all places where the same participant has the same reference states. At the 57 alarms the test rejects 23 times with labels inside the window, always in the direction of the alarm, and four times with labels outside, against matched rates of about 6\% in both cases. At 53 of the 57, and at all of the 23, at least one technologist other than the set-aside one had marked a spindle in the window. Such a mark can be a faint event that the majority missed or a second misreading of the same waveform, and the data do not tell which. The rejection rate inside the window is 48.8\% where the panel has three members and 14.3\% where it has five; with 35 detected spindles in 14 participants this comparison cannot separate the size of the panel from the participants.

\begin{table}[!htbp]
\setlength{\tabcolsep}{4.5pt}
\tbl{Checks of single sleep-spindle alarms}{%
\begin{tabular}{@{}lclcccccc@{}}
\toprule
 &  &  & \multicolumn{3}{c}{Rejections} & \multicolumn{2}{c}{Rate (\%)} & Excess \\
 & Alarms & Labels & All & With & Against & Observed & Matched & (95\% interval) \\
\midrule
Constant reference & \phantom{0}57 & Inside & \phantom{0}23 & \phantom{0}23 & \phantom{0}0 & 40.4 & 5.9 & 34.4 (17.4 to 53.5) \\
 &  & Outside & \phantom{00}4 & \phantom{00}2 & \phantom{0}2 & \phantom{0}7.0 & 6.3 & 0.7 ($-$3.8 to 6.2) \\
\quad Panel of three & \phantom{0}43 & Inside & \phantom{0}21 & \phantom{0}21 & \phantom{0}0 & 48.8 & -- & -- \\
 &  & Outside & \phantom{00}4 & \phantom{00}2 & \phantom{0}2 & \phantom{0}9.3 & -- & -- \\
\quad Panel of five & \phantom{0}14 & Inside & \phantom{00}2 & \phantom{00}2 & \phantom{0}0 & 14.3 & -- & -- \\
 &  & Outside & \phantom{00}0 & \phantom{00}0 & \phantom{0}0 & \phantom{0}0.0 & -- & -- \\
Signal clears the threshold & 110 & Inside & 100 & 100 & \phantom{0}0 & 90.9 & -- & -- \\
 &  & Outside & \phantom{0}24 & \phantom{00}9 & 15 & 21.8 & -- & -- \\
\bottomrule
\end{tabular}}
\label{tab:sleep_alarms}
\begin{tabnote}
Each check is a two-sided 5\% $z$ test of equal proportions in the two blocks of ten markings by the set-aside technologist. The reference is the majority of a panel of three or five other technologists. Markings 0.1~s apart have autocorrelation 0.735 in the calibration sample, so the test has no guaranteed level and serves as a description only. Rejections are counted with and against the direction of the alarm. At the 57 alarms with a constant reference the panel reference shows no spindle at any label time, inside or outside; they come from 35 detected spindles in 14 participants. The 110 alarms whose estimated signal clears the threshold come from 71 detected spindles in 15 participants. The matched rate was computed only for the 57 alarms together. It replaces the test at each alarm by its rejection rate over all places on the displays of the same participant, with or without an alarm, where the reference shows no spindle in the scan window or at the label times. The excess is the observed minus the matched rate in percentage points, before rounding, with a bootstrap interval over participants. It is larger inside than outside by 33.7 points, with 95\% interval 17.0 to 51.7.
\end{tabnote}
\end{table}

At the 110 alarms whose estimated signal clears the threshold there is a spindle to find. The reference itself shifts by 79.2 points in the direction of the alarm inside the window and by $-4.9$ outside. Inside, 100 checks reject, all in the direction of the alarm. Outside, 24 reject, nine in its direction and 15 against it. Labels placed beyond the footprint miss an event that lasts between half a second and two seconds.

\section{Air-quality study}\label{sec:S8}

\subsection{Data and design}\label{sec:S8.1}

Both archives come from the U.S. Environmental Protection Agency and are in the public domain. The first pairs six types of low-cost sensor for particles below 2.5 micrometres with regulatory monitors at seven sites \citep{dataset-epa-ltpp,barkjohn2025evaluation}; we use the version after the agency's quality control and, for the Clarity and PurpleAir sensors, the readings that the archive has corrected for wildfire smoke. The second holds readings of the PurpleAir sensor, corrected by a model fitted to the data of the other states \citep{dataset-epa-amt,barkjohn2021development}, and we keep the stations in states that the first does not cover. In the first archive a day enters if it has at least 18 hourly readings of the monitor; in both archives a unit, meaning one sensor at one site, enters if it has at least 180 valid days. With $c_t$ the daily mean concentration of the monitor in micrograms per cubic metre, $Y_t=\log\{1+\max(c_t,0)\}$, and $\hat Y_t$ is the same function of the sensor reading.

The site in North Carolina served as pilot. There we fixed the spacing of three days, the buffer of five days, the requirement that sensor and monitor have pooled correlation of at least 0.5, and for each sensor type the scale of the alarm statistic, the median absolute deviation of its 7-day contrast divided by 0.6745. One type had a pooled correlation of 0.441 and is left out. The other five, with pooled correlations from 0.587 to 0.826, contribute 28 units and 11\,274 days in six other cities, with at most one sensor of each type in a city. After removal of a running 61-day median the correlation of sensor and monitor on the same day has median 0.90 over these units.

Let $M_s$ be the mean of $\hat Y_t$ over days $s+1,\ldots,s+7$ minus its mean over days $s-6,\ldots,s$, computed when each half has at least six valid days. An alarm is raised at $s$ when $|M_s|$ is at least twice the pilot scale and at least $|M_{s'}|$ for every $|s'-s|\leq7$, and when $s$ is at least 20 days from both ends of the record. The footprint is $[s-13,s+14]$. The days for the check begin after five unused days on each side, at $s-19$ and $s+20$. On each side we take the 24 nearest valid days that are at least three days apart and lie within 90 days of the starting day; at 126 of the 259 alarms in the six cities there are enough of them. Sensors at one site often respond together: if an episode starts with an alarm and takes in every alarm at the same site during the next 14 days, the 126 alarms form 46 episodes. The days on each side span 70 to 91 days, and the midpoints of the two spans are about 110 days apart. In time order the eight labelled days take positions $2,5,\ldots,23$ of the 24 and the baselines take the others, so that on a complete grid a linear trend of the AI mean cancels from $u$. With the same rule and the pilot scale of the PurpleAir sensor the second archive gives 59 alarms, and at 24 of them, at six stations in California, Iowa and Washington, there are enough days.

Alarms in one record are often closer to each other than the two spans of a check are long. At each of the 126 alarms some of the 16 label days, 10.3 on average, lie in the footprint of another alarm of the same record. The counts in Table~\ref{tab:air_rates} summarize these overlapping checks.

The benchmark is the difference between the mean readings of the monitor on the two sides over the days within the two spans that are neither labels nor baselines, a median of 45 days on each side.

The threshold, the numbers of labels and baselines, the limit of 90 days and the limits 0.10 and 0.20 for the benchmark difference were also set before the six cities were analysed. Four choices were changed afterwards. The main analysis was to use two of the five sensor types, Clarity and PurpleAir; $|M_s|$ was to be compared with its neighbours within 14 days, which would have extended the footprint to the first baseline days; the benchmark was to average all days of each span; and the exact test of Section~\ref{sec:S5.3}, with the matrix of Scheff\'e, was to be the main one. The changes raise the number of alarms that can be checked from 25 to 126. With the four original choices the exact test shortens the intervals to a median of 0.71 of their width and lowers the mean absolute error from 0.115 to 0.079, but it rejects at five of the 25 alarms, as the two-sample $t$ test does, whereas $T_{\rm out}$ rejects at eight.

\subsection{Results}\label{sec:S8.2}

Table~\ref{tab:air_rates} compares the alarms with windows centred every ten days, whether or not an alarm occurred. The in-window check tells them apart. It rejects at 101 of the 126 alarms (80.2\%, city-clustered standard error 5.8 percentage points; 30:0 on the chronologically earliest alarm of each episode, invariant across all 17 same-day ties), always in their direction, but the echo produces such a contrast even when no level changes, because the monitor measures the days that raised the alarm. In a simulated record of 200\,000 days with the dependence of the first archive, specified below, and constant means, the same alarm rule and the same comparison of two weeks reject at 2959 of 3144 alarms, or 94.1\%, always in their direction, and at 21.0\% of windows centred every ten days. The last rate exceeds 5\% because the $t$ test ignores autocorrelation, which raises the first as well.

The isolated checks ask whether the level differs between spans whose midpoints are about 110 days apart. Within each benchmark-difference class the isolated checks reject at similar rates at alarms and elsewhere, and both $T_{\rm out}$ and the prewhitened autocorrelation-robust check $T_{\rm out}^{\rm HAC}$ raise rejection rates whenever the benchmark difference is at least 0.10. The direction of rejections separates alarms from background windows. Under $T_{\rm out}^{\rm HAC}$, 35 rejections occur at the alarms (27.8\%, city-clustered standard error 8.7 points), 30 with the alarm and five against it (16 of 46 episodes; 6:2 on the chronologically earliest alarm per episode under alphabetical sensor tie-breaking across the 17 same-day ties, with counts ranging 6--8 with and 1--3 against across all possible tie-breakers; Milwaukee accounts for 17:1 and the other five cities for 13:4); unadjusted $T_{\rm out}$ gives 32 and nine (17 episodes; 18:2 in Milwaukee and 14:7 elsewhere) and the unadjusted $t$ test gives 20 and three. At the 425 ten-day windows with a defined seven-day sensor contrast, rejections split evenly: 58 with and 60 against under $T_{\rm out}^{\rm HAC}$ (73 and 75 under $T_{\rm out}$). In the second archive, $T_{\rm out}^{\rm HAC}$ reduces the 14 rejections (7:7) of $T_{\rm out}$ to six (5:1).

\begin{table}[!htbp]
\setlength{\tabcolsep}{3.5pt}
\tbl{Rejection rates at alarms and elsewhere in the six cities}{%
\begin{tabular}{@{}lcccccccccc@{}}
\toprule
 & \multicolumn{5}{c}{Alarms} & \multicolumn{5}{c}{Windows without regard to alarms} \\
Difference & $n$ & In win. & Unadj. & $T_{\rm out}$ & $T_{\rm out}^{\rm HAC}$ & $n$ & In win. & Unadj. & $T_{\rm out}$ & $T_{\rm out}^{\rm HAC}$ \\
\midrule
Below 0.10 & \phantom{0}36 & 69.4 & \phantom{0}2.8 & \phantom{0}5.6 & \phantom{0}5.6 & 184 & 21.4 & \phantom{0}2.7 & \phantom{0}2.2 & \phantom{0}3.3 \\
0.10 to 0.20 & \phantom{0}41 & 85.4 & \phantom{0}2.4 & 12.2 & 14.6 & 142 & 15.2 & \phantom{0}7.0 & 18.3 & 12.0 \\
At least 0.20 & \phantom{0}49 & 83.7 & 42.9 & 69.4 & 55.1 & 233 & 13.3 & 44.2 & 70.4 & 58.4 \\
All & 126 & 80.2 & 18.3 & 32.5 & 27.8 & 559 & 16.4 & 21.1 & 34.7 & 28.4 \\
\bottomrule
\end{tabular}}
\label{tab:air_rates}
\begin{tabnote}
Rates (\%) of two-sided 5\% tests in the six cities, by absolute benchmark difference between the two spans on the log scale of Section~\ref{sec:S8.1}. In win.: two-sample $t$ test on the monitor in the 7 days before and after $s$ (489 windows have enough readings). Unadj., $T_{\rm out}$ and $T_{\rm out}^{\rm HAC}$: isolated checks of the two spans without regression, with regression assuming independence, and with prewhitened autocorrelation-robust regression (Section~\ref{sec:S5.3}). Overall city-clustered standard errors at alarms are 5.8, 7.5, 9.4 and 8.7 percentage points for In win., Unadj., $T_{\rm out}$ and $T_{\rm out}^{\rm HAC}$ (at most 11.6 across strata).
\end{tabnote}
\end{table}

These rates are relative to the benchmark. Days next to a label are correlated with it, and days next to a baseline with that baseline, which makes the benchmark agree too well with both estimates. When the days within three days of a label are left out, a median of only 14 days per side remain, and the benchmark, with a standard error of about 0.16, is less precise than the estimate it judges, whose standard error is 0.14. At the 32 alarms where this benchmark differs by less than 0.10, $T_{\rm out}$ rejects in 18.8\% of cases ($T_{\rm out}^{\rm HAC}$: 18.8\%) and the two-sample $t$ test in 12.5\%; at the 66 where it differs by at least 0.20 the rates are 45.5\% for $T_{\rm out}$ (37.9\% for $T_{\rm out}^{\rm HAC}$) and 24.2\% for the $t$ test. The reduction in mean absolute error remains, from 0.226 to 0.173.

Table~\ref{tab:air_precision} gives the precision results. In the six cities, $T_{\rm out}^{\rm HAC}$ shortens nominal 95\% intervals in every city to a median width ratio of 0.709 (0.628 to 0.803; 0.662 for $T_{\rm out}$), while the regression point estimate lowers mean absolute error in five of the six cities, from 0.141 to 0.090 overall. Averaging over 100 independent per-side stratified-randomized draws of one label per triple yields virtually identical nominal precision (width ratio 0.708, rejection rate 26.9\%, mean absolute error 0.101; $T_{\rm out}$ width ratio 0.642, rejection rate 31.1\%). Because missing days cause at least one side's realized spacing to depart from exact three-day steps at 94 of the 126 six-city alarms and 17 of the 24 second-archive alarms, outside Proposition~\ref{prop:hac}'s uniform-grid setting, these width ratios reflect nominal interval precision rather than verified finite-sample coverage. In the second archive, where detrended lag-three autocorrelation is much stronger (0.13 against 0.02, and 0.25 within spans without detrending), unadjusted $T_{\rm out}$ gives a nominal width ratio of 0.726 across all six stations, whereas $T_{\rm out}^{\rm HAC}$ widens nominal intervals accordingly (median width ratio 1.015; 1.260 at CA2 and 0.951 across the other five stations). The point-estimate error falls from 0.118 to 0.078 over its 24 alarms, though at only three stations, with CA2 accounting for the reduction.

\begin{table}[!htbp]
\setlength{\tabcolsep}{5pt}
\tbl{Precision of the isolated checks in the air-quality archives}{%
\begin{tabular}{@{}lccccc@{}}
\toprule
 & & \multicolumn{2}{c}{Width ratio} & \multicolumn{2}{c}{Mean absolute error} \\
 & Alarms & $T_{\rm out}$ & $T_{\rm out}^{\rm HAC}$ & Unadjusted & Regression \\
\midrule
\emph{Six cities} & & & & & \\
\quad Phoenix & \phantom{0}12 & 0.677 & 0.797 & 0.186 & 0.078 \\
\quad Denver & \phantom{0}18 & 0.647 & 0.732 & 0.089 & 0.078 \\
\quad Wilmington & \phantom{0}11 & 0.670 & 0.785 & 0.147 & 0.077 \\
\quad Decatur & \phantom{0}21 & 0.674 & 0.628 & 0.122 & 0.087 \\
\quad Oklahoma City & \phantom{0}24 & 0.750 & 0.803 & 0.071 & 0.082 \\
\quad Milwaukee & \phantom{0}40 & 0.600 & 0.633 & 0.202 & 0.108 \\
\quad All & 126 & 0.662 & 0.709 & 0.141 & 0.090 \\
\emph{Second archive} & & & & & \\
\quad Station CA2 & \phantom{0}11 & 0.684 & 1.260 & 0.151 & 0.055 \\
\quad Five other stations & \phantom{0}13 & 0.745 & 0.951 & 0.090 & 0.098 \\
\quad All & \phantom{0}24 & 0.726 & 1.015 & 0.118 & 0.078 \\
\bottomrule
\end{tabular}}
\label{tab:air_precision}
\begin{tabnote}
Width ratio: median over alarms of the nominal 95\% interval width for $T_{\rm out}$ or $T_{\rm out}^{\rm HAC}$ divided by the width of the unadjusted two-sample $t$ interval. Errors refer to the benchmark on the log scale; $T_{\rm out}$ and $T_{\rm out}^{\rm HAC}$ share the same point estimate $\hat d$. Station CA2 is in California.
\end{tabnote}
\end{table}

Eight variations of the design (changing label and baseline counts, positions, threshold, alarm scale, local-maximum radius and quality control) leave the $T_{\rm out}$ width ratio in 0.570 to 0.672 and the rejection gain at benchmark differences of at least 0.20 in 22 to 31 percentage points, while the exact test across all alarms gives a ratio of 0.71 and a gain of 16 points. Under $T_{\rm out}^{\rm HAC}$, tightening the grid spacing from three days to two days (cap 70 days) raises the number of checkable alarms from 126 to 170 of 259 (61 episodes) and trims midpoint separation from 110.5 to 87.0 days, giving a median width ratio of 0.765 and 50 rejections (29.4\%, 37:13; 22.4\% at ten-day windows); consecutive spacing ($q=1$, cap 45 days) checks 205 of 259 alarms at 63.0-day separation (15.6\% rejections, 27:5, against 11.7\% at windows), where strong day-to-day autocorrelation pushes the $T_{\rm out}^{\rm HAC}$ width ratio to 0.985.

The autocorrelation calibrations explain why $T_{\rm out}^{\rm HAC}$ behaves so differently across the two archives. After removal of a running 61-day median the lag-three autocorrelation of the monitor is 0.02 in the first archive and 0.13 in the second, where it is 0.25 within the spans without that adjustment. In 50\,000 null replications of first-order autoregressive pairs matched to the records ($\phi=0.47$, $\rho=0.89$ for the first archive; $\phi=0.575$ and $\phi=0.653$, $\rho=0.863$ for the second, spaced three days apart), the two-sample $t$ test rejects in 5.0\%, 5.3\% and 5.3\% of cases, whereas unadjusted $T_{\rm out}$ inflates to 6.5\%, 7.8\% and 9.7\% (and to 8.5\% at $q=2$ and 17.3\% at $q=1$ under $\phi=0.47$). The prewhitened statistic $T_{\rm out}^{\rm HAC}$ restores simulated regular-grid size to 5.0\%, 5.2\% and 5.4\% at $q=3$ (5.2\% at $q=2$ and 5.5\% at $q=1$), directly achieving the regular-grid calibration without requiring an external autocorrelation model.

\FloatBarrier

\clearpage
\bibliographystyle{plainnat}
\bibliography{refs}

\end{document}